\documentclass[10pt,letterpaper,leqno]{amsart}
\usepackage[OT1]{fontenc}
\usepackage{amsmath,amssymb,mathtools}
\usepackage[expansion=false]{microtype}
\usepackage{tikz}
\usepackage[unicode,bookmarksnumbered,hidelinks]{hyperref}
\DeclareMathOperator{\Proj}{Proj}
\calclayout

\numberwithin{equation}{section}
\newtheorem{theorem}{Theorem}[section]
\newtheorem{proposition}[theorem]{Proposition}
\newtheorem{corollary}[theorem]{Corollary}
\newtheorem{lemma}[theorem]{Lemma}
\theoremstyle{plain}
\newtheorem{definition}[theorem]{Definition}

\newcommand{\R}{\mathbb R}
\newcommand{\eps}{\varepsilon}
\DeclareMathOperator{\dist}{dist}
\DeclareMathOperator{\RapDec}{RapDec}
\DeclareMathOperator{\supp}{supp}
\ifdefined\pdfinfoomitdate
\fi
\ifdefined\pdfsuppressptexinfo
\fi
\ifdefined\pdftrailerid
  \pdftrailerid{}
\fi

\hypersetup{
  pdfcreator={},
  pdfproducer={},
  pdfauthor={Yingyu Zhao and Yunhao Zhao},
  pdftitle={Sharp Fourier decay of fractal measures on the paraboloid in R3},
  pdfsubject={Fourier decay of fractal measures},
  pdfkeywords={Paraboloid, Fourier decay, fractal measures, wave packets, branching functions, projections}
}

\title[Fourier decay on the paraboloid] {Sharp Fourier decay of fractal measures\\ on the paraboloid in $\R^3$}
\date{}
\author{Yingyu Zhao}
\address{Yingyu Zhao, Qiuzhen College, Tsinghua University, Beijing, China}
\email{zhao-yy25@mails.tsinghua.edu.cn}
\author{Yunhao Zhao}
\address{Yunhao Zhao, School of Advanced Interdisciplinary Sciences, University of Chinese Academy of Sciences, Beijing, China}
\email{zhaoyunhao23@mails.ucas.ac.cn}

\tikzset{
 ovdiagram/.style={x=1pt,y=1pt,>=stealth,font=\small,inner sep=1.6pt,
                  line join=round,line cap=round,text=black},
 ovparent/.style={draw=black,line width=.83pt},
 ovtube/.style={draw=black,fill=white,line width=.63pt},
 ovcell/.style={draw=black,line width=.84pt},
 ovdim/.style={<->,draw=black,line width=.4pt},
 ovcolumn/.style={->,draw=black,line width=.65pt,dash pattern=on 2.4pt off 1.75pt},
 ovrow/.style={->,draw=black,line width=.67pt}
}
\newcommand{\sfdovhatchedcell}[4]{\begin{scope}
    \clip (#1,#2) rectangle (#3,#4);
    \foreach \k in {-6,...,6}
      \draw[black,line width=.28pt] ({#1+4.5*\k},#2)--++(28,28);
  \end{scope}
  \draw[ovcell] (#1,#2) rectangle (#3,#4);}

\newcounter{sfdovquestion}
\newenvironment{Question}
  {\par\addvspace{5pt plus 1pt minus 1pt}\noindent
   \refstepcounter{sfdovquestion}\textbf{Question~\thesfdovquestion.}\enspace\itshape
   \interlinepenalty=10000\ignorespaces}
  {\par\nobreak\addvspace{4pt plus 1pt minus 1pt}}

\makeatletter
\newenvironment{sfdovpanel}
  {\par\addvspace{6pt plus 1pt minus 1pt}\noindent
   \begin{minipage}{\linewidth}\def\@captype{figure}\setlength{\abovecaptionskip}{4pt}\setlength{\belowcaptionskip}{0pt}}
  {\end{minipage}\par\addvspace{6pt plus 1pt minus 1pt}}
\makeatother
\newcounter{sfdovuniform}
\renewcommand{\thesfdovuniform}{U\arabic{sfdovuniform}}
\newenvironment{sfdovproperties}
 {\edef\sfdovstart{\arabic{sfdovuniform}}\begin{list}{\normalfont(\thesfdovuniform)}{\usecounter{sfdovuniform}\setcounter{sfdovuniform}{\sfdovstart}\setlength{\leftmargin}{2.95em}\setlength{\labelwidth}{2.45em}\setlength{\labelsep}{.5em}\setlength{\itemsep}{3pt plus 1pt}\setlength{\parsep}{0pt}\setlength{\topsep}{5pt plus 1pt}\setlength{\partopsep}{0pt}}}
 {\end{list}}
\newcounter{sfdovprojection}
\renewcommand{\thesfdovprojection}{P\arabic{sfdovprojection}}
\newenvironment{sfdovhypotheses}
 {\edef\sfdovstart{\arabic{sfdovprojection}}\begin{list}{\normalfont(\thesfdovprojection)}{\usecounter{sfdovprojection}\setcounter{sfdovprojection}{\sfdovstart}\setlength{\leftmargin}{2.95em}\setlength{\labelwidth}{2.45em}\setlength{\labelsep}{.5em}\setlength{\itemsep}{3pt plus 1pt}\setlength{\parsep}{0pt}\setlength{\topsep}{5pt plus 1pt}\setlength{\partopsep}{0pt}}}
 {\end{list}}

\newcommand{\drawTimeBox}{\begin{tikzpicture}[ovdiagram]
 \draw[ovparent] (0,0) rectangle (48,102);
 \draw[ovtube,fill=black!10,path picture={\fill[white] (12,51) rectangle (24,76.5);}] (36,0)--(41,0)--(13,102)--(8,102)--cycle;
 \draw[black,dashed,thin] (0,51)--(48,51) (0,76.5)--(48,76.5);
 \sfdovhatchedcell{12}{51}{24}{76.5}
 \draw[ovdim] (-6,0)--node[left]{$R$}(-6,102);
 \draw[ovdim] (0,-6)--node[below]{$R^{1-x}$}(48,-6);
 \node at (24,112) {$T_x^0$};
 \draw[black] (17,66)--(-26,78) node[left]{$T_x^s$};
 \draw[black] (33,20)--(56,29) node[right]{$w$};
 \draw[->,black,line width=.55pt] (64,55)--node[above]{rescale}(123,55);
 \draw[ovparent] (140,0) rectangle (242,102);
 \foreach \v in {25.5,51,76.5}{
   \draw[black,densely dotted,line width=.34pt] (140,\v)--(242,\v) ({140+\v},0)--({140+\v},102);
 }
 \draw[ovtube,fill=black!10,path picture={\fill[white] (165.5,51) rectangle (191,76.5);}] (216.5,0)--(227.125,0)--(167.625,102)--(157,102)--cycle;
 \sfdovhatchedcell{165.5}{51}{191}{76.5}
 \draw[ovdim] (134,0)--node[left]{$1$}(134,102);
 \draw[ovdim] (140,-6)--node[below]{$1$}(242,-6);
 \node at (191,112){unit cube};
 \draw[black] (180,68)--(251,89) node[right]{$R^{-s}$-cube};
 \draw[black] (205,28)--(251,42) node[right]{$\widetilde w$};
 \draw[black,<->] (213.58,5)--(224.21,5);
 \node[anchor=west] at (246,19){$R^{-(b-x)}$};
 \draw[black,thin] (219,5)--(247,17);
\end{tikzpicture}}

\newcommand{\drawParallelProjection}{\begin{tikzpicture}[ovdiagram]
 \def\ovsquare{(50,-24) rectangle ++(86,86)}
 \def\ovoffsets{-24,-4,16}
 \begin{scope}[rotate=14]
  \draw[black,line width=.7pt] (0,-44)--(0,51)
    node[above]{$(-2\xi_\theta,1)^\perp$};
  \foreach \v in \ovoffsets {
   \draw[black,densely dashed,line width=.42pt] (0,\v)--({(50+\v*sin(14))/cos(14)},\v);
   \draw[black,line width=3.4pt] (0,{\v-3.6})--(0,{\v+3.6});
  }
 \end{scope}
 \begin{scope}
  \clip \ovsquare;
  \begin{scope}[rotate=14]
   \foreach \v in \ovoffsets {
    \draw[ovtube,fill=black!10] (35,{\v-4.1}) rectangle (158,{\v+4.1});
   }
   \foreach \a/\b in {58/-23,81/-25.3,95/-23.2,119/-24.8,
                      57/-4.5,77/-2.8,108/-5.2,128/-3.5,
                      65/15.5,86/17,106/14.7,132/16.9}
    \fill[black] (\a,\b) circle (1.75pt);
  \end{scope}
 \end{scope}
 \draw[ovparent] \ovsquare;
 \foreach \a/\b in {60/46,88/53,68/23,116/35,79/5,101/10,126/-4,74/-16,107/-14}
  \draw[black,fill=white,line width=.62pt] (\a,\b) circle (1.8pt);
 \draw[black,->] (109.5,-30)--(64.5,-41.22)
   node[below,midway,xshift=13pt]{$\operatorname{Proj}_\theta$};
 \node[anchor=east] at (-8,-23){$\operatorname{Proj}_\theta Z_\theta$};
 \fill[black] (158,30) circle (1.75pt);
 \node[right] at (164,30){$Z_\theta$};
 \draw[black,fill=white,line width=.62pt] (158,9) circle (1.8pt);
 \node[right] at (164,9){$Z\setminus Z_\theta$};
\end{tikzpicture}}

\newcommand{\drawTwoRefinements}{\begin{tikzpicture}[ovdiagram]
 \draw[ovparent] (0,0) rectangle (40,84);
 \draw[ovtube,fill=black!10] (2,84)--(10,84)--(37,0)--(29,0)--cycle;
 \sfdovhatchedcell{0}{0}{8}{16.8}
 \draw[black] (4,8)--(-14,22) node[left]{$T_x^d$};
 \draw[black] (29,15)--(49,25) node[right]{$T_{x+d}^0$};
 \node at (20,94){$T_x^0$};
 \draw[->,black,line width=.55pt] (54,52)--node[above]{rescale}(108,52);
 \draw[ovparent] (123,0) rectangle (207,84);
 \draw[ovtube,fill=black!10] (127.2,84)--(144,84)--(200.7,0)--(183.9,0)--cycle;
 \sfdovhatchedcell{123}{0}{139.8}{16.8}
 \node at (165,94){unit cube};
 \draw[black,dashed] (123,16.8)--(207,16.8);
 \draw[black] (132,9)--(132,-10)--(216,-10)
     node[right]{$\delta$-cube};
 \draw[black] (167,40)--(216,54)
     node[right]{$\delta\times 1$ tube};
 \draw[ovdim] (117,0)--node[left]{$1$}(117,84);
 \draw[ovdim] (-5,0)--node[left,pos=.6]{$R$}(-5,84);
 \node at (20,-10){$R^{1-x}$};
\end{tikzpicture}}

\newcommand{\drawAntidiagonal}{\begin{tikzpicture}[ovdiagram]
 \draw[ovrow] (0,22)--(126,22) node[midway,fill=white]{direction};
 \draw[ovcolumn] (-30,-2)--(-30,-79)
    node[midway,rotate=90,fill=white]{time};
 \draw[black,densely dotted,line width=.85pt] (155,3.5)--(-7,-77.5);
 \foreach \x/\y/\lab in {0/0/{T_x^0},74/0/{T_{x+d}^0},148/0/{T_{x+2d}^0},222/0/{\cdots},0/-37/{T_x^d},74/-37/{T_{x+d}^d},148/-37/{T_{x+2d}^d},0/-74/{T_x^{2d}},74/-74/{T_{x+d}^{2d}}}
    {\node[fill=white] at (\x,\y) {$\lab$};}
 \foreach \x/\y/\lab in {148/0/{T_{x+2d}^0},74/-37/{T_{x+d}^d},0/-74/{T_x^{2d}}}
    {\node[draw=black,line width=.65pt,fill=white,rounded corners=1.4pt,minimum height=20pt,minimum width=43pt] at (\x,\y) {$\lab$};}
 \foreach \x/\y in {0/0,74/0,148/0,0/-37,74/-37,0/-74}
    {\draw[ovrow] (\x+24,\y)--(\x+50,\y);
     \draw[ovcolumn] (\x,\y-12)--(\x,\y-25);}
 \draw[ovrow] (246,0)--(270,0);
 \node at (285,0) {$T_b^0$};
 \node at (222,-37) {$\cdots$};
 \node at (148,-74) {$\cdots$};
 \node at (74,-108) {$\vdots$};
 \node at (0,-108) {$\vdots$};
 \draw[ovrow] (172,-37)--(198,-37);
 \draw[ovrow] (98,-74)--(124,-74);
 \draw[ovcolumn] (74,-86)--(74,-97);
 \node[align=left,anchor=west,font=\footnotesize] at (184,-85)
 {marked entries\\[2pt] width $R^{1-x-2d}$};
\end{tikzpicture}}

\newcommand{\drawBoundarySteps}{\begin{tikzpicture}[ovdiagram]
  \node at (0,0){$T_x^s$};
  \draw[ovrow] (19,0)--(105,0) node[midway,above,font=\footnotesize]{direction};
  \node[ovtube,rounded corners=1.4pt,inner sep=3pt] at (157,0){$T_{x+d}^s\simeq V_{x+d}$};
  \draw[ovcolumn] (0,-11)--(0,-24);
  \node at (0,-36){$T_x^{s+d}$};
  \draw[ovcolumn] (0,-48)--(0,-61);
  \node[ovcell,dash pattern=on 2.4pt off 1.7pt,rounded corners=1.4pt,inner sep=3pt] at (0,-74){$T_x^{s+2d}\simeq V_x$};
  \node[left,font=\footnotesize] at (-19,-36){time};
  \node at (157,-36){time length $R^{2x+d}$};
  \node at (157,-74){time length $R^{2x}$};
  \draw[black,densely dotted,line width=.36pt] (26,-36)--(98,-36) (48,-74)--(98,-74);
\end{tikzpicture}}

\newcommand{\drawStripSelection}{\begin{tikzpicture}[ovdiagram]
 \node at (46,104){$\Theta_u$};
 \draw[ovparent] (0,0) rectangle (92,92);
 \draw[black,line width=.65pt] (0,42)--(92,50) (0,50)--(92,58);
 \foreach \x/\y in {26/18,34/76,68/72,69/19}
   {\draw[black,thin] (\x-3,\y-3) rectangle (\x+3,\y+3);
    \draw[black,fill=white,line width=.5pt] (\x,\y) circle(1.35pt);}
 \foreach \x/\y in {12/47,80/53}
   {\draw[black,line width=.72pt,fill=white] (\x-3,\y-3) rectangle (\x+3,\y+3);
    \fill[black] (\x,\y) circle(1.75pt);}
 \draw[ovdim] (0,-7)--node[below]{$R^{-u}$}(92,-7);
 \draw[black,thin,<-] (92,54)--(109,70) node[above]{$S$};
 \node at (154,104){$V_u\in\mathbb T'''_{u,\mathrm{non\text{-}con}}$};
 \node at (216,104){$V_{u+\sigma}$};
 \node at (293,104){continuations};
 \foreach \y in {86,70,22,6}{
   \draw[black,line width=.36pt] (160,46)--(216,\y);
   \foreach \j in {-4,0,4}{
     \draw[black,line width=.34pt] (216,\y)--(302,{\y+\j});
     \draw[black,fill=white,line width=.4pt] (302,{\y+\j}) circle(1.15pt);
   }
   \draw[black,fill=white,line width=.56pt] (216,\y) circle(1.95pt);
 }
 \foreach \y in {54,38}{
   \draw[black,line width=.88pt] (160,46)--(216,\y);
   \foreach \j in {-4,0,4}{
     \draw[black,line width=.72pt] (216,\y)--(302,{\y+\j});
     \fill[black] (302,{\y+\j}) circle(1.35pt);
   }
   \fill[black] (216,\y) circle(2.2pt);
 }
 \fill[black] (160,46) circle (2.5pt);
 \node at (231,-13){comparable numbers of continuations};
\end{tikzpicture}}

\begin{document}
\setlength{\abovedisplayskip}{7pt plus 2pt minus 2pt}
\setlength{\belowdisplayskip}{7pt plus 2pt minus 2pt}
\setlength{\abovedisplayshortskip}{3pt plus 2pt}
\setlength{\belowdisplayshortskip}{5pt plus 2pt minus 1pt}
\raggedbottom
\begin{abstract}
Let $1\leqslant\alpha\leqslant2$ and let $\mu$ be a positive $\alpha$-Frostman measure supported in the unit ball of $\R^3$. We prove that \[ \int_{|\xi|\leqslant1}|\widehat\mu(R\xi,R|\xi|^2)|^2\,d\xi \lesssim_{\alpha,\eps} R^{-(\alpha+2)/3+\eps}c_{\alpha}(\mu)\|\mu\| \] for every $\eps>0$ and $R\geqslant2$. This attains Du's upper bound~\cite[Theorem~1.2(c)]{Du} for the decay exponent when $1<\alpha<2$. We compare the branching of directions and initial times along paths of wave packets. Orthogonality at fixed times and projection estimates then control the number of initial wave packets in a tube. For the paraboloid in $\R^3$ we determine the sharp weighted $L^p$ extension exponent for $0<\alpha\leqslant3$ and $1\leqslant p\leqslant2$, answering Du~\cite[Question~2.2]{DuICM} in this range and Guth~\cite[Question~7.1]{Guth} when $p=2$. We also show that the supremum of the Hausdorff dimensions of divergence sets for the planar Schr\"odinger equation is $4-6s$ for data in $H^s(\R^2)$, $1/3<s<1/2$.
\end{abstract}
\maketitle

\section{Introduction}\label{sec:introduction}

\subsection{Fourier decay on the paraboloid}
Mean square decay of the Fourier transform of a measure along spheres enters the distance set problem \cite{Mattila}. Along the paraboloid it is closely related to the Schr\"odinger maximal problem \cite{Harris}. We study the truncated paraboloid $\mathbb P^2=P(B^2(0,1))$, where $P(\xi)=(\xi,|\xi|^2)$. Let $\mu$ be a finite complex Borel measure on $\R^d$. We write \[ \widehat\mu(\xi)=\int_{\R^d}e^{-2\pi i x\cdot\xi}\,d\mu(x), \quad \|\mu\|=|\mu|(\R^d). \]

\begin{definition}\label{def:decay}
For $0<\alpha\leqslant d$ let \[ c_\alpha(\mu)=\sup_{x\in\R^d,\,r>0} \frac{|\mu|(B(x,r))}{r^\alpha}. \] We call a positive Borel measure $\mu$ \emph{$\alpha$-Frostman} if $c_\alpha(\mu)<\infty$. We define $\beta(\alpha,\mathbb P^2)$ for $0<\alpha\leqslant3$ as the supremum of the exponents $\beta'$ for which \begin{equation}\label{eq:beta} \int_{|\xi|\leqslant1}|\widehat\mu(RP(\xi))|^2\,d\xi \lesssim_{\alpha,\beta'} R^{-\beta'}c_\alpha(\mu)\|\mu\| \end{equation} holds uniformly for $R\geqslant2$ and all $\alpha$-Frostman measures $\mu$ supported in $B^3(0,1)$.
\end{definition}

The known bounds for $1<\alpha<2$ are \begin{equation}\label{eq:known} \max\{1,2\alpha/3\}\leqslant\beta(\alpha,\mathbb P^2) \leqslant(\alpha+2)/3. \end{equation} The lower bound follows from stationary phase and either the fractal restriction estimate of Du and Zhang~\cite[Theorem~2.3]{DZ} or the weighted $L^3$ estimate of Du et al.~\cite[Theorem~1.4]{DGOWWZ}.

Du~\cite[Theorem~1.2(c) and Remark~1.5]{Du} proved the upper bound. The gap in \eqref{eq:known} is largest at $\alpha=3/2$, where $1\leqslant\beta(3/2,\mathbb P^2)\leqslant7/6$. We attain Du's bound throughout this range.

\begin{theorem}\label{thm:result}
Let $1\leqslant\alpha\leqslant2$ and $0\leqslant\chi\in C_c^\infty(\R^2)$. Let $\mu$ be a finite complex Borel measure supported in $B^3(0,1)$ such that $|\mu|$ is $\alpha$-Frostman. Then for every $\eps>0$ and $R\geqslant2$, \begin{equation}\label{eq:result} \int_{\R^2}|\widehat\mu(RP(\xi))|^2\chi(\xi)\,d\xi \lesssim_{\alpha,\eps,\chi} R^{-(\alpha+2)/3+\eps}c_\alpha(\mu)\|\mu\|. \end{equation} If $\chi\not\equiv0$, the exponent $(\alpha+2)/3$ is optimal even for positive measures. In particular, $\beta(\alpha,\mathbb P^2)=(\alpha+2)/3$.
\end{theorem}

For $1<\alpha<2$, it remains open whether \eqref{eq:result} holds with $\eps=0$. At $\alpha=1$ one can replace $R^\eps$ by $\log R$. This loss is necessary for every nonzero $\chi$, even for positive measures (Section~\ref{sec:decay}). At $\alpha=2$, the distribution estimate of OpenAI~\cite{OAI} yields \eqref{eq:result} with $\eps=0$ by duality.

Stationary phase and a small ball example give $\beta(\alpha,\mathbb P^2)=\alpha$ for $0<\alpha\leqslant1$ (Section~\ref{sec:decay}). Du~\cite[Corollary~1.4]{Du} proved that $\beta(\alpha,\mathbb P^2)=2\alpha/3$ for $2\leqslant\alpha<3$.

\subsection{Schr\"odinger maximal estimates and divergence sets}
For $0<\alpha<2$ let $s_2^{\max}(\alpha)$ be the infimum of the exponents $s'$ for which \begin{equation}\label{eq:maximal} \int_{\R^2}\sup_{0<t<1}|e^{it\Delta}f(x)|\,d\mu(x) \lesssim_{\alpha,s'}R^{s'}\big(c_\alpha(\mu)\|\mu\|\big)^{1/2}\|f\|_2 \end{equation} holds uniformly for $R\geqslant2$, $f\in\mathcal S(\R^2)$ with $\supp\widehat f\subset B^2(0,R)$ and all $\alpha$-Frostman measures $\mu$ supported in $B^2(0,1)$. Harris \cite[Theorem~1.1(iv)]{Harris} proved that $2s_2^{\max}(\alpha)+\beta(\alpha,\mathbb P^2)=2$.

See \cite{BBCR,LR} for the relation between maximal estimates and divergence sets. Let $f\in H^s(\R^2)$ and $Q_N=[-N,N]^2$. Following \cite[(40)--(41)]{LP}, we use the truncations with side length $2N$ and time parameter $4\pi t$, \[ S_N(t)f(x)=\int_{Q_N}e^{2\pi i x\cdot\xi-4\pi^2it|\xi|^2} \widehat f(\xi)\,d\xi. \] Let $u(x,t)=\lim_{N\to\infty}S_N(t)f(x)$ whenever the limit exists. The \emph{divergence set} is \[ D(f):=\left\{x\in\R^2: \lim_{t\to0^+}u(x,t)\neq u(x,0)\right\}. \] For $s>0$, let \[ \alpha_2(s)=\sup_{f\in H^s(\R^2)}\dim_{\mathrm H}D(f). \]

Du, Guth and Li \cite{DGL} proved almost everywhere convergence for $s>1/3$, the threshold in Bourgain's example \cite{Bourgain}. When $1/3<s<1/2$, the example of Luc\`a and Ponce-Vanegas \cite[Theorem~1]{LP} gives $\alpha_2(s)\geqslant4-6s$ (see also \cite[Theorem~1.1]{EP}). The upper bound $\alpha_2(s)\leqslant3-3s$ follows from \cite[Remark~1.3]{DGLZ} and \cite[Theorem~2.4]{DZ}. We settle the planar case of the divergence set problem posed in \cite[Section~2.1]{DuICM}.

\begin{theorem}\label{cor:max}
For $1\leqslant\alpha<2$ and $1/3<s<1/2$ we have \[ s_2^{\max}(\alpha)=\frac{4-\alpha}{6},\quad \alpha_2(s)=4-6s. \]
\end{theorem}

\subsection{Weighted \texorpdfstring{$L^p$}{Lp} extension estimates}
For compactly supported $f\in L^2(\R^2)$, let \[ Ef(z,t)=\int_{\R^2}e^{2\pi i(z\cdot\xi+t|\xi|^2)}f(\xi)\,d\xi. \] For $0<\alpha\leqslant3$ and $1\leqslant p<\infty$ let $\gamma(3,\alpha,p)$ be the infimum of the exponents $\gamma'$ for which \begin{equation}\label{eq:weighted} \|Ef\|_{L^p(d\nu)} \lesssim_{\alpha,p,\gamma'} R^{\gamma'}\|f\|_2 \end{equation} holds for $R\geqslant2$, $\supp f\subset B^2(0,1)$ and all positive Borel measures $\nu$ supported in a ball of radius $R$ in $\R^3$ satisfying \begin{equation}\label{eq:weight} \nu(B(x,r))\leqslant r^\alpha\quad\text{for all }x\in\R^3\text{ and }r\geqslant1. \end{equation} Du~\cite[Question~2.2]{DuICM} gives equivalent formulations for weights $H\,dx$ and unions of lattice unit cubes. Guth~\cite[Question~7.1]{Guth} takes $p=2$, assumes $c_\alpha(\nu)\leqslant1$ and uses surface measure on $\mathbb P^2$.

\begin{theorem}\label{cor:guth}
For $0<\alpha\leqslant3$ and $1\leqslant p\leqslant2$ we have \[ \gamma(3,\alpha,p)=\frac{\alpha}{p}-\frac{\beta(\alpha,\mathbb P^2)}2 =\begin{cases} \dfrac{\alpha}{p}-\dfrac{\alpha}{2},&0<\alpha\leqslant1,\\[7pt] \dfrac{\alpha}{p}-\dfrac{\alpha+2}{6},&1<\alpha<2,\\[7pt] \dfrac{\alpha}{p}-\dfrac{\alpha}{3},&2\leqslant\alpha\leqslant3. \end{cases} \] For $1<\alpha<2$ and $2<p<3$ we have \[ \max\left\{0,\frac{\alpha}{p}-\frac{\alpha+2}{6}\right\} \leqslant\gamma(3,\alpha,p) \leqslant2(\alpha-1)\left(\frac1p-\frac13\right). \] Requiring $\nu\ll dx$ and $c_\alpha(\nu)\leqslant1$ leaves the infimum unchanged.
\end{theorem}

The first assertion is new for $1<\alpha<2$. For $3/2<\alpha<2$, Du~\cite[p.~3195]{DuICM} expects $\gamma(3,\alpha,p)=0$ for some $p<3$. The lower bound then forces $p\geqslant6\alpha/(\alpha+2)$.

\subsection{Notation}\label{sec:notation}
We allow equality in $A\subset B$ and omit the dimension in $B^d(x,r)$ when clear. A strip of width $r$ is the closed $r$-neighborhood of a line in $\R^2$. We write $t_+=\max\{t,0\}$. Dyadic cubes are half-open. We round side lengths to comparable dyadic numbers. For $0<\alpha\leqslant d$ and $R>0$, let $\mu_R(A)=R^\alpha\mu(R^{-1}A)$ for Borel $A\subset\R^d$. Then $c_\alpha(\mu_R)=c_\alpha(\mu)$ and $\widehat{\mu_R}(\xi)=R^\alpha\widehat\mu(R\xi)$. We write $\widehat\mu(RP)$ for $\xi\mapsto\widehat\mu(RP(\xi))$.

We write $A\lesssim B$ if $A\leqslant CB$ and $A\sim B$ if $A\lesssim B$ and $B\lesssim A$. The implicit constants may depend on $\alpha$ and the fixed support and cutoff bounds, but are independent of the scale and the measure. We write $A\lessapprox B$ if $A\lesssim_\eps R^\eps B$ for every $\eps>0$, and $A\approx B$ if $A\lessapprox B$ and $B\lessapprox A$. We use $\RapDec(R)$ for a quantity bounded in modulus by $C_N R^{-N}$ for every $N>0$.

\begingroup
\raggedbottom
\section{An overview of the proof}\label{ov:section}

We show that for $1<\alpha\leqslant2$ the exponent $\beta=\beta(\alpha,\mathbb P^2)$ satisfies \begin{equation}\label{ov:goal} \beta\geqslant 1+(\alpha-\beta)/2. \end{equation}

We may assume $\beta<\alpha$. By Definition~\ref{def:decay}, at arbitrarily large scales $R$ we can find an $\alpha$-Frostman measure $\nu$ supported in $B(0,R)$ with $c_\alpha(\nu)\leqslant1$ such that \begin{equation}\label{ov:extremal} \int_{|\xi|\leqslant1}|\widehat\nu(P(\xi))|^2\,d\xi \approx R^{\alpha-\beta}\|\nu\|. \end{equation} On restricting $\nu$ to a ball of radius $1\leqslant r\leqslant R$, the upper bound holds with $r$ in place of $R$.

\subsection{Wave packets and time intervals}
First take $\alpha=3/2$, so \eqref{ov:goal} reads $\beta\geqslant7/6$. In Du's example~\cite{Du}, $\nu$ is Lebesgue measure on the $cR^{1/2}\times c\times c$ boxes centered at $(0,mR^{1/3},nR^{2/3})$ in $B(0,R)$. When $\xi$ lies in one of the $cR^{-1/2}\times cR^{-1}$ rectangles about $(0,kR^{-1/3})$ in the unit disk, the phase $z\cdot\xi+t|\xi|^2$ is within $O(c)$ of an integer ($m,n,k\in\mathbb Z$). Thus $|\widehat\nu(P(\xi))|\sim \|\nu\|$ there if $c$ is small. Since $\|\nu\|\sim R^{3/2}$ and the rectangles have total area $\sim R^{-7/6}$, they contribute $\sim R^{1/3}\|\nu\|$ to \eqref{ov:extremal}.

By duality and Cauchy--Schwarz, $\int |Ef|^2\,d\nu\gtrsim R^{1/3}$ for some $\|f\|_2=1$. A normalized wave packet has size $O(R^{-1/2})$ on a tube covered by $O(R^{1/2})$ balls of radius $R^{1/2}$, so the diagonal terms contribute only $O(R^{1/4})$. To study the overlap, observe that a tube of direction $(-2\xi,1)$ through $(z,t)$ and $(z',t')$ with $t\ne t'$ satisfies \begin{equation}\label{ov:twopoints} \left|\xi+\frac{z-z'}{2(t-t')}\right| \lesssim\frac{R^{1/2}}{|t-t'|}. \end{equation} When $|t-t'|=R^{2/3}$ the disk can contain $R^{1/3}$ collinear frequencies at spacing $R^{-1/2}$ but only $O(R^{1/6})$ at Du's spacing $R^{-1/3}$. Thus the time separation dictates the scale at which to count directions.

\smallskip
\noindent\textbf{Multiscale wave packet decomposition.} We return to general $\alpha$. Let $b=1/2$. At level $x$ a wave packet $V_x$ has dimensions $R^x\times R^{2x}$ and frequency square $\Theta_x$ of side $R^{-x}$. Expanding the coefficients $c_x^\circ(V)=\int\phi_V\,d\nu$ from $b$ down to $0$ in steps of $\sigma$ gives paths \[ v=V_0\leftrightarrow V_\sigma\leftrightarrow\cdots \leftrightarrow V_b=w . \] Along a path from $v$ to $w$ the frequency squares shrink and the time intervals grow.

To select wave packets with comparable coefficients we must allow for cancellation. We split each coefficient among the contributing families in proportion to the moduli of their partial sums, preserving its phase.

\par\smallskip
\noindent\begin{minipage}{\linewidth}
\textbf{Selection and uniformization.} By dyadic pigeonholing we retain families $\mathbb T'_x$ with coefficients $c_x$ accounting for \eqref{ov:extremal}. Let $E^{\mathrm{pre}}$ and $E$ be the path families before and after uniformization. Given labels or tuples of labels $X,Y$, let $E_q=\{\pi\in E:X(\pi)=q\}$. In $(X,Y)(E)$ each pair is counted once. To count paths, take $Y(\pi)=\pi$.
\begin{sfdovproperties}
\item\label{ov:wp:coeff} For each $x$, $|c_x(V)|\approx\mu_x$ for all $V\in\mathbb T'_x$.

\item\label{ov:wp:branch} At level $x<b$, $\#V_{x+\sigma}(E_V)$ is roughly constant over $V\in V_x(E)$, and $\#V_x(E_T)$ over $T\in V_{x+\sigma}(E)$.

\item\label{ov:wp:refinement} More generally, $\displaystyle \#Y(E_q)\approx\frac{\#(X,Y)(E)}{\#X(E)}$ for every $q\in X(E)$.

\item\label{ov:wp:multiplicity} $\#E_q\gtrapprox\#E^{\mathrm{pre}}_q$ for every $q\in X(E)$.
\end{sfdovproperties}
\end{minipage}\par\medskip

We take subsequential limits of base-$R$ logarithms as $R\to\infty$ and then $\sigma\to0$. Given $v$, the square $\Theta_x$ determines $V_x$ up to negligible losses. Let $\#\Theta_x(E_v)\approx R^{A(x)}$. By \eqref{ov:wp:refinement} each such square has about $R^{A(y)-A(x)}$ descendants at level $y>x$.

Conversely, $T\in V_y(E)$ determines the level $x$ square $\Theta_x$, but its predecessors may differ in both position and time. Let $\#V_x(E_T)\approx R^{D(y)-D(x)}$.

\begin{Question}\label{ov:q:times}
Can spatial branching alone account for the energy gain in \eqref{ov:extremal}?
\end{Question}

At fixed time Plancherel controls the sum over positions. Energy growth therefore forces the predecessors of \emph{each} $w$ to occupy many time intervals. Let $I_s$ be the dyadic interval of length $\sim R^{-s}$ containing the initial time divided by $R$, and let $\#I_s(E_w)\approx R^{L(s)}$. The three branching functions $A,D,L$ vanish at zero and are nondecreasing with Lipschitz constants $2,4,1$, respectively.

Let $L_x=\sum_{V\in\mathbb T'_x}|c_x(V)|$. By \eqref{ov:wp:coeff} the energy $\mathcal E_x=L_x^2/\#\mathbb T'_x$ is comparable to the sum of squared coefficients. Since the growth may vary with the scale, we record the energy at each level by $\mathcal E_x\approx R^{2Q(x)}\|\nu\|$. The local bound at radius $R^{2x}$ gives \begin{equation}\label{ov:energy} Q(x)\leqslant(\alpha-\beta)x \end{equation} with equality at $b$ by \eqref{ov:extremal}.

\medskip
\noindent\textbf{Claim 1.} \emph{Let $x<y$ and $T\in V_y(E)$. The fraction of level $x$ predecessors of $T$ in any time interval of length $R^{2x}$ is $\lessapprox\mathcal E_x/\mathcal E_y$. In particular,} \begin{equation}\label{ov:slices} R^{2(Q(y)-Q(x))}\lessapprox\#I_{1-2x}(E_T)\lesssim R^{2(y-x)}. \end{equation} For adjacent levels, Cauchy--Schwarz over the occupied pairs $(T,I_{1-2x})$ and Plancherel in space at fixed time give, at the level of exponents, $L_{x+\sigma}^2\lessapprox\#(V_{x+\sigma},I_{1-2x})(E)\,\mathcal E_x$. Since $\#V_{x+\sigma}(E)\leqslant\#\mathbb T'_{x+\sigma}$, \eqref{ov:wp:refinement} gives $\gtrapprox\mathcal E_{x+\sigma}/\mathcal E_x$ intervals per $T$, with comparable numbers of predecessors in each. Each interval determines its ancestors, so the energy ratios telescope upon iteration. Taking $y=b$ and $s=1-2x$ gives \begin{equation}\label{ov:time} L(s)\geqslant2(Q(b)-Q(x))\geqslant(\alpha-\beta)s. \end{equation}

\subsection{Counting initial wave packets}
Each of the $R^{A(b)}$ final wave packets $w$ through a fixed unit cube $v$ has $R^{D(b)}$ starting points. To use the Frostman bound we must count distinct starting points.

The tubes may overlap substantially near $v$. Fix a small $s>0$. By \eqref{ov:time} and \eqref{ov:wp:refinement} the starting points on each $w$ occupy $\gtrapprox R^{(\alpha-\beta)s}$ time intervals of length $R^{1-s}$, with comparable numbers in each. We may thus discard the points within time $R^{1-s}$ of $v$. Elsewhere, \eqref{ov:twopoints} confines the possible directions to a disk of radius $O(R^{-b+s})$, so the multiplicity is $\lessapprox R^{A(b)-A(b-s)}$. Letting $s\to0$, we obtain \begin{equation}\label{ov:return} \#\bigg(\bigcup_{w\in V_b(E_v)}V_0(E_w)\bigg) \approx R^{A(b)+D(b)} . \end{equation} In Du's example $v$ sees $R^{1/3}$ directions. On each of the $R^{1/3}$ time slices a tube meets $R^{1/6}$ rows of length $R^{1/2}$. Thus the tubes through $v$ meet at most $R^{1/2}$ of the $R^{2/3}$ rows per slice, and \eqref{ov:return} counts only $R^{4/3}$ of the $R^{3/2}$ initial wave packets.

\begin{Question}\label{ov:q:gain}
How can we recover the missing factor $R^{1/6}$?
\end{Question}

Moving $v$ can produce new tubes even in a fixed direction. At scale $x$, group the tubes through $v$ with frequencies in a square $\Theta_x$ centered at $\xi_x$. They lie in a tube $T_x^0$ of width $R^{1-x}$ and length $R$. Fix $T\in T_x^0(E)$. The gain from varying $v$ in $T$, relative to \eqref{ov:return} restricted to $\Theta_x$, is \begin{equation}\label{ov:ratio} \frac{\#V_0(E_T)}{R^{A(b)-A(x)+D(b)}}. \end{equation} At $x=b$ the ratio is $\approx1$. In Du's example it reaches $R^{1/6}$ at $x=0$.

\begin{sfdovpanel}
Rescale $T$ to a unit cube (Figure~\ref{ov:figscale}). When $0\leqslant s\leqslant b-x$, the image $\widetilde w$ of $w$ crosses $O(1)$ cubes of side $R^{-s}$ per time interval of length $R^{-s}$. Its starting points occupy about $R^{L(s)}$ such cubes.
\par\smallskip\centering
\drawTimeBox
\par\caption{Time is vertical. The shaded cube pulls back to $T_x^s$.} \label{ov:figscale}
\end{sfdovpanel}

\noindent Call a cube and a tube incident if some path has both labels. In each occupied cube choose one incident $w$. By \eqref{ov:wp:refinement} this $w$ alone accounts for about $R^{D(b)-L(s)}$ starting points in the cube. Hence \begin{equation}\label{ov:cubecount} \frac{\#V_0(E_T)}{R^{A(b)-A(x)+D(b)}} \gtrapprox\frac{\#T_x^s(E_T)}{R^{A(b)-A(x)+L(s)}} . \end{equation} Choose $s=b-x$ so that a cube is as wide as $\widetilde w$. It meets only $O(1)$ tubes of a given direction. To count the parallel translates, let $Z$ be the occupied cube centers and $Z_\theta$ those incident to tubes with frequency square $\theta$ at level $b$. Let $\xi_\theta$ be its center in the coordinates $R^x(\xi-\xi_x)$.

\begin{sfdovpanel}
Projection onto $(-2\xi_\theta,1)^\perp$ sends the $R^{L(s)}$ centers on each such tube into one disk of radius $O(R^{-s})$ (Figure~\ref{ov:figproj}). Writing $|\cdot|_\rho$ for the covering number at scale $\rho$, we obtain \begin{equation}\label{ov:proj} |\operatorname{Proj}_\theta Z_\theta|_{R^{-s}} \lessapprox\frac{\#T_x^s(E_T)}{R^{L(s)}} . \end{equation}
\par\smallskip\centering
\drawParallelProjection
\par\caption{Only centers in $Z_\theta$ enter the projection along the tubes.} \label{ov:figproj}
\end{sfdovpanel}

\noindent By \eqref{ov:cubecount} and \eqref{ov:proj}, a \emph{single} projection gives a gain in \eqref{ov:ratio} if it needs more than $R^{A(b)-A(x)}$ disks. In Du's example at $x=0$, the rows in a full time slice fill a unit segment at resolution $R^{-1/2}$. Its projection alone requires $\sim R^{1/2}$ disks. Dividing by the $R^{1/3}$ directions through $v$ gives $R^{1/6}$.

\subsection{Two-parameter tubes}
In general we need a lower bound for at least one projection in \eqref{ov:proj}. At resolution $R^{-(b-x)}$ this requires control of the distribution of directions throughout $[x,b]$. Differentiability of $A$ gives only local control. At almost every $x$, $A(x+u)-A(x)=A'(x)u+o(d)$ uniformly for $0\leqslant u\leqslant d$.

\begin{sfdovpanel}
We therefore stop at $x+d$. Let $\delta=R^{-d}$. A $\delta$-tube in the rescaled cube pulls back to $T_{x+d}^0$ and a $\delta$-cube to $T_x^d$ (Figure~\ref{ov:figrefine}). Their lengths are $R$ and $R^{1-d}$, respectively.
\par\smallskip\centering
\drawTwoRefinements
\par\caption{Both refinements give width $R^{1-x-d}$.} \label{ov:figrefine}
\end{sfdovpanel}

\noindent Only the second refinement shortens the time interval, so we need two parameters to iterate. Let $(z_0,t_0)$ be the initial point divided by $R$. Given $x,s\geqslant0$ with $2x+s\leqslant1$, let \[ T_x^s=\big(\Theta_x,I_s,[z_0+2t_0\xi_x]_{R^{-x-s}}\big), \] where brackets denote a dyadic square. This tube has dimensions $R^{1-x-s}\times R^{1-s}$. Let $\#V_0(E_T)\approx R^{\Phi(x,s)}$ for $T\in T_x^s(E)$. At $s=1-2x$ we recover the wave packet $V_x$ up to negligible losses, so \begin{equation}\label{ov:trace} \Phi(x,1-2x)=D(x). \end{equation}

\begin{sfdovpanel}
Both refinements are available in $T_x^s$ when $2(x+d)+s\leqslant1$. After rescaling, $T_x^{s+d}$ is a $\delta$-cube and $T_{x+d}^s$ a $\delta$-tube (Figure~\ref{ov:figgrid}).
\par\smallskip\centering
\drawAntidiagonal
\par\caption{The marked tubes on one antidiagonal have the same width.} \label{ov:figgrid}
\end{sfdovpanel}

\noindent Fix $T\in T_x^s(E)$. Count the incident pairs $(T',Q)\in(T_{x+d}^s,T_x^{s+d})(E_T)$ first by tubes and then by cubes. By \eqref{ov:wp:refinement}, \[ \frac{\#T_x^{s+d}(E_T)} {\#T_x^{s+d}(E_{(T,T')})} \approx \frac{\#T_{x+d}^s(E_T)} {\#T_{x+d}^s(E_{(T,Q)})} . \] The common ratio $R^{G_d(x,s)}$ bounds each projection from above, as in \eqref{ov:proj}.

Up to bounded multiplicity, the first denominator counts occupied time intervals on one tube. Let its exponent be $C_d(x,s)$. Since the cubes partition the initial wave packets, \begin{equation}\label{ov:timeinc} \Phi(x,s)-\Phi(x,s+d)=G_d(x,s)+C_d(x,s). \end{equation} Let $R^{A(x+d)-A(x)+B_d(x,s)}$ denote the second denominator, the number of directions through one cube. In the sum over tubes each $v$ occurs about $R^{A(x+d)-A(x)}$ times. This factor cancels, leaving only the extra directions obtained by varying $v$ in the cube. Thus \begin{equation}\label{ov:dirinc} \Phi(x,s)-\Phi(x+d,s)=G_d(x,s)+B_d(x,s). \end{equation}

\subsection{Summing along antidiagonals}
Let $h=\max\{x:A(x)=0\}$. The tube $T_h^0$ retains the full direction exponent $A(b)$. By \eqref{ov:trace}, \eqref{ov:ratio} at $h$ has exponent $\Phi(h,0)-\Phi(b,0)-A(b)$. Summing \eqref{ov:dirinc} along the top row alone misses the finer time scales in \eqref{ov:time}.

\begin{Question}\label{ov:q:rows}
How can projections in lower rows improve the bound for $\Phi(h,0)-\Phi(b,0)$?
\end{Question}

Compare the two ways of going from $(x,s)$ to $(x+d,s+d)$. A narrower tube meets no more time intervals, so $C_d$ is nonincreasing in $x$. Substituting \eqref{ov:timeinc} and \eqref{ov:dirinc} gives \begin{equation}\label{ov:exchange} G_d(x,s+d)-G_d(x+d,s)\leqslant B_d(x,s)-B_d(x,s+d). \end{equation} Since a smaller cube sees no more directions, $B_d$ is nonincreasing in $s$. Thus replacing $B_d(x,0)$ by $B_d(x,d)$ lets us use the larger of $G_d(x+d,0)$ and $G_d(x,d)$ in the top row. Iterating, we can take the maximum on each antidiagonal. For $d=2^{-n}$ let \[ m_d(u)=\max_{0\leqslant kd\leqslant u-h}G_d(u-kd,kd), \] where $h\leqslant u\leqslant b-d$ and $k\in\mathbb Z$. Each difference $B_d(x,s)-B_d(x,s+d)$ occurs only on the antidiagonal $u=x+s+d$. Thus the cost of replacing $G_d(u,0)$ by $m_d(u)$ telescopes down the columns. When $(b-h)/d\in\mathbb Z$ we obtain \[ \Phi(h,0)-\Phi(b,0)\geqslant \sum_{x=h,h+d,\ldots,b-d}\big(m_d(x)+B_d(x,b-x-d)\big). \]

In column $x+d$ the sum stops at $s_*=b-x-d$, halfway to $V_{x+d}$. Since $B_d(x,s_*)\geqslant B_d(x,2s_*)$, we can pass to the wave packet at $2s_*=1-2(x+d)$, where Claim~1 controls time branching.

Let $m(u)=\liminf_{n\to\infty}m_d(u)/d$ and $B(x)=\liminf_{n\to\infty}B_d(x,1-2(x+d))/d$. We average over translates of the mesh and apply Fatou's lemma.

\medskip
\noindent\textbf{Claim 2.} \emph{The exponent of \eqref{ov:ratio} at $x=h$ satisfies} \begin{equation}\label{ov:star} \Phi(h,0)-D(b)-A(b) \geqslant \int_h^b(m-A')+\int_h^b B . \end{equation}

\subsection{The two terms in the counting estimate}
The first integral compares projections with the direction count at one $v$. Rescale $T_x^s$ to unit size. Let $Z$ be the occupied $\delta$-cube centers and $\Theta(z)$ the rescaled level $x+d$ directions through the cube at $z$. Let $\Theta=\bigcup_{z\in Z}\Theta(z)$ and $Z_\theta=\{z\in Z:\theta\in\Theta(z)\}$. With $e=-\partial_s\Phi(x,s)$ and $p=A'(x)$, the following hold for almost every $(x,s)$.

\par\smallskip\noindent\begin{minipage}{\linewidth}
\begin{sfdovhypotheses}
\item\label{ov:p:points} $Z$ is a $(\delta,e)$-Frostman set with $\#Z\approx\delta^{-e}$.
\item\label{ov:p:directions} $\Theta(z)$ is a $(\delta,p)$-Frostman set for every $z\in Z$.
\item\label{ov:p:uniform} $\#\Theta(z)\approx\#\Theta$ for every $z\in Z$.
\end{sfdovhypotheses}
\end{minipage}\par\smallskip

Differentiability of $\Phi$ gives about $r^{-e}$ occupied $r$-cubes at each scale $\delta\leqslant r\leqslant1$. By \eqref{ov:wp:refinement} they contain comparable numbers of initial wave packets. Likewise, the directions through a fixed $v$ are spread evenly over about $r^{-p}$ frequency squares of side $r$. Averaging over $v$ gives \eqref{ov:p:directions}.

At $r=\delta$, \eqref{ov:p:directions} gives $\#\Theta(z)\gtrapprox\delta^{-p}$, but the parent tube may have many more directions. The drop in the direction exponent from parent to cube is $B_d(x,s-d)-B_d(x,s)$ for $s\geqslant d$. Its integral in $s$ is at most $2d^2$ by monotonicity and $0\leqslant B_d\leqslant2d$. Dividing by $d$ and summing over dyadic $d$ shows that the drop is $o(d)$ almost everywhere, giving \eqref{ov:p:uniform}.

Let $\lambda=\limsup_{n\to\infty}C_d(x,s)/d$. Along a subsequence realizing this limit each tube meets about $\delta^{-\lambda}$ occupied cubes. The argument of \eqref{ov:proj} gives \begin{equation}\label{ov:config} \max_{\theta\in\Theta}|\operatorname{Proj}_\theta Z_\theta|_\delta \lessapprox\delta^{-(e-\lambda)} . \end{equation}

\medskip
\noindent\textbf{Ingredient 1 (First projection estimate).} \emph{Under assumptions \eqref{ov:p:points}--\eqref{ov:p:uniform}, any configuration satisfying \eqref{ov:config} with $p,\lambda>0$ must have} \begin{equation}\label{ov:first} e-\lambda-p\geqslant\min\{(1-p)_+,\lambda\}. \end{equation} As in \eqref{ov:twopoints}, two centers at distance $r$ can project to the same $\delta$-square only for frequencies in a disk of radius $O(\delta/r)$. Counting such pairs using \eqref{ov:p:points}--\eqref{ov:p:uniform} gives $e-\lambda\geqslant p$. This suffices if $e-\lambda\geqslant1$. Otherwise $p<1$ and, since a tube meets $O(\delta^{-1})$ cubes, $e<2$. A reduction to the planar theorem of Ren and Wang~\cite{RW} gives $e-\lambda\geqslant\min\{e,1,(e+p)/2\}$. Only $(e+p)/2$ is possible, giving \eqref{ov:first}.

Suppose $x+s+d\leqslant b$. Over $I_s$ a final wave packet lies in boundedly many $T_{x+d}^s$, so $C_d(x,s)\geqslant L(s+d)-L(s)$ and $\lambda\geqslant L'(s)$. By \eqref{ov:timeinc}, $e-\lambda=\liminf_{n\to\infty}G_d(x,s)/d$. Maximizing along antidiagonals in \eqref{ov:first} gives \begin{equation}\label{ov:local} m(x+s)-A'(x)\geqslant\min\{(1-A'(x))_+,L'(s)\} \end{equation} for a.e.\ $h<x<x+s<b$ with $A'(x)L'(s)>0$. Here we pass from the mesh by density, using the uniform Lipschitz bound for $G_d$.

The bound \eqref{ov:time} controls only averages of $L'$. In Du's example $L'(s)=0$ for $s>1/3$. Even when $L'(s)$ is large, \eqref{ov:local} compares $m(u)$ with $A'(u-s)$ at $u=x+s$, whereas \eqref{ov:star} subtracts $A'(u)$. This suggests adding superlevel sets. If $A'(x)+L'(s)$ exceeds a given height below $1$, so does $m(x+s)$ for almost every pair in \eqref{ov:local}.

\medskip
\noindent\textbf{Ingredient 2 (Addition on the line).} \emph{There exists $a\in[h,b]$ such that} \begin{equation}\label{ov:split} \int_h^b(m-A')\geqslant(\alpha-\beta)(a-h)+\int_a^b(1-A')_+ . \end{equation} Apply a functional form of Macbeath's addition theorem~\cite{Macbeath,MacCorr} to \eqref{ov:local}, using $A(x)>0$ for $x>h$ and the lower bound $\alpha-\beta$ in \eqref{ov:time} for the average of $L'$ on each initial interval.

Adding $A(b)$ to both sides gives $\int_h^b m\geqslant(\alpha-\beta)(a-h)+A(a)+\int_a^b\max\{1,A'\}$.

\begin{sfdovpanel}
To estimate the second integral in \eqref{ov:star}, we combine $B$ with $D'$. Let $s=1-2(x+d)$. From $T_x^s$ one direction step reaches $V_{x+d}$, while two time steps reach $V_x$ (Figure~\ref{ov:figboundary}).
\par\smallskip\centering
\drawBoundarySteps
\par\caption{The second time step accounts for the last difference in \eqref{ov:half}.} \label{ov:figboundary}
\end{sfdovpanel}

\noindent Subtracting \eqref{ov:timeinc} from \eqref{ov:dirinc} cancels $G_d$. By \eqref{ov:trace} at the two endpoints, \begin{equation}\label{ov:half} B_d(x,s)+D(x+d)-D(x) =C_d(x,s)+\Phi(x,s+d)-\Phi(x,s+2d). \end{equation} The first step counts time intervals on one tube. More generally, $V_y$ determines $T_{x+t}^{1-2y}$ up to negligible losses for $0<t\leqslant y-x$. Since $1-2y+t=1-2(y-t/2)$, Claim~1 gives \[ C_t(x,1-2y)\geqslant2\big(Q(y)-Q(y-t/2)\big). \] At $(y,t)=(x+d,d)$ we get $C_d(x,s)\geqslant dQ'(x)+o(d)$. Letting $t\to0$ gives, for a.e.\ $y>x$, \begin{equation}\label{ov:lambda} \lambda(x,1-2y)\geqslant Q'(y). \end{equation} The second step counts \emph{all} occupied cubes in $T_x^{s+d}$. At the boundary $s+2d=1-2x$ the derivative $\partial_s\Phi$ need not exist. We therefore integrate $e=-\partial_s\Phi$ over the last step. With $s'=1-2y$, this gives \begin{equation}\label{ov:avg} B(x)+D'(x)\geqslant Q'(x) +\liminf_{n\to\infty}\frac2d\int_x^{x+d/2}e(x,1-2y)\,dy . \end{equation}

At almost every $x$ with $p=A'(x)>0$ and $Q'(x)>0$, the set $\{y:Q'(y)>0\}$ has density one. Apply Ingredient~1 there with \eqref{ov:lambda}. By Lebesgue differentiation, \eqref{ov:avg} gives $B+D'\geqslant p+3Q'$ if $p+Q'\leqslant1$ and $B+D'\geqslant\max\{1,p\}+2Q'$ otherwise.

\begin{samepage}
To compare $D'$ with $Q'$ we return to the wave packet expansion. Let $\Delta A=A(y)-A(x)$ on $[x,y]$, and likewise for $D,Q$. Counting the edges between $\mathbb T'_x$ and $\mathbb T'_{x+\sigma}$ gives \begin{equation}\label{ov:pairs} \#\mathbb T'_{x+\sigma}/\#\mathbb T'_x\approx R^{\Delta A-\Delta D}. \end{equation}
\end{samepage}
Up to negligible errors, the expansion before selection is \[ c_{x+\sigma}^\circ(T)=\sum_{V\leftrightarrow T}M_{x,x+\sigma}(V,T)c_x^\circ(V). \] On the selected families each $T$ has $\lessapprox R^{\Delta D}$ predecessors and each $V$ about $R^{\Delta A}$ successors. Since $|M_{x,x+\sigma}(V,T)|\lesssim R^{-\sigma}$, Cauchy--Schwarz gives $\mathcal E_{x+\sigma}\lessapprox R^{\Delta A+\Delta D-2\sigma}\mathcal E_x$. Summing over steps yields, for all $x<y$, \begin{equation}\label{ov:balance} \Delta A+\Delta D\geqslant2(y-x)+2\Delta Q. \end{equation}

In particular $A'+D'\geqslant2+2Q'$. By \eqref{ov:slices}, $x-Q(x)$ is nondecreasing, so $\int_a^b Q'\geqslant Q(b)-Q(a)\geqslant(\alpha-\beta)(b-a)$ by \eqref{ov:energy}. Thus one more copy of $Q'$ suffices.

\medskip
\noindent\textbf{Claim 3.} \emph{To prove \eqref{ov:goal} it suffices to show that, almost everywhere on $[a,b]$,} \begin{equation}\label{ov:target} B+D'+\max\{1,A'\}\geqslant2+3Q'. \end{equation}

\begin{proof}
Substitute \eqref{ov:split} in \eqref{ov:star} and use $B\geqslant0$ on $[h,a]$ to get \[ \Phi(h,0)\geqslant(\alpha-\beta)(a-h)+A(a)+D(a) +\int_a^b\big(B+D'+\max\{1,A'\}\big). \] Apply \eqref{ov:balance} on $[0,a]$ and \eqref{ov:target} on $[a,b]$. Using the lower bound for $\int_a^b Q'$ above, we obtain \[ \Phi(h,0)+2Q(0)\geqslant1+2Q(b)+(\alpha-\beta)(b-h). \] On the other hand, $L_0\lessapprox\|\nu\|$ and \eqref{ov:wp:coeff} imply $|c_0(V)|\gtrapprox R^{2Q(0)}$ for each selected $V$. Covering $T_h^0$ by $O(R^h)$ balls of radius $R^{1-h}$ and using bounded overlap and the Frostman condition, we obtain \[ R^{\Phi(h,0)+2Q(0)}\lessapprox R^h(R^{1-h})^\alpha . \] Since $2Q(b)=\alpha-\beta$, comparison yields $(\alpha-\beta)b\leqslant(\beta-1)(1-h)$, proving \eqref{ov:goal}.
\end{proof}

By \eqref{ov:balance} and $B\geqslant0$, \eqref{ov:target} holds unless $Q'>(1-A')_+$. Then $p=A'(x)>0$ since $Q'\leqslant1$ by Claim~1. As $\max\{1,A'\}\geqslant1$, it remains to consider \begin{equation}\label{ov:hard} D'<1+3Q'. \end{equation} In this case it suffices to have $B+D'\geqslant1+3Q'$. The first time step in \eqref{ov:avg} supplies $Q'$, leaving $1+2Q'$ for the second. By \eqref{ov:lambda} we are led to seek $e\geqslant1+2\lambda$ when $p+\lambda>1$. Already at $p=1$ the bound $e\geqslant1+\lambda$ from Ingredient~1 is sharp.

\medskip
\noindent\textbf{Example.} Take a grid of spacings $\delta$ and $\delta^\lambda$ in the unit square in the $(z_1,t)$-plane, with $0<\lambda<1$. At each point take all frequencies $(u,0)$ with $u\in\delta\mathbb Z\cap[0,1]$. Then \eqref{ov:p:points}--\eqref{ov:p:uniform} hold with $p=1$ and $e=1+\lambda$. The tube axes lie in the plane of the grid, so each projection lies on a line and needs only $O(\delta^{-1})$ squares.

\begin{Question}\label{ov:q:strips}
Can we obtain a stronger non-concentration condition?
\end{Question}

\subsection{Non-concentration in strips}
Du's example also has collinear frequencies. Here \eqref{ov:hard} limits the number of predecessors available for a given energy gain. On $[u,u+\sigma]$ split \[ \mathbb T'_u=\mathbb T'_{u,\mathrm{con}}\sqcup \mathbb T'_{u,\mathrm{non\text{-}con}} . \] In the first family the successor directions of $V$ lie in $\lessapprox1$ strips of width $R^{-u-\sigma}$ depending on $V$. Let $L_{u+\sigma}^{\mathrm{con}}$ be the contribution of these $V$ to $L_{u+\sigma}$, restricting the sum before taking absolute values.

The center line of each strip lifts to a parabola, whose critical decoupling exponent is six. By duality, H\"older's inequality and \eqref{ov:wp:coeff}, \begin{equation}\label{ov:dual} \left(\frac{L_{u+\sigma}^{\mathrm{con}}}{L_u}\right)^6 \lessapprox \frac{1}{\#\mathbb T'_u} \sup_{|a_T|\leqslant1}\sum_{V\in\mathbb T'_{u,\mathrm{con}}} \left|\sum_{T\leftrightarrow V}a_T M_{u,u+\sigma}(V,T)\right|^6. \end{equation} Rescaling $V$ to unit size gives wave packets $\widetilde\phi_T$ of width $r=R^\sigma$, length $r^2$ and size $O(r^{-1})$. By local constancy we may integrate over the unit cubes. On their $r$-neighborhood $Y$ the multiplicity is $\lessapprox R^{\Delta A}$ by the successor count. Refined decoupling with strips varying from cube to cube gives \[ \int_Y\left|\sum_T a_T\widetilde\phi_T\right|^6 \lessapprox R^{2\Delta A}\sum_T\|\widetilde\phi_T\|_6^6 . \] Each wave packet contributes $\|\widetilde\phi_T\|_6^6=O(r^{-2})$. Dividing \eqref{ov:dual} by $(L_{u+\sigma}/L_u)^6$ and using $L_{u+\sigma}^2=\mathcal E_{u+\sigma}\#\mathbb T'_{u+\sigma}$ and \eqref{ov:pairs} cancels the powers of $R^{\Delta A}$, leaving \begin{equation}\label{ov:narrow} \frac{L_{u+\sigma}^{\mathrm{con}}}{L_{u+\sigma}} \lessapprox R^{(\Delta D-\sigma)/3-\Delta Q}. \end{equation}

We seek a step near $x$ so that the strips remain wide after rescaling. If $\Delta D\geqslant\sigma+3\Delta Q$ at every step in the middle half of $[x,x+d^2]$, summing and letting $\sigma\to0$ and then $d\to0$ would contradict \eqref{ov:hard}. Hence \eqref{ov:narrow} saves a power of $R$ at some such step. Along a subsequence the saving persists for covers by $R^{2c}$ strips for some $c>0$. Let $\mathbb T''_{u,\mathrm{non\text{-}con}}$ consist of the $V_u$ requiring more strips. A single strip could still contain most successors, so we thin out the successors at each $V_u$. \[ \mathbb T'_{u,\mathrm{non\text{-}con}} \xrightarrow{\ \text{subsequence}\ } \mathbb T''_{u,\mathrm{non\text{-}con}} \xrightarrow{\ \text{greedy selection and random sampling}\ } \mathbb T'''_{u,\mathrm{non\text{-}con}} . \]

\begin{sfdovpanel}
Thinning costs at most $2\sigma$ in the direction exponent per step. We therefore thin only at a maximal $\sqrt\sigma$-separated set of steps where \eqref{ov:narrow} saves a power of $R$. The total loss is $O(\sqrt\sigma)$, and if $\sqrt\sigma<d^2/4$ some chosen step $[u,u+\sigma]$ still lies in $[x,x+d^2]$. At this step the paths in $E^{\mathrm{pre}}$ pass through $\mathbb T'''_{u,\mathrm{non\text{-}con}}$. Each $V_u$ retains $\approx R^{c/4}$ successors with at most two centers in any $R^{-u-\sigma}$-strip.

\smallskip
Fixing a cube $T_x^{s+d}$ restricts the path only up to $x$, leaving all selected successors at $u$ available. If $\xi_{x+d}$ lies in an $R^{-u-\sigma}$-strip $S$, then $\Theta_{x+d}\subset\Theta_{u+\sigma}$ puts $\xi_{u+\sigma}$ within $O(R^{-u-\sigma})$ of $S$. Only $O(1)$ successors qualify, each with the same number of continuations to $b$ in $E^{\mathrm{pre}}$ (Figure~\ref{ov:figstrip}).
\par\smallskip\centering
\drawStripSelection
\par\caption{Only the two marked successors contribute to the strip $S$.} \label{ov:figstrip}
\end{sfdovpanel}

\noindent Thus $S$ captures a fraction $\lessapprox R^{-c/4}$ of the paths over the cube. This bound survives uniformization by \eqref{ov:wp:multiplicity} and holds for directions by \eqref{ov:wp:refinement}, since each occurs with comparable multiplicity.

\par\smallskip\noindent\begin{minipage}{\linewidth}
Since $u+\sigma\leqslant x+d^2$, the rescaled strip has width $\Delta=R^{x-u-\sigma}\geqslant\delta^d$. Taking $R$ large at fixed $\sigma$ gives
\begin{sfdovhypotheses}
\item\label{ov:p:strip} For some $\Delta\in(0,1]$ with $\Delta^{-1}\lessapprox1$, the strips $S$ of width $\Delta$ satisfy \begin{equation}\label{ov:strip} \sup_{z\in Z}\sup_S \frac{\#\{\theta\in\Theta(z):\xi_\theta\in S\}}{\#\Theta(z)} =o(1). \end{equation}
\end{sfdovhypotheses}
\end{minipage}\par\smallskip

\noindent\textbf{Ingredient 3 (Second projection estimate).} \emph{Under assumptions \eqref{ov:p:points}--\eqref{ov:p:strip},} \[ \max_{\theta\in\Theta}|\operatorname{Proj}_\theta Z_\theta|_\delta \gtrapprox \delta^{-\min\{e,(e+1)/2,(2e+p)/3\}} . \] When $\lambda>0$, \eqref{ov:config} rules out the first term. The other two give \[ e\geqslant\min\{1+2\lambda,p+3\lambda\}=1+2\lambda \quad\text{if }p+\lambda>1. \]

\begin{proof}[Proof of \eqref{ov:target}]
Let $x$ be a Lebesgue point of $Q'$ in the remaining case. By \eqref{ov:lambda}, $p+\lambda(x,1-2y)>1$ for almost every $y>x$ with $Q'(y)>(1-p)_+$. At such a $y$, Ingredient~3 gives \[ e(x,1-2y)\geqslant1+2Q'(y). \] Since $Q'(x)>(1-p)_+$, the excluded $y$ have measure $o(d)$ in $(x,x+d/2)$. As $e\geqslant0$, the lower limit in \eqref{ov:avg} is at least $1+2Q'(x)$. Adding the first time step gives $B(x)+D'(x)\geqslant1+3Q'(x)$, proving \eqref{ov:target}. Claim~3 yields $\beta\geqslant(\alpha+2)/3$, in particular $\beta\geqslant7/6$ at $\alpha=3/2$.
\end{proof}

\par\endgroup

\begingroup
\setlength{\abovedisplayskip}{5.5pt plus 2pt minus 2pt}
\setlength{\belowdisplayskip}{5.5pt plus 2pt minus 2pt}
\section{Preliminaries}\label{sec:packets}

Let $1<\alpha\leqslant2$ and $\beta=\beta(\alpha,\mathbb P^2)$. At level $b=1/2$, \eqref{ov:extremal} gives a lower bound for the $\ell^2$ norm of the wave packet coefficients of $\nu$. At level $0$, bounded overlap controls their $\ell^1$ norm by $\|\nu\|$. To connect the two estimates we expand each wave packet at the preceding level. The selection in Section~\ref{sec:selection} requires bounds on arbitrary subfamilies.

\subsection{Localizing a near extremizer}\label{sec:localization}
By \eqref{eq:known} and \cite[Corollary~1.4]{Du}, $1\leqslant\beta\leqslant(\alpha+2)/3<\alpha$. Since \eqref{eq:beta} fails at $\beta+1/n$ but holds for bounded $R$, we can choose $R=R_n\to\infty$ and positive measures $\lambda$ on $B^3(0,1)$ with $c_\alpha(\lambda)=1$ such that \[ \int_{|\xi|\leqslant1}|\widehat\lambda(RP(\xi))|^2\,d\xi \geqslant R^{-\beta-1/n}\|\lambda\|. \] Let $\nu$ be the translate of $\lambda_R$ by $(0,0,R)$. Then $c_\alpha(\nu)=1$ and $\supp\nu\subset B^2(0,R)\times[0,2R]$.

To localize in time we use a smooth cutoff. Replacing $\mathbf1_{B^2(0,1)}$ in \eqref{eq:beta} by any nonzero $0\leqslant\chi\in C_c^\infty(\R^2)$ and allowing complex measures preserves the range of $\beta'$ for every $0<\alpha\leqslant3$. The Jordan decomposition $\mu=\sum_{k=0}^3 i^k\mu_k$ gives $0\leqslant\mu_k\leqslant|\mu|$ and $|\widehat\mu|^2\leqslant4\sum_k|\widehat{\mu_k}|^2$. Translation and dilation allow any fixed support ball. Let $B_\eta(z,t)=(z,t+2\eta\cdot z)$. Since $P(\xi+\eta)=P(\eta)+B_\eta P(\xi)$, the measure $\mu_\eta=(B_\eta^\top)_*(e^{-2\pi i R x\cdot P(\eta)}\mu)$ satisfies \[ \widehat{\mu_\eta}(RP(\xi))=\widehat\mu(RP(\xi+\eta)). \] When $\eta$ is bounded, $\|\mu_\eta\|=\|\mu\|$ and $c_\alpha(\mu_\eta)\sim c_\alpha(\mu)$. Since $\chi\gtrsim_\chi1$ on some disk, each cutoff is bounded by a constant times a finite sum of translates of the other.

Fix $\rho\in C_c^\infty(\R^2)$ equal to one on the unit disk. Using $\chi=|\rho|^2$ at $\beta-\eps$ and the choice of $\lambda$, we get \begin{equation}\label{eq:rescaled} \|\rho\,\widehat\nu(P)\|_2^2\approx R^{\alpha-\beta}\|\nu\| \lessapprox \|\nu\|^2. \end{equation} The last inequality uses $|\widehat\nu|\leqslant\|\nu\|$. At level $x$ we need the upper bound at scale $A\sim R^{2x}$ for $\nu_I=\nu|_{\R^2\times I}$ with $|I|=A$. Although the support of $\nu_I$ may have diameter comparable to $R$ even when $A\ll R$, the time restriction makes the contributions of distant $A$-cubes almost orthogonal.

\begin{lemma}\label{lem:slab}
Let $\mathcal J$ be a family of disjoint intervals of common length $1\leqslant A\lesssim R$. Then for every $\psi_0\in C_c^\infty(\R^2)$, \begin{equation}\label{eq:slab} \sum_{I\in\mathcal J}\|\psi_0\,\widehat{\nu_I}(P)\|_2^2 \lessapprox_{\psi_0} A^{\alpha-\beta}\|\nu\|. \end{equation}
\end{lemma}
\begin{proof}
Tile each slab by cubes $Q$ of side $A$ with time interval $I$. Applying \eqref{eq:beta} at $\beta-\eps$ to a translate of $(\nu|_Q)_{1/A}$ gives \[ \|\psi_0\,\widehat{\nu|_Q}(P)\|_2^2 =A^{2\alpha}\|\psi_0\,\widehat{(\nu|_Q)_{1/A}}(AP)\|_2^2 \lessapprox A^{\alpha-\beta}\nu(Q), \] with the trivial bound for $A<2$. Given $Q$, only $O_{\psi_0}(1)$ cubes $Q'$ in its slab satisfy $\dist(Q,Q')\leqslant C_{\psi_0}A$. On all other pairs $|x_3-y_3|\leqslant A<|x-y|/C_{\psi_0}$ for $(x,y)\in Q\times Q'$. Taking $C_{\psi_0}$ large gives $|\nabla_\xi((x-y)\cdot P(\xi))|\gtrsim|x-y|$ on $\supp\psi_0$. Repeated integration by parts then yields \[ |E(|\psi_0|^2)(x-y)|\lesssim_{\psi_0}(1+|x-y|)^{-4}. \] Combining this bound with Cauchy--Schwarz for the near pairs, we obtain \begin{align*} \sum_{I\in\mathcal J}\|\psi_0\,\widehat{\nu_I}(P)\|_2^2 &\lesssim \sum_Q\|\psi_0\,\widehat{\nu|_Q}(P)\|_2^2 +\int\left(\sup_x\int\frac{d\nu(y)}{(1+|x-y|)^4}\right)d\nu(x)\lessapprox A^{\alpha-\beta}\|\nu\|\\ &\lessapprox \sum_QA^{\alpha-\beta}\nu(Q)+\int \sum_{j\geqslant0}2^{(\alpha-4)j}d\nu(x)\lesssim A^{\alpha-\beta}\|\nu\|.\qedhere \end{align*}
\end{proof}

\subsection{Wave packet decomposition}\label{sec:coefficients}
Fix $\sigma=2^{-m}$ with $m\geqslant1$. Until we let $\sigma$ tend to zero, constants may depend on $\sigma$. At each $x\in[0,b]\cap\sigma\mathbb Z$ choose a dyadic $R_x$ in $[R^x,2R^x)$, except that at $b$ we require $2R^b\leqslant R_b<4R^b$. We use the physical time intervals \[ I_{x,j}=[jR_x^2,(j+1)R_x^2),\quad j\in\mathbb Z,\quad I_{x,j}\cap[0,2R]\ne\varnothing. \] Thus $R_0=1$ and $I_{b,0}$ contains all times in $\supp\nu$. After division by $R$, an interval $I_{x,j}$ has length $\sim R^{-(1-2x)}$, the scale of $I_{1-2x}$ in Claim~1.

We use the wave packet decomposition of \cite[Section~4]{DGL} in a Fourier series normalization. A label $V=(\theta,j,k)$ at level $x$ specifies a dyadic square $\theta$ of side $R_x^{-1}$ meeting $\supp\rho$, a time interval $I_{x,j}$ and a lattice point $k\in\mathbb Z^2$. Let $\xi_V=\xi_\theta$ be the center of $\theta$. Fix a large integer $H$ and a real $\psi\in C_c^\infty((-H/2,H/2)^2)$ equal to one on $B^2(0,2)$. Let $\phi_V=\mathbf1_{I_{x,j}}E\psi_V$, where \[ \psi_V(\xi_V+\eta/R_x) =R_x\psi(\eta)e^{-2\pi i(k\cdot\eta/H+j|\eta|^2)}. \] The phase places its axis at $z=R_xk/H-2t\xi_V$, since \begin{equation}\label{eq:packet-form} E\psi_V(z,t)=R_x^{-1}e^{2\pi i(z\cdot\xi_V+t|\xi_V|^2)} E\psi\Big(\frac{z+2t\xi_V}{R_x}-\frac kH,\frac{t}{R_x^2}-j\Big). \end{equation} In particular, whenever $|t/R_x^2-j|\lesssim1$, \begin{equation}\label{eq:packet-decay} |E\psi_V(z,t)|\lesssim_N R_x^{-1} \big(1+|z+2t\xi_V-R_xk/H|/R_x\big)^{-N}. \end{equation} Write $V$ also for the tube \[ V=\{(z,t):t\in I_{x,j},\ |z+2t\xi_V-R_xk/H|\leqslant R_x\}. \] At fixed $\theta$ these tubes have overlap $O(H^2)$. Since $R_0=1$, summing \eqref{eq:packet-decay} over $k$ gives \begin{equation}\label{eq:unit-packets} \sup_{z,t}\sum_{V\text{ at level }0}|\phi_V(z,t)| \lesssim\sup_{a\in\R^2}\sum_{k\in\mathbb Z^2} (1+|a-k/H|)^{-4}\lesssim1. \end{equation}

We reserve $c_x$ for the coefficients after selection. Since $\nu\geqslant0$, the original pairings satisfy \[ c_x^\circ(V)=\int\phi_V\,d\nu =\int\psi_V(\xi)\overline{\widehat{\nu_{I_{x,j}}}(P(\xi))}\,d\xi. \] By \eqref{eq:unit-packets}, $\sum_V|c_0^\circ(V)|\lesssim\|\nu\|$. Let $\mathbb T_x$ consist of the labels with $|R_xk/H-2jR_x^2\xi_V|\leqslant CR$ for a large fixed $C$.

\begin{lemma}\label{lem:wave-packets}
At each level $x$, we have \begin{equation}\label{eq:packet-energy} \|c_x^\circ\|_{\ell^2(\mathbb T_x)}^2 \lessapprox R^{2(\alpha-\beta)x}\|\nu\|,\quad \sum_{V\notin\mathbb T_x}|c_x^\circ(V)|=\RapDec(R). \end{equation} The reverse inequality holds at $x=b$.
\end{lemma}
\begin{proof}
At fixed $\theta,j$ Parseval's identity on $(-H/2,H/2)^2$ gives \[ \sum_{k\in\mathbb Z^2}|c_x^\circ(\theta,j,k)|^2 =H^2\int|\psi(R_x(\xi-\xi_\theta))|^2 |\widehat{\nu_{I_{x,j}}}(P(\xi))|^2\,d\xi. \] Since $|\rho(\xi)|^2\lesssim\sum_\theta|\psi(R_x(\xi-\xi_\theta))|^2 \leqslant|\psi_0(\xi)|^2$ for a fixed smooth compactly supported $\psi_0$, Lemma~\ref{lem:slab} gives \[ \sum_j\|\rho\,\widehat{\nu_{I_{x,j}}}(P)\|_2^2 \lesssim\sum_{\theta,j,k}|c_x^\circ(\theta,j,k)|^2 \lessapprox R_x^{2(\alpha-\beta)}\|\nu\|. \] At $x=b$ the left side equals $\|\rho\,\widehat\nu(P)\|_2^2$, which gives the lower bound by \eqref{eq:rescaled}. If $V\notin\mathbb T_x$, $(z,t)\in\supp\nu$ and $t\in I_{x,j}$, then $|z+2t\xi_V-R_xk/H|\gtrsim R$ by the choice of $C$. Summing \eqref{eq:packet-decay} outside radius $\gtrsim R/R_x$ gives, for $N>2$, \[ \sum_{V\notin\mathbb T_x}|c_x^\circ(V)| \lesssim_N R_x^2\|\nu\|R_x^{-1}(R/R_x)^{2-N} \lesssim_N R^{\alpha+1/2+(2-N)/2}.\qedhere \]
\end{proof}

Since $\#\mathbb T_b\lesssim R^2$, the terms with $|c_b^\circ(T)|<R^{-2}\|c_b^\circ\|_{\ell^2(\mathbb T_b)}$ contribute an $O(R^{-2})$ fraction of the energy on $\mathbb T_b$. The remaining terms lie in $O(\log R)$ dyadic ranges, so there is a family $\mathcal T\subset\mathbb T_b$ with $|c_b^\circ(T)|\sim|c_b^\circ(T')|$ for $T,T'\in\mathcal T$ and \begin{equation}\label{eq:terminal} \frac{\|c_b^\circ\|_{\ell^1(\mathcal T)}^2}{\#\mathcal T} \sim\sum_{T\in\mathcal T}|c_b^\circ(T)|^2 \approx R^{\alpha-\beta}\|\nu\|. \end{equation}

\subsection{The change-of-scale matrix}\label{sec:matrices}
Fix a level $x<b$ and let $r=R_{x+\sigma}/R_x\sim R^\sigma$. To express $c_{x+\sigma}^\circ(T)$ in terms of $c_x^\circ(V)$, we expand $\phi_T$ on each interval $I_{x,j}\subset I_{x+\sigma,j(T)}$. There are at most $r^2$ such intervals. In every expansion we use the parent of $\theta_T$ at level $x$.

Call $V=(\theta,j,k)\in\mathbb T_x$ and $T=(\theta_T,j(T),k(T))\in\mathbb T_{x+\sigma}$ compatible when $\theta_T\subset\theta$ and $I_{x,j}\subset I_{x+\sigma,j(T)}$. In each block of compatible pairs with fixed $(\theta,j(T))$ use \[ (z',t')=\Big(\frac{z+2t\xi_\theta}{R_x},\frac{t}{R_x^2}\Big). \] Let $\eta_T=R_x(\xi_T-\xi_\theta)$ and $\varphi_T(\eta)=R_x^{-1}\psi_T(\xi_\theta+\eta/R_x)$. Then $\widetilde\phi_T=E\varphi_T$ is a wave packet of width $r$, since \[ \varphi_T(\eta_T+\zeta/r) =r\psi(\zeta)e^{-2\pi i(k(T)\cdot\zeta/H+j(T)|\zeta|^2)}. \] On $I_{x+\sigma,j(T)}$, \[ \phi_T(z,t)=R_x^{-1}e^{2\pi i(z\cdot\xi_\theta+t|\xi_\theta|^2)} \widetilde\phi_T(z',t'). \] Here $|\eta_T|\leqslant1$ and $\supp\varphi_T\subset\eta_T+r^{-1}\supp\psi\subset\{\psi=1\}$ for large $R$. Expanding in a Fourier series and multiplying by $\psi$ gives \[ \varphi_T(\eta)e^{2\pi i j|\eta|^2} =\frac{\psi(\eta)}{H^2}\sum_{k\in\mathbb Z^2} \widetilde\phi_T(k/H,j)e^{-2\pi i k\cdot\eta/H}. \] Applying $E$ at $(z',t'-j)$ and restoring the common modulation in \eqref{eq:packet-form} gives, on $I_{x,j}$, \begin{equation}\label{eq:sample-expansion} \phi_T=H^{-2}\sum_{k\in\mathbb Z^2} \widetilde\phi_T(k/H,j)\phi_{(\theta,j,k)}. \end{equation}

We truncate the series outside a slight enlargement of the tube. Fix a nonnegative Schwartz majorant $\chi_0$ of the centered unit cube in $\R^3$ with compact Fourier support. Choose $\Gamma=\Gamma(R)\to\infty$, $\Gamma\lessapprox1$, such that for every fixed $c,C>0$, \begin{equation}\label{eq:tails} \sup_{|z|\geqslant c\Gamma,\,|t|\leqslant C}|E\psi(z,t)| +\sup_{|q|\geqslant c\Gamma}|\chi_0(q)|=\RapDec(R). \end{equation} It suffices to take $\Gamma=R^{1/n}$ with $n\to\infty$ so slowly that the left side is $\leqslant R^{-n}$ at $c=1/n$, $C=n$.

\begin{definition}\label{def:edges}
Let $q_V=(k/H,j)$ and $d_T(z',t')=|z'+2t'\eta_T-rk(T)/H|$. Write $V\leftrightarrow T$ if $V,T$ are compatible and $d_T(q_V)\leqslant2\Gamma r$. We call $V$ a predecessor of $T$ and $T$ a successor of $V$. A path is a sequence of adjacent wave packets, one at each level.
\end{definition}

Define $M_{x,x+\sigma}(V,T)=H^{-2}\widetilde\phi_T(q_V)$ on these edges and zero elsewhere. On the block $0\leqslant j/r^2-j(T)<1$, so by \eqref{eq:packet-form} and \eqref{eq:tails} the omitted entries are $\RapDec(R)$. We integrate \eqref{eq:sample-expansion} against $\nu$ and sum in $j$. Lemma~\ref{lem:wave-packets} bounds the contribution of the omitted labels, giving \begin{equation}\label{eq:matrix} c_{x+\sigma}^\circ(T)=\sum_{V\leftrightarrow T}c_x^\circ(V)M_{x,x+\sigma}(V,T)+\RapDec(R). \end{equation} The errors remain $\RapDec(R)$ after $O_\sigma(1)$ steps, since $|M_{x,x+\sigma}(V,T)|\lesssim r^{-1}$ and $\#\mathbb T_x\lesssim R_x^2(1+R/R_x^2)(1+R/R_x)^2$. On an edge the two axes satisfy, throughout $I_{x,j}$, \[ |(R_xk/H-2t\xi_V)-(R_{x+\sigma}k(T)/H-2t\xi_T)| =R_xd_T(k/H,t')\leqslant R_x(2\Gamma r+2). \] Given $V$, the time index $j(T)$ is fixed and each $\theta_T$ allows $O(\Gamma^2)$ choices of $k(T)$. Given $T$, the frequency square $\theta$ is fixed and each $j$ allows $O((\Gamma r)^2)$ choices of $k$. As there are at most $r^2$ choices of $\theta_T$ or $j$, respectively, \begin{equation}\label{eq:degrees-full} \#\{T:V\leftrightarrow T\}\lesssim r^2\Gamma^2,\quad \#\{V:V\leftrightarrow T\}\lesssim r^2(\Gamma r)^2. \end{equation}

\subsection{Estimates for \texorpdfstring{$M_{x,x+\sigma}$}{M(x,x+\unichar{963})}}\label{sec:refined}
To bound the number of predecessors in one time interval we use Plancherel at fixed $j$. The sixth moment in \eqref{ov:dual} involves all $j$ and calls for refined decoupling when the successor directions lie in a few strips. Compare \cite[Theorem~4.2]{GIOW} for $p=6$ in dimension two and \cite[Theorem~1.2(a)]{DORZ} with $m=2$ for a fixed plane. Here the strips may vary from row to row.

\begingroup
\setlength{\abovedisplayskip}{5.5pt plus 2pt minus 2pt}
\setlength{\belowdisplayskip}{5.5pt plus 2pt minus 2pt}
\begin{samepage}
Let $M$ be a submatrix of $M_{x,x+\sigma}$ with $n$ columns. The successors of a row $V$ in $M$ are the retained columns $T$ with $V\leftrightarrow T$, including those with $M(V,T)=0$.

\begin{lemma}\label{lem:change-scale}
At each time $j$, every column vector $a$ satisfies \begin{equation}\label{eq:analytic} \sum_{V:j(V)=j}|(Ma)_V|^2\lesssim\sum_T|a_T|^2. \end{equation} Suppose each row has at most $B$ successors and their centers $\eta_T$ lie in $\lessapprox1$ strips of width $r^{-1}$, uniformly in the row. Then for $\|a\|_{\ell^\infty}\leqslant1$, \begin{equation}\label{eq:analytic-six} \sum_V|(Ma)_V|^6\lessapprox r^{-2} B^2 n. \end{equation}
\end{lemma}
\end{samepage}

\begin{proof}
By homogeneity we may assume $\|a\|_{\ell^\infty}=1$. Work first in one block, dropping primes from the rescaled coordinates, and let $G=\sum_T a_T\widetilde\phi_T$ over its retained columns. Then $(Ma)_V=H^{-2}G(q_V)+\RapDec(R)$. By Parseval on $(-H/2,H/2)^2$ and Plancherel at time $j$, \begin{align*} \sum_{V:j(V)=j}|(Ma)_V|^2 &\leqslant H^{-4}\sum_{k\in\mathbb Z^2}|G(k/H,j)|^2+\RapDec(R)\\ &=H^{-2}\Big\|\sum_T a_T\varphi_T\Big\|_2^2+\RapDec(R)\\ &\lesssim\sum_{\eta}\Big\|\sum_{\eta_T=\eta}a_T\varphi_T\Big\|_2^2 +\RapDec(R). \end{align*} Here $\supp\varphi_T\subset\eta_T+r^{-1}\supp\psi$, $|\eta_T-\eta_{T'}|\geqslant r^{-1}$ if $\theta_T\ne\theta_{T'}$, and at fixed $\eta_T=\eta$ orthogonality gives \[ \Big\|\sum_{\eta_T=\eta} a_T\varphi_T\Big\|_2^2 \leqslant \|\psi\|_\infty^2\!\int_{(-H/2,H/2)^2} \Big|\sum_{\eta_T=\eta} a_T e^{-2\pi i k(T)\cdot\zeta/H}\Big|^2\,d\zeta \lesssim\sum_{\eta_T=\eta}|a_T|^2. \]

Summing over blocks counts each column once and gives \eqref{eq:analytic} since $\|a\|_{\ell^2}\geqslant1$.

To prove \eqref{eq:analytic-six} we may assume $1\leqslant B\leqslant n$. In one block, the change of variables in Section~\ref{sec:matrices} sends $V$ to $\{|z'-k/H|\leqslant1,\ j\leqslant t'<j+1\}$ and gives \[ \left|G\left(\frac{z+2t\xi_\theta}{R_x},\frac{t}{R_x^2}\right)\right| =R_x\Big|\sum_T a_T E\psi_T(z,t)\Big|. \] To estimate $G$ at the sample points $q_V$, let $\kappa$ be a Schwartz function with $\widehat\kappa=1$ near $P(B^2(0,2))$. Since $G=G*\kappa$, H\"older's inequality gives \[ |G(q_V)|^6\lesssim\int |G(q)|^6|\kappa(q_V-q)|\,dq . \] The $q_V$ are $H^{-1}$-separated, so $\sum_V|\kappa(q_V-q)|\lesssim1$. Let $Y$ be the $r$-neighborhood of the unit cubes centered at the $q_V$. Summing over $V$ gives \begin{align*} \sum_V|(Ma)_V|^6 &\lesssim\int |G(q)|^6\sum_V|\kappa(q_V-q)|\,dq+\RapDec(R)\\ &\lesssim\int_Y|G(q)|^6\,dq+\RapDec(R), \end{align*} since $R^C\int_{|q|\geqslant r}|\kappa(q)|\,dq=\RapDec(R)$ for fixed $\sigma$. Given $q\in Y$, choose $q_V$ with $|q-q_V|\leqslant r+\sqrt3$. Each $T$ with $d_T(q)\leqslant\Gamma r$ satisfies \[ d_T(q_V)\leqslant d_T(q)+3|q-q_V| \leqslant\Gamma r+3(r+\sqrt3)\leqslant2\Gamma r . \] Thus at most $B$ tubes contribute at $q$ up to rapid decay. Their centers $\eta_T$ lie in the $\lessapprox1$ strips associated with $V$.

We decouple on regions admitting a common strip cover. To avoid losing $B^2$ at each step, we divide the sixth power by the square of the local multiplicity. Fix an integer $L\geqslant4$ and a dyadic $h\sim r^{-1/L}$. At generation $\ell=0,\ldots,L-2$ partition the centered unit square into squares $\omega$ of side $h^\ell$. Let $G_\omega=\sum_{\eta_T\in\omega}a_T\widetilde\phi_T$ and \[ m_\omega(q)=\#\{T:\eta_T\in\omega,\ d_T(q)\leqslant 2^{-\ell}\Gamma r\}. \] Starting with $Y_\omega=Y$ at $\ell=0$, we choose regions $Y_\omega$ so that the directions counted at each $q$ lie in $\lessapprox1$ strips of width $r^{-1}$. Let \[ I_\omega=\int_{Y_\omega} \frac{|G_\omega|^6}{\max\{1,m_\omega\}^2}. \] At $\ell=0$ we have $\int_Y|G|^6\leqslant B^2 I_\omega$. We claim that for $\ell\leqslant L-3$, \begin{equation}\label{eq:localdec} I_\omega\lessapprox\sum_{\tau\subset\omega}I_\tau+\RapDec(R), \end{equation} where the sum is over children of side $h^{\ell+1}$. Constants may depend on $L$.

Let $\eta_\omega$ be the center of $\omega$. Tile space by cubes $J$ of side $h^{-2}$ in the coordinates $q'=(z',t')=(h^\ell(z+2t\eta_\omega),h^{2\ell}t)$. Write $J$ also for its inverse image. If $J$ meets $Y_\omega$, let $q_J$ be its center and let \[ m_{\tau,J}=\#\{T:\eta_T\in\tau,\ d_T(q_J)\leqslant\frac34\,2^{-\ell}\Gamma r\}. \] The identity $z+2t\eta_T=h^{-\ell}z'+2h^{-2\ell}t'(\eta_T-\eta_\omega)$ gives $\operatorname{osc}_{\Gamma J}d_T\lesssim\Gamma h^{-\ell-2}=o(r)$ for $\eta_T\in\omega$ since $\ell\leqslant L-3$. Thus \[ \sum_\tau m_{\tau,J}\leqslant\inf_J m_\omega,\quad \sup_{\Gamma J} m_\tau\leqslant m_{\tau,J}. \] In particular the strips at any $q\in J\cap Y_\omega$ cover all directions counted by $m_{\tau,J}$ and hence by $m_\tau$ on $\Gamma J$. We may take \[ Y_\tau=\bigcup_{J\cap Y_\omega\ne\varnothing,\,m_{\tau,J}>0}\Gamma J. \] Each enlargement adds $O(\Gamma h^{-2\ell-2})=o(r^2)$ in time. Thus $|t/r^2-j(T)|\lesssim1$ throughout, and all regions have polynomial volume. If $m_{\tau,J}=0$, every $T$ in $\tau$ has $d_T\gtrsim_L\Gamma r$ on $J$, whence $\sup_J|G_\tau|=\RapDec(R)$.

Assign each remaining child to a strip containing a direction counted by $m_{\tau,J}$. The children $\mathcal G$ assigned to any one strip satisfy \begin{equation}\label{eq:strip-children} \Big\|\sum_{\tau\in\mathcal G}G_\tau\Big\|_{L^6(J)} \lessapprox\Big(\sum_{\tau\in\mathcal G}\|G_\tau\|_{L^6(\Gamma J)}^2\Big)^{1/2} +\RapDec(R). \end{equation} After removing the modulation at $\eta_\omega$, the change to $q'$ sends $P(\eta)$ to $P(h^{-\ell}(\eta-\eta_\omega))$. The children now have side $h$ and meet a common strip of width $O(h^{-\ell}r^{-1})=O_L(h^3)$. The supports extend by $O_L(h^3)$ beyond the children. Multiplication by $\chi_0(h^2(q'-q'_J))$ thickens the Fourier supports by $O(h^2)$. A rotation and a Galilean change of variables take the strip axis to $\xi_2=0$. If $g_\tau$ denotes the resulting function, its Fourier support satisfies \[ |\xi_2|\lesssim h,\quad |\zeta-\xi_1^2|\leqslant|\zeta-|\xi|^2|+|\xi_2|^2\lesssim h^2. \] Thus each slice at fixed $z_2$ has Fourier support in an $O(h^2)$-neighborhood of the parabola. Let $g=\sum_{\tau\in\mathcal G}g_\tau$ and let $P_I$ project to $\xi_1\in I$ for dyadic intervals $I$ of length $h$. Parabola decoupling \cite[Theorem~1.1]{BD} on each slice and Minkowski's inequality give \[ \|g\|_6^2\lessapprox \Big\|\sum_I\|P_Ig\|_{L^6_{z_1,t}}^2\Big\|_{L^3_{z_2}} \leqslant\sum_I\|P_Ig\|_6^2. \] Let $\mathcal G_I=\{\tau\in\mathcal G: P_Ig_\tau\ne0\}$. The child centers are $h$-separated in an $O(h)$-strip, so $\#\mathcal G_I\lesssim1$ and $\#\{I:\tau\in\mathcal G_I\}\lesssim1$. The uniform $L^6$ bound for interval projections gives \[ \sum_I\|P_Ig\|_6^2\leqslant \sum_I\#\mathcal G_I\sum_{\tau\in\mathcal G_I}\|P_Ig_\tau\|_6^2 \lesssim \sum_{\tau\in\mathcal G}\|g_\tau\|_6^2. \] The Jacobian cancels on undoing the change of variables. Since $|G_\tau|\lesssim R^C$ and $\chi_0\geqslant1$ on the unit cube, \eqref{eq:strip-children} follows from \[ \int_{(\Gamma J)^c}|\chi_0(h^2(q'-q'_J))G_\tau(q)|^6\,dq \lesssim R^{C'}\|\chi_0\|_3^3\!\sup_{|u|\geqslant\Gamma/2}|\chi_0(u)|^3 =\RapDec(R). \]

Summing over the $\lessapprox1$ strips and applying H\"older with weights $m_{\tau,J}$ gives \begin{align*} \|G_\omega\|_{L^6(J)}^6 &\lessapprox\Big(\sum_{m_{\tau,J}>0}\|G_\tau\|_{L^6(\Gamma J)}^2\Big)^3 +\RapDec(R)\\ &\leqslant\Big(\sum_\tau m_{\tau,J}\Big)^2 \sum_{m_{\tau,J}>0}\frac{\|G_\tau\|_{L^6(\Gamma J)}^6}{m_{\tau,J}^2} +\RapDec(R). \end{align*} Since $\sum_\tau m_{\tau,J}\leqslant\inf_J m_\omega$ and $m_\tau\leqslant m_{\tau,J}$ on $\Gamma J$, we have \[ \int_{J\cap Y_\omega}\frac{|G_\omega|^6}{\max\{1,m_\omega\}^2} \lessapprox\sum_{m_{\tau,J}>0}\int_{\Gamma J} \frac{|G_\tau|^6}{\max\{1,m_\tau\}^2}+\RapDec(R). \] Sum over $J$ and use $\sum_J\mathbf1_{\Gamma J}\lesssim\Gamma^3\lessapprox1$ to obtain \eqref{eq:localdec}.

At $\ell=L-2$, counting $\eta_T$ and then $k(T)$ gives $m_\omega\lesssim(1+rh^{L-2})^2\Gamma^2\lessapprox h^{-4}$. H\"older on the counted terms and \eqref{eq:tails} on the rest give \[ \frac{|G_\omega|^6}{\max\{1,m_\omega\}^2} \lesssim m_\omega^3\sum_{\eta_T\in\omega}|\widetilde\phi_T|^6+\RapDec(R). \] Since $\|\widetilde\phi_T\|_\infty\lesssim r^{-1}$, Plancherel gives \begin{align*} \int_{Y_\omega}|\widetilde\phi_T|^6 &\lesssim r^{-4}\int_{|t-r^2j(T)|\lesssim r^2} \|E\varphi_T(\cdot,t)\|_2^2\,dt\lesssim r^{-4}r^2\|\varphi_T\|_2^2\lesssim r^{-2}, \end{align*} whence \[ I_\omega\lessapprox h^{-12}r^{-2}\#\{T:\eta_T\in\omega\}+\RapDec(R). \] Iterating \eqref{eq:localdec} and summing over blocks, we count each column once and obtain \[ \sum_V|(Ma)_V|^6\lessapprox B^2 h^{-12}r^{-2}n. \] Since $h^{-12}\lesssim_L R^{12/L}$ and $L$ is arbitrary, \eqref{eq:analytic-six} follows.
\end{proof}
\endgroup

\par\endgroup

\section{Selection of wave packets}\label{sec:selection}

To obtain \eqref{ov:wp:coeff} we must discard wave packets without losing the terminal energy \eqref{eq:terminal}. Cancellation can make the modulus of a partial sum in \eqref{eq:matrix} much larger than $|c_{x+\sigma}^\circ(T)|$. We therefore split the coefficient at $T$ in proportion to the moduli of the partial sums, preserving its phase. The terminal $\ell^1$ norm is then additive.

\subsection{Restricting the expansion}
\begingroup
\setlength{\abovedisplayskip}{5.5pt plus 2pt minus 2pt}
\setlength{\belowdisplayskip}{5.5pt plus 2pt minus 2pt}
\begin{definition}\label{def:admissible}
A family $(\Omega,c)$ consists of sets $\Omega_x\subset\mathbb T_x$, with $\Omega_b\subset\mathcal T$, and complex row vectors $c_x$ supported on $\Omega_x$. We require $|c_0|\leqslant|c_0^\circ|$ coordinatewise and, for each $x<b$, \begin{equation}\label{selection:cap} |c_{x+\sigma}(T)|\leqslant \left|\sum_{V\in\Omega_x}c_x(V)M_{x,x+\sigma}(V,T)\right|. \end{equation} A restriction is such a family $(\Omega',c')$ with $\Omega'_x\subset\Omega_x$ and $|c'_x|\leqslant|c_x|$ at every level.
\end{definition}

Let $L_x^*=\sum_{V\in\Omega_x}|c_x(V)|$. We reserve $L_x$ for the sum over $\mathbb T'_x$. Start with $\Omega_x=\mathbb T_x$ for $x<b$, $\Omega_b=\mathcal T$, $c_0=c_0^\circ|_{\mathbb T_0}$ and $c_{x+\sigma}=\mathbf1_{\Omega_{x+\sigma}}(c_x M_{x,x+\sigma})$. By \eqref{eq:matrix} the initial value of $L_b^*$ is $\|c_b^\circ\|_{\ell^1(\mathcal T)}+\RapDec(R)$. In any restriction of this family with $\Omega_x\ne\varnothing$, Cauchy--Schwarz and \eqref{eq:packet-energy} give \begin{equation}\label{selection:prefix} \frac{(L_x^*)^2}{\#\Omega_x} \leqslant\sum_{V\in\Omega_x}|c_x(V)|^2 \leqslant\|c_x^\circ\|_{\ell^2(\mathbb T_x)}^2+\RapDec(R) \lessapprox R^{2(\alpha-\beta)x}\|\nu\| \end{equation} when $\Omega_x\ne\varnothing$, by \eqref{eq:packet-energy}.

In a restriction to $F\subset\Omega_x$, we further require \[ \begin{cases} (\Omega'_u,c'_u)=(\Omega_u,c_u), & u<x,\\ (\Omega'_u,c'_u)=(F,\mathbf1_F\,c_x), & u=x,\\ \Omega'_u=\Omega_u, & u>x. \end{cases} \]

\begin{lemma}\label{sel:split}
Given a partition $\Omega_x=\bigsqcup_i F_i$, we can choose a restriction $(\Omega^{(i)},c^{(i)})$ to each $F_i$ so that \[ \sum_i\|c_b^{(i)}\|_{\ell^1}=L_b^*. \]
\end{lemma}
\begin{proof}
Since the $F_i$ partition $\Omega_x$, we have $\sum_i c_x^{(i)}=c_x$. Suppose inductively that $\sum_i c_u^{(i)}=c_u$ for some $x\leqslant u<b$. At $T\in\Omega_{u+\sigma}$ let $z_i=(c_u^{(i)}M_{u,u+\sigma})(T)$ and take \[ c_{u+\sigma}^{(i)}(T)=\frac{|z_i|}{\sum_j|z_j|}\,c_{u+\sigma}(T). \] Since $|c_{u+\sigma}(T)|\leqslant|\sum_j z_j|$, a vanishing denominator forces $c_{u+\sigma}(T)=0$. Otherwise \[ |c_{u+\sigma}^{(i)}(T)|\leqslant |z_i|\frac{|\sum_j z_j|}{\sum_j|z_j|}\leqslant|z_i|. \] Thus \eqref{selection:cap} holds for each part and $\sum_i c_{u+\sigma}^{(i)}=c_{u+\sigma}$. At $b$ the common phase at each $T$ gives $\sum_i|c_b^{(i)}(T)|=|c_b(T)|$.
\end{proof}

We next arrange that a large loss at any level forces a loss at $b$. Let \[ J_{x,x+\sigma}=\#\{(V,T)\in\Omega_x\times\Omega_{x+\sigma}:V\leftrightarrow T\}. \] Let $F$ range over $\#\Omega_x$ and $L_x^*$ at all levels, and $J_{x,x+\sigma}$ at all steps. Each $F$ is nonincreasing under restriction. As long as $L_b^*\geqslant1$, we have $R^{-C_\sigma}\leqslant F\leqslant R^{C_\sigma}$. The upper bounds follow from \eqref{selection:prefix} and $\#\Omega_x\leqslant\#\mathbb T_x$. A nonzero terminal coefficient has a path of nonzero predecessors by \eqref{selection:cap}. Moreover, by \eqref{eq:degrees-full}, \[ L_{x+\sigma}^*\leqslant L_x^*\max_{V\in\Omega_x} \sum_{T\in\Omega_{x+\sigma}}|M_{x,x+\sigma}(V,T)| \lesssim r\Gamma^2 L_x^*. \] Iterating from $x$ to $b$ gives $L_x^*\gtrapprox R^{x-b}L_b^*$.

Let $q=\lceil\sqrt{\log R}\rceil$ and $\Lambda=q^q\lessapprox1$. Whenever a restriction satisfies $\|c'_b\|_{\ell^1}>L_b^*/q$ and $F'\leqslant F/\Lambda$ for some $F$, pass to it. After $q$ iterations, \eqref{eq:terminal} and \eqref{eq:rescaled} would give \[ L_b^*\geqslant(2\Lambda)^{-1}\|c_b^\circ\|_{\ell^1(\mathcal T)} \gtrapprox R^{\alpha-\beta}>1, \] since $\|\nu\|\gtrapprox R^{\alpha-\beta}$. Yet each iteration decreases $\prod_F F$ by at least a factor $\Lambda$, giving \[ R^{-C_\sigma}\leqslant\prod_F F \leqslant R^{C_\sigma}\Lambda^{-q} \leqslant R^{C_\sigma-\log q}, \] a contradiction for large $R$. When the procedure stops, $L_b^*\approx\|c_b^\circ\|_{\ell^1(\mathcal T)}$. Every restriction with $F'\leqslant F/\Lambda$ for some $F$ satisfies \begin{equation}\label{sel:loss} \|c'_b\|_{\ell^1}\leqslant L_b^*/q . \end{equation} We retain precisely those wave packets that lie on a path to level $b$ along which every coefficient is nonzero. This preserves both $L_b^*$ and \eqref{sel:loss}. Henceforth $(\Omega,c)$ denotes the resulting family.

\subsection{Average branching}
The mean numbers of successors and predecessors give approximations $A_\sigma$ and $D_\sigma$ to the branching functions $A$ and $D$ of Section~\ref{ov:section}. Lemma~\ref{path:degrees} identifies the limiting increments by counting directions and predecessors on the retained paths.

Pass to a subsequence on which $\log_R\|\nu\|$ and all $\log_R F$ converge. Let $\Delta A=A_\sigma(x+\sigma)-A_\sigma(x)$, and similarly for $D_\sigma,Q_\sigma$.
\begin{definition}\label{def:exponents}
Let $A_\sigma(0)=D_\sigma(0)=0$ and define the increments by \[ \Delta A=\lim_{R\to\infty}\log_R\frac{J_{x,x+\sigma}}{\#\Omega_x}, \quad \Delta D=\lim_{R\to\infty}\log_R\frac{J_{x,x+\sigma}}{\#\Omega_{x+\sigma}}. \]
\end{definition}
By \eqref{eq:degrees-full}, $0\leqslant\Delta A\leqslant2\sigma$ and $0\leqslant\Delta D\leqslant4\sigma$. Define the energy exponent by \[ Q_\sigma(x)=\frac12\lim_{R\to\infty}\log_R \frac{(L_x^*)^2}{\#\Omega_x\,\|\nu\|}. \] At level $b$, \[ R^{\alpha-\beta}\|\nu\| \approx\frac{\|c_b^\circ\|_{\ell^1(\mathcal T)}^2}{\#\mathcal T} \lessapprox\frac{(L_b^*)^2}{\#\Omega_b} \lessapprox R^{\alpha-\beta}\|\nu\| \] by \eqref{eq:terminal} and \eqref{selection:prefix}. Thus \begin{equation}\label{eq:energy-bound} Q_\sigma(x)\leqslant(\alpha-\beta)x \text{ with equality at }x=b. \end{equation} The ratio of the two mean counts is $\#\Omega_{x+\sigma}/\#\Omega_x$. Hence \begin{equation}\label{degree:deg} \left(\frac{L_{x+\sigma}^*}{L_x^*}\right)^2 \approx R^{2\Delta Q}\frac{\#\Omega_{x+\sigma}}{\#\Omega_x} \approx R^{2\Delta Q+\Delta A-\Delta D}. \end{equation}
\subsection{Selection at each scale}

The saving in \eqref{ov:narrow} depends on the sign of $\Delta D-\sigma-3\Delta Q$. Call $[x,x+\sigma]$ \emph{narrow} if \begin{equation}\label{degree:narrow} \Delta D\geqslant\sigma+3\Delta Q \end{equation} and \emph{broad} otherwise. We select $\mathbb T'_x\subset\Omega_x$ from $b$ down to $0$. As in Section~\ref{ov:section}, let $L_x=\sum_{V\in\mathbb T'_x}|c_x(V)|$ and $\mu_x=L_x/\#\mathbb T'_x$.

Only successors retained at $x+\sigma$ are available at $x$. Let $\mathbb T''_b=\mathbb T'_b$ and $\mathbb T''_x=\mathbb T'_x$ on narrow steps. On broad steps let $\mathbb T''_x=\mathbb T''_{x,\mathrm{non\text{-}con}}$ consist of the $V\in\mathbb T'_x$ for which $\{\xi_T:T\in\mathbb T''_{x+\sigma},\ V\leftrightarrow T\}$ requires more than $R^{2c}$ strips of width $R_{x+\sigma}^{-1}$.

\begin{proposition}\label{sel:degrees}
One can choose the families above and $c=c(x,\sigma)>0$ on the broad steps so that $\#\mathbb T''_x\approx\#\Omega_x$, $L_x\approx L_x^*$ and \begin{equation}\label{eq:coeff-selected} |c_x(V)|\approx\mu_x,\quad V\in\mathbb T'_x. \end{equation} At each step, for $V\in\mathbb T'_x$ and $T\in\mathbb T'_{x+\sigma}$, \begin{equation}\label{eq:selected} \begin{aligned} \#\{T'\in\mathbb T''_{x+\sigma}:V\leftrightarrow T'\} &\approx\#\{T'\in\mathbb T'_{x+\sigma}:V\leftrightarrow T'\}\approx R^{\Delta A},\\ \#\{V'\in\mathbb T'_x:V'\leftrightarrow T\} &\lessapprox R^{\Delta D}. \end{aligned} \end{equation} Counting only predecessors at time $j\in\mathbb Z$, we have \begin{equation}\label{eq:fixed-time} \#\{V'\in\mathbb T'_x:V'\leftrightarrow T,\ j(V')=j\} \lessapprox R^{\Delta D-2\Delta Q}. \end{equation}
\end{proposition}

\begin{proof}
When we reach $x$, we have restricted each level $u>x$ to $\mathbb T''_u$, leaving the coefficients at $u\leqslant x$ unchanged. At each deletion we use Lemma~\ref{sel:split} to split the current restriction of $(\Omega,c)$ so that the terminal mass is additive. We discard at most five classes per level, each subject to \eqref{sel:loss}. Thus the remaining restriction $(\Omega',c')$ always satisfies \[ \|c'_b\|_{\ell^1}\geqslant \left(1-\frac{5(1+b/\sigma)}q\right)L_b^*>\frac12L_b^* \] for large $R$. By \eqref{sel:loss} again, \[ \#\Omega'_u>\#\Omega_u/\Lambda,\quad \|c'_u\|_{\ell^1}>L_u^*/\Lambda,\quad0\leqslant u\leqslant b. \]

Discard $V\in\Omega_x$ if $|c_x(V)|$, its predecessor count in $\Omega_{x-\sigma}$ or its successor count in $\Omega_{x+\sigma}$ exceeds $3\Lambda$ times its mean over $\Omega_x$. Omit the missing count at either endpoint. The mean for successors is $J_{x,x+\sigma}/\#\Omega_x$. This removes at most $\#\Omega_x/\Lambda$ rows. Next discard rows with $|c_x(V)|<L_x^*/(\Lambda\#\Omega_x)$. Their total mass is $\leqslant L_x^*/\Lambda$. At $b$ this leaves $\mathbb T'_b$. If $x<b$, remove rows with \[ \#\{T\in\mathbb T''_{x+\sigma}:V\leftrightarrow T\} <\frac{J_{x,x+\sigma}}{\Lambda\#\Omega_x}. \] They have at most $J_{x,x+\sigma}/\Lambda$ edges to $\mathbb T''_{x+\sigma}$. Apply \eqref{sel:loss} with $F=\#\Omega_x,L_x^*,J_{x,x+\sigma}$, respectively.

To pass from the total predecessor count for $x<b$ to the fixed-time bound \eqref{eq:fixed-time}, we count each occupied pair $(T,j)$ only once, as in Claim~1. For a set $W$ of remaining rows let \[ L_{x+\sigma}(W)=\sum_{T\in\mathbb T''_{x+\sigma}} \left|\sum_{V\in W}c_x(V)M_{x,x+\sigma}(V,T)\right|. \] By \eqref{selection:cap}, $\|c'_{x+\sigma}\|_{\ell^1}\leqslant L_{x+\sigma}(W)$ on restriction to $W$. Hence \eqref{sel:loss} allows us to discard $W$ whenever $L_{x+\sigma}(W)\leqslant L_{x+\sigma}^*/\Lambda$.

In each block at time $j$, group the rows by the dyadic $r$-square containing $k/H$, where $r=R_{x+\sigma}/R_x$. Let $\mathcal G$ be the collection of all such groups and define \begin{align*} W_\lambda = \bigcup_{\substack{G\in\mathcal G,\, \#G>\lambda}} G,\quad \mathcal I_\lambda = \bigl\{(T,j(V)): V\in W_\lambda,\ T\in\mathbb T''_{x+\sigma},\ V\leftrightarrow T\text{ and } d_T(q_V)\leqslant\Gamma r\bigr\}. \end{align*} By \eqref{eq:tails}, Cauchy--Schwarz in $(T,j)$ and the dual of \eqref{eq:analytic}, we obtain \begin{align*} L_{x+\sigma}(W_\lambda)^2 &\leqslant\#\mathcal I_\lambda \sum_j\sum_{T\in\mathbb T''_{x+\sigma}} \left|\sum_{\substack{V\in W_\lambda\\j(V)=j}} c_x(V)M_{x,x+\sigma}(V,T)\right|^2+\RapDec(R)\\ &\lesssim\#\mathcal I_\lambda\sum_{V\in W_\lambda}|c_x(V)|^2+\RapDec(R)\\ &\lesssim\#\mathcal I_\lambda\, \frac{\Lambda L_x^*}{\#\Omega_x}\sum_{V\in W_\lambda}|c_x(V)| +\RapDec(R)\\ &\leq \#\mathcal I_\lambda\, \frac{\Lambda (L_x^*)^2}{\#\Omega_x}+\RapDec(R). \end{align*}

If $V$ gives rise to $(T,j)\in\mathcal I_\lambda$, every $V'$ in its group satisfies $d_T(q_{V'})\leqslant(\Gamma+\sqrt2)r\leqslant2\Gamma r$, so $V'\leftrightarrow T$. Distinct pairs count disjoint sets of edges. Thus $\lambda\#\mathcal I_\lambda\leqslant J_{x,x+\sigma}$ and \[ \left(\frac{L_{x+\sigma}(W_\lambda)}{L_{x+\sigma}^*}\right)^2 \lesssim\frac{\Lambda}{\lambda}\frac{J_{x,x+\sigma}}{\#\Omega_x} \left(\frac{L_x^*}{L_{x+\sigma}^*}\right)^2+\RapDec(R). \] The right side is $O(\Lambda^{-3})$ if we take \[ \lambda=\Lambda^4\frac{J_{x,x+\sigma}}{\#\Omega_x} \left(\frac{L_x^*}{L_{x+\sigma}^*}\right)^2 \approx R^{\Delta D-2\Delta Q} \] by \eqref{degree:deg}. Discard $W_\lambda$ and let $\mathbb T'_x$ be the remaining rows. The predecessors of $T\in\mathbb T'_{x+\sigma}$ at time $j$ share a frequency square and satisfy $k/H\in B(rk(T)/H-2j\eta_T,2\Gamma r)$. This disk meets $O(\Gamma^2)$ dyadic $r$-squares, each with at most $\lambda$ remaining rows. This gives \eqref{eq:fixed-time} even if $T\notin\mathbb T''_{x+\sigma}$.

The bounds at the start of the proof now give $\#\mathbb T'_x\approx\#\Omega_x$ and $L_x\approx L_x^*$. Together with the initial deletions, these estimates yield \eqref{eq:coeff-selected} and \eqref{eq:selected}.

It remains to choose $\mathbb T''_x$ on broad steps. We split $\mathbb T'_x$ into $\mathbb T'_{x,\mathrm{con}}$ and $\mathbb T'_{x,\mathrm{non\text{-}con}}$ according as the successor frequencies in $\mathbb T''_{x+\sigma}$ can or cannot be covered by $m$ strips of width $R_{x+\sigma}^{-1}$. To discard the first class we again estimate its contribution $L_{x+\sigma}^{\mathrm{con}}=L_{x+\sigma}(\mathbb T'_{x,\mathrm{con}})$, now using the sixth moment over all times. Duality, H\"older's inequality and \eqref{eq:coeff-selected} give \begin{equation}\label{sel:duality} \left(\frac{L_{x+\sigma}^{\mathrm{con}}}{L_x}\right)^6 \lessapprox\frac{1}{\#\mathbb T'_x} \sup_{|a_T|\leqslant1} \sum_{V\in\mathbb T'_{x,\mathrm{con}}} \left|\sum_{T\in\mathbb T''_{x+\sigma}}a_T M_{x,x+\sigma}(V,T)\right|^6 . \end{equation} After rescaling, the strips have width $r^{-1}$. If $m\lessapprox1$, \eqref{eq:analytic-six} applies with $\lessapprox R^{\Delta A}$ successors per row and at most $\#\mathbb T'_{x+\sigma}$ columns.

Since $L_u\approx L_u^*$ at both levels, \eqref{degree:deg} gives \begin{align*} \left(\frac{L_{x+\sigma}^{\mathrm{con}}}{L_{x+\sigma}}\right)^6 &\lessapprox\left(\frac{L_x}{L_{x+\sigma}}\right)^6 R^{-2\sigma+2\Delta A}\frac{\#\mathbb T'_{x+\sigma}}{\#\mathbb T'_x}\\ &\approx R^{-3(2\Delta Q+\Delta A-\Delta D)-2\sigma+2\Delta A+\Delta A-\Delta D}\\ & = R^{2(\Delta D-\sigma)-6\Delta Q}. \end{align*} The direction increments cancel as in \eqref{ov:narrow}. Since the step is broad, we have $L_{x+\sigma}^{\mathrm{con}}\leqslant L_{x+\sigma}/\Lambda$ for $m=R^{2c}$ and some $c>0$. Otherwise this fails along $R_n\to\infty$ with $m=R_n^{2/n}$. Then $m\lessapprox1$, whence \[ 0=\lim_{n\to\infty}\log_{R_n}\Lambda^{-1} \leqslant\limsup_{n\to\infty}\log_{R_n}\frac{L_{x+\sigma}^{\mathrm{con}}}{L_{x+\sigma}} \leqslant\frac{\Delta D-\sigma}3-\Delta Q<0 . \] Since $L_{x+\sigma}\leqslant L_{x+\sigma}^*$, we can discard this class, leaving $\mathbb T''_{x,\mathrm{non\text{-}con}}$.

At $x$ the retained rows form $\Omega'_x=\mathbb T''_x$, so $\#\mathbb T''_x>\#\Omega_x/\Lambda$. For the energy estimate we need a lower bound on their contribution. Since $c'_x=\mathbf1_{\mathbb T''_x}\,c_x$, \eqref{selection:cap} gives for $x<b$ \begin{equation}\label{sel:retained} L_{x+\sigma}\leqslant L_{x+\sigma}^*<\Lambda\|c'_{x+\sigma}\|_{\ell^1} \leqslant\Lambda L_{x+\sigma}(\mathbb T''_x).\qedhere \end{equation}
\end{proof}

\subsection{Energy growth}
By \eqref{eq:coeff-selected}, \eqref{ov:wp:coeff} holds and the energy of Section~\ref{ov:section} satisfies \[ \mathcal E_x=\frac{L_x^2}{\#\mathbb T'_x} \approx\sum_{V\in\mathbb T'_x}|c_x(V)|^2 \approx\frac{(L_x^*)^2}{\#\Omega_x} \approx R^{2Q_\sigma(x)}\|\nu\|. \] Since $\#\mathbb T'_x\approx\#\Omega_x$, Definition~\ref{def:exponents} gives \eqref{ov:pairs} on the mesh. Summing over steps, we obtain \begin{equation}\label{degree:ratio} \lim_{R\to\infty}\log_R\frac{\#\mathbb T'_y}{\#\mathbb T'_x} = A_\sigma(y)-A_\sigma(x)-D_\sigma(y)+D_\sigma(x), \quad x<y. \end{equation} For consecutive levels, \eqref{eq:selected} gives \[ \frac{\#\{(V,T)\in\mathbb T'_x\times\mathbb T'_{x+\sigma}:V\leftrightarrow T\}} {\#\mathbb T'_{x+\sigma}} \approx\frac{\#\mathbb T'_x}{\#\mathbb T'_{x+\sigma}}R^{\Delta A} \approx R^{\Delta D}. \] This is an average over $T$. For each $T\in\mathbb T'_{x+\sigma}$, \eqref{eq:fixed-time} gives \begin{equation}\label{degree:proportion} \frac{\#\{V\in\mathbb T'_x:V\leftrightarrow T,\ j(V)=j\}}{R^{\Delta D}} \lessapprox R^{-2\Delta Q}\approx\frac{\mathcal E_x}{\mathcal E_{x+\sigma}}. \end{equation} To bound the fraction at a given $T$, we still need a lower bound on the number of predecessors of $T$ on the retained paths. Summing in $j$ and averaging in $T$ gives $1\lessapprox r^2R^{-2\Delta Q}$, since $I_{x+\sigma,j(T)}$ contains at most $r^2$ intervals $I_{x,j}$. Thus $\Delta Q\leqslant\sigma$.

Applying Cauchy--Schwarz to \eqref{sel:retained}, first in $T$ and then in $V$, we obtain \begin{align*} \mathcal E_{x+\sigma} &\lessapprox\sum_{T\in\mathbb T''_{x+\sigma}} \left|\sum_{V\in\mathbb T''_x} c_x(V)M_{x,x+\sigma}(V,T)\right|^2\\ &\lessapprox r^{-2}R^{\Delta D}\! \sum_{V\in\mathbb T''_x}|c_x(V)|^2 \#\{T\in\mathbb T''_{x+\sigma}:V\leftrightarrow T\}\\ &\lessapprox R^{\Delta A+\Delta D-2\sigma}\mathcal E_x . \end{align*} Both counts are bounded by \eqref{eq:selected}. Taking logarithms and summing over adjacent levels yields \begin{equation}\label{degree:identity} A_\sigma(y)-A_\sigma(x)+D_\sigma(y)-D_\sigma(x) \geqslant 2(y-x)+2\big(Q_\sigma(y)-Q_\sigma(x)\big), \quad x<y. \end{equation}

Extend $A_\sigma,D_\sigma,Q_\sigma$ by linear interpolation. We have $0\leqslant A_\sigma'\leqslant2$, $0\leqslant D_\sigma'\leqslant4$ and $Q_\sigma'\leqslant1$ almost everywhere. Thus $x-Q_\sigma(x)$ is nondecreasing and by \eqref{eq:energy-bound}, \[ 0\leqslant x-Q_\sigma(x)\leqslant b-Q_\sigma(b)=(1-\alpha+\beta)b. \] By Arzel\`a--Ascoli and Helly's selection theorem, along a sequence $\sigma\to0^+$ we have $A_\sigma\to A$ and $D_\sigma\to D$ uniformly, and $Q_\sigma(x)\to Q(x)$ at every $x\in[0,b]$. Thus $x-Q(x)$ is nondecreasing, so $Q$ has bounded variation and $Q'\leqslant1$ almost everywhere. The inequalities \eqref{eq:energy-bound} and \eqref{degree:identity} hold on the whole interval by interpolation and give \eqref{ov:energy} and \eqref{ov:balance} in the limit. In particular, \[ A'(x)+D'(x)\geqslant2+2Q'(x)\quad\text{for almost every }x\in(0,b). \]
\par\endgroup

\section{Paths of wave packets}\label{sec:paths}
\begingroup
\setlength{\abovedisplayskip}{5.5pt plus 2pt minus 2pt}
\setlength{\belowdisplayskip}{5.5pt plus 2pt minus 2pt}

Along a path $\pi=(V_0,\ldots,V_b)$ let $V_x=(\Theta_x,j_x,k_x)$ and $\xi_x=\xi_{\Theta_x}$. We use a single family $E$ of paths to count directions from a fixed initial wave packet $v$ and times from a fixed final wave packet $w$.

\subsection{Choosing successors}

Fix $\sigma$. On a broad step $[u,u+\sigma]$, the successors of $V\in\mathbb T''_u$ in $\mathbb T''_{u+\sigma}$ require more than $R^{2c}$ strips of width $R_{u+\sigma}^{-1}$. One strip could still contain most of them, so we thin out the successors to obtain \eqref{ov:p:strip}.

\begin{lemma}\label{path:triple}
Let $c,C,r>0$, $R\geqslant R_0(c,C)$ and $\Xi\subset\R^2$ with $\#\Xi\leqslant R^C$. Suppose that at least $R^{2c}$ strips of width $r$ are needed to cover $\Xi$. Then there exists a subset $\Xi_0\subset\Xi$ such that \[ \#\Xi_0=\lfloor R^{c/4}\rfloor,\quad \sup_{S:\,\mathrm{width}(S)=r}\#(\Xi_0\cap S)\leqslant2 . \]
\end{lemma}

\begin{proof}
Delete the points in any $r$-strip containing more than a fraction $R^{-c}$ of those left. After $j$ deletions at most $e^{-jR^{-c}}\#\Xi$ remain. Since $1+R^c\log\#\Xi<R^{2c}$, we stop with a nonempty $\Xi'$ satisfying \[ 1\leqslant\sup_{S:\,\mathrm{width}(S)=r}\#(\Xi'\cap S) \leqslant R^{-c}\#\Xi'. \] If $p,q,z$ lie in one $r$-strip and $|p-q|=\mathrm{diam}\{p,q,z\}>0$, then \[ |p-q|\dist(z,\ell_{pq})=2\,\mathrm{area}(\triangle pqz)\lesssim r|p-q|. \] Given $p,q$, this puts $z$ in $O(1)$ strips parallel to $\ell_{pq}$, so there are $O(R^{-c}(\#\Xi')^3)$ such triples. Choose $k=\lfloor R^{c/4}\rfloor$ points independently and uniformly from $\Xi'$. By the union bound, the probability of a repetition or of three points in an $r$-strip is at most \[ \binom{k}{2}(\#\Xi')^{-1}+O(k^3 R^{-c})\lesssim R^{-c/4} .\qedhere \]
\end{proof}

Each use of Lemma~\ref{path:triple} costs at most $2\sigma$ in the branching exponent. Summing over $b/\sigma$ steps could lose a fixed power of $R$. Let $\mathcal B_\sigma$ be a maximal $\sqrt\sigma$-separated subset of the left endpoints of broad steps. Then $\#\mathcal B_\sigma\lesssim\sigma^{-1/2}$ and \[ \bigcup_{[u,u+\sigma]\ \mathrm{broad}}[u,u+\sigma] \subset\bigcup_{a\in\mathcal B_\sigma}B(a,2\sqrt\sigma). \] Fix $u<b$ and $V\in\mathbb T''_u$. If $u\notin\mathcal B_\sigma$ we keep any \[ m_u=\min_{V\in\mathbb T''_u}\#\{T\in\mathbb T''_{u+\sigma}:V\leftrightarrow T\} \approx R^{A_\sigma(u+\sigma)-A_\sigma(u)} \] successors of $V$ in $\mathbb T''_{u+\sigma}$ by \eqref{eq:selected}. Otherwise take the minimum of the constants $c(u,\sigma)>0$ over $\mathcal B_\sigma$ and denote it by $c$. Apply Lemma~\ref{path:triple} with strip width $R_{u+\sigma}^{-1}$ to \[ \Xi=\{\xi_T:T\in\mathbb T''_{u+\sigma},\ V\leftrightarrow T\}, \quad V\in\mathbb T''_{u,\mathrm{non\text{-}con}}. \] For each $\xi\in\Xi_0$ we retain one successor $T$ of $V$ with $\xi_T=\xi$. This gives the family $\mathbb T'''_{u,\mathrm{non\text{-}con}}$ of Section~\ref{ov:section}, with $m_u=\lfloor R^{c/4}\rfloor$ outgoing edges at each $V$. Every strip of width $O(R_{u+\sigma}^{-1})$ contains $O(1)$ of their centers.

Let $E^{\mathrm{pre}}$ consist of paths starting in $\mathbb T''_0$ and following the retained edges, in particular those of $\mathbb T'''_{u,\mathrm{non\text{-}con}}$ at $u\in\mathcal B_\sigma$. Thus $\#E^{\mathrm{pre}}=\#\mathbb T''_0\prod_{u<b}m_u$. Since $0\leqslant A_\sigma(u+\sigma)-A_\sigma(u)\leqslant2\sigma$, the total loss in the exponent is at most $2\sigma\#\mathcal B_\sigma\lesssim\sqrt\sigma$. In particular, \begin{equation}\label{path:size} R^{A_\sigma(y)-A_\sigma(x)-C\sqrt\sigma} \lessapprox\prod_{x\leqslant u<y}m_u \lessapprox R^{A_\sigma(y)-A_\sigma(x)}, \quad x\leqslant y. \end{equation}

\subsection{Two-parameter tubes}\label{sec:pathlaw}

After division by $R$, the initial point of $\pi$ is \[ (z_0,t_0)=R^{-1}(k_0/H-2j_0\xi_0,j_0). \] By nesting, $Rt_0=j_0\in I_{x,j_x}$ at every level. Summing the axis separation bounds of Section~\ref{sec:matrices} at this time gives \begin{equation}\label{angular:axis} \left|z_0+2t_0\xi_x-\frac{R_x k_x}{HR}\right| \lesssim \frac{\Gamma}{R}\sum_{0<u\leqslant x}R_u \lessapprox R^{x-1}. \end{equation} Over $|t-t_0|\lesssim R^{-s}$ a change of frequency $|\xi-\xi_x|\lesssim R^{-x}$ displaces the line $z=z_0-2(t-t_0)\xi_x$ by $O(R^{-x-s})$. We use this transverse scale while $R^{-x-s}\geqslant R^{x-1}$ (compare \cite[Section~3.8]{CPZ}).

\begin{definition}\label{def:tubes}
Let $[a]_r$ denote the dyadic cube containing $a$ of side length in $[r,2r)$. Given $s\in[0,1]\cap\sigma\mathbb Z$, let $I_s=[t_0]_{4R^{-s}}$. For $2x+s\leqslant1$, the \emph{$(x,s)$-tube} associated with a path $\pi$ is \[ T_x^s=(\Theta_x,I_s,[z_0+2t_0\xi_x]_{R^{-x-s}}). \]
\end{definition}

Since $0\leqslant t_0\leqslant2$, $I_0$ is constant. A value $(\theta,I,Q)$ represents the normalized tube $\{(z,t):t\in I,\ z+2t\xi_\theta\in Q\}$.

Let $X=(X_1,\ldots,X_k)$ be a tuple of labels drawn from $V_x,\Theta_x,I_s,T_x^s$ at any admissible scales. For $F\subset E^{\mathrm{pre}}$, let \[ X(F)=(X_1,\ldots,X_k)(F) =\{(X_1(\pi),\ldots,X_k(\pi)):\pi\in F\}. \] Each tuple is counted once, however many paths realize it. We allow single labels, the empty tuple and the full path. Given $q\in X(F)$, let $F_q=\{\pi\in F:X(\pi)=q\}$. For any tuple $Y$, \[ Y(F_q)=\{a:(q,a)\in(X,Y)(F)\}. \] Thus $F_{(q,a)}=(F_q)_a$ fixes both $X=q$ and $Y=a$.

Call labels \emph{equivalent} if each leaves $\lessapprox1$ choices for the other. At $s=1-2x$, \[ |I_s|\sim |I_{x,j_x}|/R,\quad R^{-x-s}\sim R_x/(HR). \] Thus $j_x$ and $I_s$ specify each other up to $O(1)$ choices. If $a$ is the center of the intercept square, \eqref{angular:axis} gives \[ \left|k_x-\frac{HR}{R_x}a\right| \lesssim \frac{HR}{R_x}\left(R^{-x-s}+\frac{\Gamma R_x}{R}\right) \lesssim H(1+\Gamma). \] Hence $\#V_x(E^{\mathrm{pre}}_T)\lesssim(1+\Gamma)^2$ for $T\in T_x^{1-2x}(E^{\mathrm{pre}})$, with the same bound in reverse. Thus the labels are equivalent.

\subsection{Uniformization}\label{sec:atomchoice}

On a selected broad step, $c/4$ may be much smaller than the loss $C\sqrt\sigma$ in \eqref{path:size}. A lower bound on $\#E$ alone would allow all directions through some $T_x^s$ to lie in one strip. We therefore apply \cite[Definition~1.7 and Lemma~1.8]{WW} to all tuples simultaneously.

\begin{lemma}\label{path:regular}
There is a family $E\subset E^{\mathrm{pre}}$ with $\#E\approx\#E^{\mathrm{pre}}$ such that, uniformly in $X,Y$ and $q\in X(E)$, \begin{equation}\label{path:atoms} \#Y(E_q)\approx \frac{\#(X,Y)(E)}{\#X(E)} . \end{equation} Moreover, $\#E_q\gtrapprox\#E^{\mathrm{pre}}_q$ for each such $q$.
\end{lemma}

\begin{proof}
Up to order and repetition there are $m=O_\sigma(1)$ tuples $X$. Since $\#E^{\mathrm{pre}}\leqslant R^{C_\sigma}$, dyadic pigeonholing gives $E'\subset E^{\mathrm{pre}}$ of relative size $\rho\gtrsim_\sigma(\log R)^{-m}$ and integers $n_X$ with \[ n_X\leqslant\#E^{\mathrm{pre}}_{X(\pi)}<2n_X,\quad \pi\in E'. \] Starting with $E=E'$, delete $E_q$ whenever $0<\#E_q<\rho\#E^{\mathrm{pre}}_q/(2m)$. Each pair $(X,q)$ contributes at most once, so \[ \#(E'\setminus E)\leqslant\frac{\rho}{2m} \sum_X\sum_{q\in X(E^{\mathrm{pre}})}\#E^{\mathrm{pre}}_q =\frac{\rho}{2}\#E^{\mathrm{pre}}=\frac12\#E'. \] Whenever $q\in X(E)$, this leaves $\rho n_X/(2m)\leqslant\#E_q<2n_X$. Since $m/\rho\lessapprox1$, applying the same bound to $(X,Y)$ gives \[ \frac{\#E}{\#X(E)}\approx\#E_q =\sum_{a\in Y(E_q)}\#E_{(q,a)} \approx\#Y(E_q)\frac{\#E}{\#(X,Y)(E)} .\qedhere \]
\end{proof}

This proves \eqref{ov:wp:refinement} and \eqref{ov:wp:multiplicity}. To count inside $E_q$, fix first $(X,Y)$ and then $X$ in \eqref{path:atoms}. For $(q,a)\in(X,Y)(E)$ this gives \[ \#W(E_{(q,a)})\approx\frac{\#(X,Y,W)(E)}{\#(X,Y)(E)} \approx\frac{\#(Y,W)(E_q)}{\#Y(E_q)} . \]

In particular, for $x<b$ and $V\in V_x(E)$, \[ \#V_{x+\sigma}(E_V)\approx\frac{\#(V_x,V_{x+\sigma})(E)}{\#V_x(E)} . \] Conditioning instead on $V_{x+\sigma}$ gives the reverse count in \eqref{ov:wp:branch}. Both assertions concern pairs realized in $E$. The original counts in \eqref{eq:selected} include all edges between $\mathbb T'_x$ and $\mathbb T'_{x+\sigma}$.

To verify the strip bound, fix $T\in T_x^s(E)$ and $u\in\mathcal B_\sigma$ with $x\leqslant u<u+\sigma\leqslant y$. Let $S$ be a strip of width $O(R_{u+\sigma}^{-1})$. The initial segment $(V_0,\ldots,V_u)$ determines $T_x^s$. If $\xi_y\in S$, nesting gives $\dist(\xi_{u+\sigma},S)\lesssim R_{u+\sigma}^{-1}$. Only $O(1)$ of the $m_u$ successors satisfy this bound, and each has exactly $\prod_{u<z<b}m_z$ continuations in $E^{\mathrm{pre}}$. Summing over the initial segments that give $T$ yields \[ \frac{\#\{\pi\in E^{\mathrm{pre}}_T:\xi_y\in S\}}{\#E^{\mathrm{pre}}_T} \lesssim \frac{\prod_{u<z<b}m_z}{\prod_{u\leqslant z<b}m_z} =m_u^{-1}\lesssim R^{-c/4}. \] By Lemma~\ref{path:regular}, $\#E^{\mathrm{pre}}_T\lessapprox\#E_T$, and the paths in $E_T$ are distributed uniformly among $\Theta_y(E_T)$. Hence \begin{equation}\label{path:strip} \frac{\#\{\theta\in\Theta_y(E_T):\xi_\theta\in S\}}{\#\Theta_y(E_T)} \lessapprox \frac{\#\{\pi\in E_T:\xi_y\in S\}}{\#E_T} \lessapprox R^{-c/4}. \end{equation}

\subsection{Limits of the counts}\label{sec:branches}

By \eqref{path:size}, $\#X(E)\leqslant\#E\lessapprox \#\mathbb T'_0 R^{2b}\lesssim R^{3+2b}$ even for the full path. Diagonal extraction gives all limits \[ \lim_*\log_R\#X(E)=\lim_{\sigma\to0^+}\lim_{R\to\infty}\log_R\#X(E) \] at dyadic parameters. Take also $\mathcal B_\sigma\to\mathcal B$ in the Hausdorff metric, allowing $\mathcal B_\sigma=\mathcal B=\varnothing$ throughout.

If $q\in X(E)$ varies with $R,\sigma$, we use the convention \begin{equation}\label{eq:counting} \lim_*\log_R\#Y(E_q) =\lim_*\log_R\frac{\#(X,Y)(E)}{\#X(E)} . \end{equation} If $a$ denotes the right side, \eqref{path:atoms} gives \[ \lim_{\sigma\to0^+}\limsup_{R\to\infty} \sup_{q\in X(E)}|\log_R\#Y(E_q)-a|=0 . \] If $X'$ determines $X$ up to $\lessapprox1$ choices, then \[ \#Y(E_{q'})\leqslant \sum_{q\in X(E_{q'})}\#Y(E_q) \lessapprox\max_{q\in X(E)}\#Y(E_q),\quad q'\in X'(E). \] Thus refinement cannot increase the exponent, and equivalent labels leave it unchanged.

To extend \eqref{eq:counting} to real parameters, let $u,r\geqslant0$ with $2(x+u)+s+r\leqslant1$. Given $T_x^s$, each of the $O(R^{2u})$ choices of $\Theta_{x+u}$ allows $O(R^{2u})$ intercept squares of side $\sim R^{-x-u-s}$, since \[ \sup_{t,t'\in I_s}2|t-t'|\,|\xi_{x+u}-\xi_x|\lesssim R^{-x-s}. \] Refining $s$ to $s+r$ gives $O(R^{3r})$ further choices. In reverse, the same bound leaves $O(1)$ choices for $T_x^s$. Count the triples $(X(\pi),T_x^s(\pi),T_{x+u}^{s+r}(\pi))$ realized by $\pi\in E$. Dropping the middle entry loses at most a bounded factor, while each choice of the first two entries admits $O(R^{4u+3r})$ extensions. Thus \[ \#(X,T_{x+u}^{s+r})(E) \sim\#(X,T_x^s,T_{x+u}^{s+r})(E) \lesssim R^{4u+3r}\#(X,T_x^s)(E). \] Comparison with $T_{\min\{x,y\}}^{\min\{s,t\}}$ gives \[ \left|\lim_*\log_R\frac{\#(X,T_x^s)(E)}{\#(X,T_y^t)(E)}\right| \leqslant4|x-y|+3|s-t|. \] Nesting gives constants $2,1$ for $\Theta_x,I_s$, respectively. Since $V_x$ is equivalent to $T_x^{1-2x}$, all exponents in \eqref{eq:counting} extend by continuity, with Lipschitz constants depending only on tuple lengths. Real parameters below always refer to these extensions.

\subsection{Branching along paths}\label{sec:pathbranching}

To bound the number of predecessors from below, count paths up to $y$. By \eqref{path:size}, \eqref{path:atoms} and \eqref{degree:ratio}, \begin{equation}\label{path:prefix-count} \begin{aligned} \frac{\#E}{\prod_{y\leqslant u<b}m_u} &\approx\#\mathbb T'_0\prod_{u<y}m_u \gtrapprox\#\mathbb T'_0 R^{A_\sigma(y)-C\sqrt\sigma}\approx\#\mathbb T'_y R^{D_\sigma(y)-C\sqrt\sigma}. \end{aligned} \end{equation} The denominator is one for $y=b$. The number of initial segments ending at a given $T$ is $\lessapprox R^{D_\sigma(y)}$ by \eqref{eq:selected}. Each has at most $\prod_{y\leqslant u<b}m_u$ continuations. Hence \[ R^{-C\sqrt\sigma}\#\mathbb T'_y \lessapprox\#V_y(E)\leqslant\#\mathbb T'_y . \]

\begin{lemma}\label{path:degrees}
Let $0\leqslant x\leqslant y\leqslant b$. Given $T\in V_y(E)$ and $q\in(V_0,\Theta_x)(E)$, we have \begin{equation}\label{angular:vertices} \begin{aligned} \lim_*\log_R\#V_x(E_T)=D(y)-D(x),\quad \lim_*\log_R\#\Theta_y(E_q)=A(y)-A(x). \end{aligned} \end{equation}
\end{lemma}

\begin{proof}
Let $x,y$ be dyadic. Given $V_x,\Theta_y$, nesting fixes all intermediate time intervals and frequencies. Definition~\ref{def:edges} leaves $O(\Gamma^2)$ possible positions per step. Hence for each $a\in (V_x,\Theta_y)(E)$, \[ \#(V_x,\ldots,V_y)(E_a) \leqslant(C\Gamma^2)^{b/\sigma}\lessapprox1 . \] By \eqref{eq:selected}, $\#V_x(E_T)\lessapprox R^{D_\sigma(y)-D_\sigma(x)}$ and there are $\lessapprox R^{D_\sigma(x)}$ paths up to each $V_x$. Since $T$ determines $\Theta_y$, the segment bound gives \[ \frac{\#E}{\#\mathbb T'_y}\leqslant\frac{\#E}{\#V_y(E)} \approx\#E_T \lessapprox R^{D_\sigma(x)}\#V_x(E_T)\prod_{y\leqslant u<b}m_u . \] Using \eqref{path:prefix-count} we obtain \[ \#V_x(E_T)\gtrapprox R^{D_\sigma(y)-D_\sigma(x)-C\sqrt\sigma}. \]

The pair $q=(v,\theta)$ specifies $\lessapprox1$ paths to $x$, each with $\prod_{x\leqslant u<b}m_u$ continuations in $E^{\mathrm{pre}}$. Prescribing $\Theta_y$ gives the same multiplicity bound to level $y$. By Lemma~\ref{path:regular}, \[ \prod_{x\leqslant u<b}m_u \leqslant\#E^{\mathrm{pre}}_q\approx\#E_q \lessapprox\#\Theta_y(E_q)\prod_{y\leqslant u<b}m_u . \] Counting continuations to $y$ gives the opposite bound. Thus \[ R^{A_\sigma(y)-A_\sigma(x)-C\sqrt\sigma} \lessapprox\#\Theta_y(E_q)\approx\prod_{x\leqslant u<y}m_u \lessapprox R^{A_\sigma(y)-A_\sigma(x)} \] by \eqref{path:size}. Letting $R\to\infty$ and then $\sigma\to0^+$ proves \eqref{angular:vertices} by continuity.
\end{proof}

Starting at $v\in V_0(E)$, we recover the directional branching function $A(y)=\lim_*\log_R\#\Theta_y(E_v)$ by taking $x=0$ in \eqref{angular:vertices}. Looking back from $w\in V_b(E)$, we have $D(b)-D(x)=\lim_*\log_R\#V_x(E_w)$. Since $w$ fixes $\Theta_x$, $D$ records the joint branching of the predecessors in time and position. To isolate the contribution of time, let \[ L(s)=\lim_*\log_R\#I_s(E_w). \] The time branching function $L$ satisfies $L(0)=0$. By nesting, for $0\leqslant s\leqslant t\leqslant1$ (cf.~\cite[Definition~2.22]{OS}), \[ 0\leqslant L(t)-L(s) =\lim_*\log_R\#I_t(E_q)\leqslant t-s,\quad q\in(V_b,I_s)(E). \]

At $s=1-2x$, each $V_x$ allows $O(1)$ choices of $I_s$, so $\#(V_x,I_s)(E_w)\sim\#V_x(E_w)$. By \eqref{path:atoms}, \[ D(b)-D(x)=L(s)+\lim_*\log_R\#V_x(E_{(w,I)}),\quad I\in I_s(E_w). \] The last term measures spatial branching, since $I$ leaves only $O(1)$ choices for $j_x$. To bound the time contribution from below we count the occupied pairs $(V_y,I_{1-2x})$ as in Claim~1.

\begin{lemma}\label{path:time}
Let $0\leqslant x\leqslant y\leqslant b$. At each $T\in V_y(E)$, \begin{equation}\label{eq:time-general} 2\big(Q(y)-Q(x)\big)\leqslant \lim_*\log_R\#I_{1-2x}(E_T)\leqslant 2(y-x). \end{equation} In particular, for $0\leqslant s\leqslant1$, \begin{equation}\label{eq:time} L(s)\geqslant 2\big(Q(b)-Q(b-s/2)\big)\geqslant(\alpha-\beta)s . \end{equation}
\end{lemma}

\begin{proof}
Take dyadic $x<y$ and $(T,I)\in(V_y,I_{1-2x})(E)$. There are $O(1)$ choices for $j_x$, each determining $j_u$ for $x\leqslant u<y$. Multiplying \eqref{degree:proportion} along the segment gives \[ \#(V_x,\ldots,V_y)(E_{(T,I)}) \lessapprox\prod_{x\leqslant u<y} \left(R^{D_\sigma(u+\sigma)-D_\sigma(u)} \frac{\mathcal E_u}{\mathcal E_{u+\sigma}}\right) =R^{D_\sigma(y)-D_\sigma(x)}\frac{\mathcal E_x}{\mathcal E_y}. \] Each segment admits $\lessapprox R^{D_\sigma(x)}$ choices up to $x$ and at most $\prod_{y\leqslant u<b}m_u$ continuations. Summing over the occupied pairs gives \[ \frac{\#E}{\prod_{y\leqslant u<b}m_u} \lessapprox\#(V_y,I_{1-2x})(E)\, R^{D_\sigma(y)}\frac{\mathcal E_x}{\mathcal E_y}. \] Comparison with \eqref{path:prefix-count} cancels $R^{D_\sigma(y)}$. Since $L_y^2=\#\mathbb T'_y\,\mathcal E_y$, we obtain \begin{equation}\label{path:occupied} L_y^2\lessapprox R^{C\sqrt\sigma} \#(V_y,I_{1-2x})(E)\,\mathcal E_x . \end{equation} Now \eqref{path:atoms} gives, for every $T\in V_y(E)$, \[ \#I_{1-2x}(E_T) \approx\frac{\#(V_y,I_{1-2x})(E)}{\#V_y(E)} \gtrapprox R^{-C\sqrt\sigma}\frac{\mathcal E_y}{\mathcal E_x} \] since $\#V_y(E)\leqslant\#\mathbb T'_y$. The upper bound $\#I_{1-2x}(E_T)\lesssim R^{2(y-x)}$ follows from $Rt_0\in I_{y,j_y}$. Taking logarithms, then letting $R\to\infty$ and $\sigma\to0^+$, gives \eqref{eq:time-general} at dyadic levels.

To recover the fraction in Claim~1, repeat the decomposition of $D(b)-D(x)$ with $T$ in place of $w$. By \eqref{path:atoms}, \[ \#V_x(E_{(T,I)})\approx \frac{\#(V_x,I_{1-2x})(E_T)}{\#I_{1-2x}(E_T)} \sim\frac{\#V_x(E_T)}{\#I_{1-2x}(E_T)} . \] A physical interval $J$ of length $R^{2x}$ meets $O(1)$ intervals $I_{x,j}$, each allowing $O(1)$ values of $I_{1-2x}$. Consequently \[ \frac{\#\{V\in V_x(E_T): I_{x,j(V)}\cap J\ne\varnothing\}} {\#V_x(E_T)} \lessapprox R^{C\sqrt\sigma}\frac{\mathcal E_x}{\mathcal E_y}. \]

To allow for jumps of $Q$, take dyadic $x'\to x^+$ and $y'\to y^-$. Monotonicity of $t-Q(t)$ gives \[ Q(y')-Q(x')\geqslant Q(y)-Q(x)-(y-y')-(x'-x). \] By continuity of the conditional exponents in Section~\ref{sec:branches}, \[ \lim_{x'\to x^+,\,y'\to y^-}\lim_*\log_R \frac{\#(V_{y'},I_{1-2x'})(E)}{\#V_{y'}(E)} =\lim_*\log_R\#I_{1-2x}(E_T). \] This proves the lower bound for $x<y$. At $x=y$ the count has exponent zero. Taking $y=b$ and $x=b-s/2$ in \eqref{eq:time-general} and applying \eqref{ov:energy} proves \eqref{eq:time}.
\end{proof}

\subsection{Counting initial wave packets}

We now let the initial point vary inside a fixed $(x,s)$-tube, as in \eqref{ov:ratio} when $s=0$.

\begin{definition}\label{def:branch}
Let $x,s\geqslant0$ with $2x+s\leqslant1$. The multiplicity exponent of a tube $T\in T_x^s(E)$ is \[ \Phi(x,s)=\lim_*\log_R\#V_0(E_T). \]
\end{definition}

Given $V_0$, $\Theta_x$ identifies $T_x^s$ and conversely, so \[ \sum_{v\in V_0(E)}\#\Theta_x(E_v) =\#(V_0,T_x^s)(E)=\sum_{T\in T_x^s(E)}\#V_0(E_T). \] By \eqref{angular:vertices} and \eqref{eq:counting}, \begin{equation}\label{path:balance} \lim_*\log_R\#T_x^s(E) =\lim_*\log_R\#V_0(E)+A(x)-\Phi(x,s). \end{equation} Since $T_{x+u}^{s+r}$ leaves $O(1)$ choices for $T_x^s$, subtracting \eqref{path:balance} at the two scales yields, for $T\in T_x^s(E)$, \begin{equation}\label{eq:branch} \lim_*\log_R\#T_{x+u}^{s+r}(E_T) =\Phi(x,s)-\Phi(x+u,s+r)+A(x+u)-A(x) \end{equation} whenever $u,r\geqslant0$ and $2(x+u)+s+r\leqslant1$. The left side lies in $[0,4u+3r]$ by Section~\ref{sec:branches}. On the boundary $s=1-2x$, equivalence with $V_x$ and \eqref{angular:vertices} give \begin{equation}\label{path:boundary} \Phi(x,1-2x)=D(x). \end{equation}

Fix dyadic $x$ and $(v,\theta)\in(V_0,\Theta_x)(E)$, determining $T\in T_x^0(E)$. Restricting the count in \eqref{ov:return} to $\theta$ and $T$ gives \begin{equation}\label{path:return} \lim_*\log_R\#\bigg(\bigcup_{w\in V_b(E_{(v,\theta)})} V_0(E_{(T,w)})\bigg)=A(b)-A(x)+D(b), \end{equation} where, for this union, $\lim_*$ means that the upper and lower limits in $R$ converge to the same value as $\sigma\to0^+$, uniformly in $(v,\theta)$. By \eqref{angular:vertices} and the multiplicity bound for fixed $v,\Theta_b$, \[ \lim_*\log_R\#V_b(E_{(v,\theta)}) =\lim_*\log_R\#\Theta_b(E_{(v,\theta)})=A(b)-A(x). \] Each $w$ leaves $\lessapprox1$ choices for $T$, so by \eqref{path:atoms}, $\#V_0(E_{(T,w)})\approx\#V_0(E_w)$ has exponent $D(b)$.

To control the overlap, take dyadic $0<s<b$. Since $V_0$ determines $I_s$, \eqref{path:atoms} and \eqref{eq:time} give \[ \frac{\#\{v'\in V_0(E_{(T,w)}): |t_0(v')-t_0(v)|<R^{-s}\}} {\#V_0(E_{(T,w)})} \lessapprox \frac{1}{\#I_s(E_w)}\lessapprox R^{-(\alpha-\beta)s/2} \] for sufficiently small $\sigma$ and then large $R$. Discard these $v'$. For each remaining $v'$, subtracting \eqref{angular:axis} at $v,v'$ gives \[ \left|\xi_b+\frac{z_0(v')-z_0(v)}{2(t_0(v')-t_0(v))}\right| \lessapprox R^{-b+s}. \] This leaves $\lessapprox1$ choices of $\Theta_{b-s}$ for paths from $v$ and $v'$ with a common endpoint. Since $v$ and the final frequency square determine $w$ up to $\lessapprox1$ choices, \[ \#\big(V_b(E_{(v,\theta)})\cap V_b(E_{(T,v')})\big) \lessapprox\max_{\tau\in\Theta_{b-s}(E_v)} \#\Theta_b(E_{(v,\tau)}). \] The right side has exponent $A(b)-A(b-s)\leqslant2s$ by \eqref{angular:vertices}. In particular, \begin{align*} \liminf_{\sigma\to0^+}\liminf_{R\to\infty} \log_R\#\bigg(\bigcup_{w\in V_b(E_{(v,\theta)})}V_0(E_{(T,w)})\bigg)&\geqslant A(b)-A(x)+D(b)-\big(A(b)-A(b-s)\big)\\ &\geqslant A(b)-A(x)+D(b)-2s . \end{align*} Let $s\to0^+$. Summing the individual counts gives the matching upper bound.

Varying $v$ in $T$ yields $\Phi(x,0)\geqslant A(b)-A(x)+D(b)$. For the upper bound we use the Frostman condition.

\begin{lemma}\label{path:lines}
At each $0\leqslant x\leqslant b$, \begin{equation}\label{eq:line-bound} \Phi(x,0)+2Q(0)\leqslant \alpha-(\alpha-1)x. \end{equation}
\end{lemma}

\begin{proof}
Take $x$ dyadic and $T=(\theta,I_0,Q)\in T_x^0(E)$. By Proposition~\ref{sel:degrees} and \eqref{eq:unit-packets}, each $v\in V_0(E_T)$ satisfies \[ |c_0^\circ(v)|\geqslant |c_0(v)|\approx \frac{L_0}{\#\mathbb T'_0}\gtrsim\frac{L_0^2}{\#\mathbb T'_0\|\nu\|} \approx R^{2Q_\sigma(0)}. \] Let $a$ be the center of $Q$. All $(Rz_0,Rt_0)$ lie within $O(R^{1-x})$ of the segment $z=Ra-2t\xi_\theta$, $0\leqslant t\leqslant2R$. Cover them by $O(R^x)$ balls $B_i$ of radius $R^{1-x}$. The axis of each $v$ stays within $O(1)$ of its initial point during $I_{0,j_0}$. Since $R^{1-x}\geqslant R^{1/2}$, \eqref{eq:packet-decay} and \eqref{eq:unit-packets} give \begin{align*} R^{2Q_\sigma(0)}\#V_0(E_T) \lessapprox \int\sum_{v\in V_0(E_T)}|\phi_v|\,d\nu\lesssim \sum_i\nu(2B_i)+\RapDec(R) \lesssim R^x(R^{1-x})^\alpha . \end{align*} Taking logarithms and passing to the limit gives \eqref{eq:line-bound} by continuity.
\end{proof}

Let $h=\max\{x\in[0,b]:A(x)=0\}$. The count through one $v$ in \eqref{path:return} has the same exponent throughout $[0,h]$, while \eqref{eq:line-bound} is strongest at $h$. At this scale it suffices to prove \begin{equation}\label{eq:target} \Phi(h,0)+2Q(0)\geqslant1+2Q(b)+(\alpha-\beta)(b-h). \end{equation}
\par\endgroup
\section{Counting in two-parameter tubes}\label{sec:diagonals}

We seek a lower bound for $\Phi(h,0)-D(b)-A(b)$, the exponent in \eqref{ov:ratio} at $x=h$. All $T_x^0$ have length $R$. To use \eqref{eq:time} we must also count the shorter $(x,s)$-tubes with $s>0$.

\subsection{The two incidence counts}\label{sec:refinements}

Let $x,s\geqslant0$ and $d>0$ be dyadic with $2(x+d)+s\leqslant1$. Rescaling $T\in T_x^s(E)$ gives tubes $T'\in T_{x+d}^s(E_T)$ and cubes $Q\in T_x^{s+d}(E_T)$ of width $\sim R^{-d}$ (Figure~\ref{ov:figgrid}). A double count of the tube--cube incidences in $E_T$ gives \[ \sum_{T'\in T_{x+d}^s(E_T)}\#T_x^{s+d}(E_{(T,T')}) =\#(T_{x+d}^s,T_x^{s+d})(E_T) =\sum_{Q\in T_x^{s+d}(E_T)}\#T_{x+d}^{s}(E_{(T,Q)}). \] By \eqref{path:atoms} in $E_T$, the summands on each side are comparable. Hence for every such $T'$ and $Q$, \begin{equation}\label{angular:density} \frac{\#T_x^{s+d}(E_T)}{\#T_x^{s+d}(E_{(T,T')})} \approx \frac{\#T_{x+d}^s(E_T)}{\#T_{x+d}^s(E_{(T,Q)})} . \end{equation} Let $G_d(x,s)$ be the limiting base-$R$ logarithm of either ratio. The denominators count cubes per tube and tubes per cube, respectively. From the latter exponent we subtract the contribution of a single initial wave packet. Let \begin{equation}\label{angular:graph} \begin{aligned} C_d(x,s)&=\lim_*\log_R\#T_x^{s+d}(E_{(T,T')}),\\ B_d(x,s)&=\lim_*\log_R\#T_{x+d}^s(E_{(T,Q)})-\big(A(x+d)-A(x)\big). \end{aligned} \end{equation} The limits are uniform in the occupied labels by \eqref{eq:counting}. They extend to real parameters by Section~\ref{sec:branches}.

\begin{lemma}\label{angular:drops}
On $2(x+d)+s\leqslant1$ we have \begin{align} \Phi(x,s)-\Phi(x,s+d)&=G_d(x,s)+C_d(x,s),\label{angular:timegain}\\ \Phi(x,s)-\Phi(x+d,s)&=G_d(x,s)+B_d(x,s).\label{angular:pair} \end{align} Here $0\leqslant G_d\leqslant3d$, $0\leqslant C_d\leqslant d$ and $0\leqslant B_d\leqslant2d$. The functions $C_d$ and $B_d$ are nonincreasing in $x$ and $s$, respectively. All three functions are Lipschitz in $(x,s)$ uniformly in $d$.
\end{lemma}

\begin{proof}
By \eqref{eq:branch}, \begin{gather*} \lim_*\log_R\#T_x^{s+d}(E_T)=\Phi(x,s)-\Phi(x,s+d),\\ \lim_*\log_R\#T_{x+d}^s(E_T)=\Phi(x,s)-\Phi(x+d,s)+A(x+d)-A(x). \end{gather*} Subtracting the denominator exponents in \eqref{angular:graph} cancels $A(x+d)-A(x)$ in the second line and proves both identities. Each ratio in \eqref{angular:density} is at least one.

The two intercepts differ by $2t_0(\xi_{x+d}-\xi_x)$. Its oscillation on $I_{s+d}$ is at most $2|I_{s+d}|\,|\xi_{x+d}-\xi_x| \lesssim R^{-x-s-d}$. Thus $(T',I_{s+d})$ determines $Q$ up to $O(1)$ choices, and $(Q,\Theta_{x+d})$ determines $T'$ up to $O(1)$ choices. Nesting gives $E_{(T,Q)}=E_Q$, whereas $T'$ leaves $O(1)$ possible parents $T$. Thus by \eqref{path:atoms}, \begin{align*} \#T_x^{s+d}(E_{(T,T')}) \sim\#I_{s+d}(E_{(T,T')})\approx\#I_{s+d}(E_{T'}),\quad \#T_{x+d}^s(E_Q)\sim\#\Theta_{x+d}(E_Q). \end{align*} Passing to the limit gives \begin{gather} C_d(x,s)=\lim_*\log_R\#I_{s+d}(E_{T'}),\label{angular:timecount}\\ B_d(x,s)+A(x+d)-A(x)=\lim_*\log_R\#\Theta_{x+d}(E_Q). \label{angular:dircount} \end{gather} We have $\#I_{s+d}(E_{T'})\lesssim R^d$ and $\#\Theta_{x+d}(E_Q)\lesssim R^{2d}$. Fix $(v,\theta)\in(V_0,\Theta_x)(E_Q)$. This pair determines $Q$, so \eqref{angular:vertices} gives \[ \lim_*\log_R\#\Theta_{x+d}(E_Q) \geqslant\lim_*\log_R\#\Theta_{x+d}(E_{(v,\theta)})=A(x+d)-A(x). \] Thus $B_d\geqslant0$. Also $G_d\leqslant3d$ by \eqref{angular:timegain} and \eqref{eq:branch}.

If $x'\geqslant x$ and $s'\geqslant s$, the label $T_{x'+d}^s$ fixes $T_{x+d}^s$ up to bounded multiplicity and $T_x^{s'+d}$ fixes $T_x^{s+d}$. By \eqref{angular:timecount}, \eqref{angular:dircount} and the comparison after \eqref{eq:counting}, \[ C_d(x',s)\leqslant C_d(x,s),\quad B_d(x,s')\leqslant B_d(x,s) \] whenever defined. The Lipschitz bounds follow from those for tuples in Section~\ref{sec:branches}.
\end{proof}

\subsection{Summation along antidiagonals}\label{sec:antidiagonal}

Summing \eqref{angular:pair} at $s=0$ misses every $G_d(x,s)$ with $s>0$. Monotonicity lets us maximize $G_d$ along $x+s=u$ by evaluating $B_d$ farther down its column. Let $d=2^{-n}$ and, for $h\leqslant u\leqslant b-d$, let \[ m_d(u)=\max_{\substack{k\in\mathbb Z\\0\leqslant kd\leqslant u-h}} G_d(u-kd,kd). \] Extend $m_d(u)$ and $B_d(u,1-2(u+d))$ by zero on $(b-d,b]$. Define $m$ on $[h,b]$ and $B$ on $[0,b]$ by \[ m(u)=\liminf_{n\to\infty}\frac{m_d(u)}d,\quad B(u)=\liminf_{n\to\infty}\frac{B_d(u,1-2(u+d))}d . \] They are measurable and bounded by Lemma~\ref{angular:drops}.

\begin{proposition}\label{prop:diagonal}
We have \begin{equation}\label{diagonal:ineq} \Phi(h,0)-D(b)-A(b)\geqslant \int_h^b\big(m(u)-A'(u)\big)\,du+\int_h^b B(x)\,dx . \end{equation} Moreover, for almost every $h<x<x+s<b$, \begin{equation}\label{diagonal:density} m(x+s)\geqslant\liminf_{n\to\infty}\frac{G_d(x,s)}d . \end{equation}
\end{proposition}

\begin{proof}
The case $h=b$ follows from \eqref{path:boundary}. Assume $2d<b-h$. Compute $\Phi(x,s)-\Phi(x+d,s+d)$ in both orders by \eqref{angular:timegain} and \eqref{angular:pair}. Monotonicity of $C_d$ gives \eqref{ov:exchange}, \begin{align*} G_d(x,s+d)-G_d(x+d,s) &= C_d(x+d,s)-C_d(x,s) + B_d(x,s)-B_d(x,s+d)\\ &\leqslant B_d(x,s)-B_d(x,s+d) \end{align*} whenever $x+s+2d\leqslant b$.

To sum this inequality, translate the mesh by $\tau\in[0,d)$. Let $x_k=h+\tau+kd$ and $\ell=\lfloor(b-h-\tau)/d\rfloor$, so $x_\ell\leqslant b<x_{\ell+1}$. Along the antidiagonal $x+s=x_k$, \[ m_d(x_k)=\max_{0\leqslant i\leqslant k}G_d(x_i,(k-i)d), \quad0\leqslant k<\ell. \] Starting at a maximizing $i$, apply \eqref{ov:exchange} at $(x_j,(k-j-1)d)$ for $i\leqslant j<k$. Each drop in $B_d$ is nonnegative, so we can extend the sum back to $j=0$, giving \[ m_d(x_k)-G_d(x_k,0)\leqslant \sum_{j=0}^{k-1}\big[B_d(x_j,(k-j-1)d)-B_d(x_j,(k-j)d)\big]. \] Each drop occurs on one antidiagonal, so summing down the columns gives \begin{align*} \sum_{k=0}^{\ell-1}\big(m_d(x_k)-G_d(x_k,0)\big) &\leqslant\sum_{j=0}^{\ell-2}\sum_{k=j+1}^{\ell-1} \big[B_d(x_j,(k-j-1)d)-B_d(x_j,(k-j)d)\big]\\ &=\sum_{j=0}^{\ell-1}\big[B_d(x_j,0)-B_d(x_j,(\ell-j-1)d)\big]. \end{align*} The term $j=\ell-1$ vanishes. On the top row \eqref{angular:pair} gives \[ \sum_{j=0}^{\ell-1}\big(G_d(x_j,0)+B_d(x_j,0)\big) =\sum_{j=0}^{\ell-1}\big(\Phi(x_j,0)-\Phi(x_{j+1},0)\big) =\Phi(h+\tau,0)-\Phi(x_\ell,0). \] Combining these two sums yields \begin{equation}\label{diagonal:grid} \sum_{j=0}^{\ell-1}\big[m_d(x_j)+B_d(x_j,(\ell-j-1)d)\big] \leqslant\Phi(h+\tau,0)-\Phi(x_\ell,0). \end{equation} In column $x_j+d$ the sum stops at depth \[ (\ell-j-1)d=x_\ell-x_j-d\leqslant b-x_j-d =\frac12\big(1-2(x_j+d)\big). \] Since $B_d(x_j,\cdot)$ is nonincreasing, we may replace $(\ell-j-1)d$ by $1-2(x_j+d)$ in \eqref{diagonal:grid}.

Averaging over $\tau$ allows arbitrary $h$. The points $x_j$ with $j<\ell$ sweep out $[h,b-d]$ once, while $b-x_\ell$ is the remainder of $b-h-\tau$ modulo $d$. Thus \[ \frac1d\int_h^{b-d}\big(m_d(x)+B_d(x,1-2(x+d))\big)\,dx \leqslant\frac1d\int_0^d\big(\Phi(h+t,0)-\Phi(b-t,0)\big)\,dt . \] Fatou's lemma and continuity of $\Phi$ give $\int_h^b(m+B)\leqslant\Phi(h,0)-\Phi(b,0)$. Use $\Phi(b,0)=D(b)$ and $\int_h^b A'=A(b)$ to obtain \eqref{diagonal:ineq}.

In \eqref{diagonal:density}, rounding $s$ to the nearest mesh point could cost $O(d)$, as large as $G_d$ itself. Fix $u\in(h,b)$. If the inequality fails on a set of positive measure in $s$, there are $c>m(u)$ and $n_0$ for which \[ F=\bigcap_{n\geqslant n_0} \{s\in(0,u-h):G_{2^{-n}}(u-s,s)\geqslant c\,2^{-n}\} \] has positive measure. At a density point $s_0$ of $F$ let $k=\lfloor s_0/d\rfloor$. Since $|kd-s_0|\leqslant d$, we have \[ \dist(kd,F)\leqslant |(s_0-2d,s_0+2d)\setminus F|=o(d). \] The uniform Lipschitz bound now gives $m_d(u)\geqslant G_d(u-kd,kd)\geqslant cd-o(d)$, contrary to $c>m(u)$. Fubini's theorem in the coordinates $(u,s)=(x+s,s)$ proves \eqref{diagonal:density}.
\end{proof}

\subsection{The projection estimates}\label{sec:angular}

To bound $G_d(x,s)$ from below we project along the rescaled \mbox{$(x+d,s)$-tubes} as in \eqref{ov:proj}. Let $|F|_\delta$ denote the covering number by $\delta$-balls.

\begin{definition}\label{proj:config}
A \emph{$(Z,\Theta)$-configuration} consists of a finite nonempty set $Z\subset B^3(0,C)$ and a nonempty family $\Theta(z)$ of squares in $B^2(0,C)$ from a common translated grid with spacing $\sim\delta$ at each $z\in Z$. Let $\Theta=\bigcup_{z\in Z}\Theta(z)$ and $Z_\theta=\{z\in Z:\theta\in\Theta(z)\}$. Let $\xi_\theta$ be the center of $\theta$ and $\Proj_\theta$ the orthogonal projection onto $v_\theta^\perp$, where $v_\theta=(-2\xi_\theta,1)$.
\end{definition}

\begin{definition}\label{def:discrete-frostman}
A finite nonempty set $F\subset\R^n$ is \emph{$(\delta,s)$-Frostman} if \[ \sup_{a\in\R^n}\#(F\cap B(a,r))\lessapprox r^s\#F, \quad\delta\leqslant r\leqslant1. \] A family of squares is $(\delta,s)$-Frostman if its set of centers is $(\delta,s)$-Frostman.
\end{definition}

The bounds in \eqref{ov:p:points}--\eqref{ov:p:strip} are uniform in $z\in Z$.

\begin{proposition}[Projection estimates]\label{prop:projection}
Let $e\in(0,3]$, $p\in(0,2]$. Fix a $(Z,\Theta)$-configuration.
\par\noindent\textup{(i)} If \emph{\eqref{ov:p:points}--\eqref{ov:p:uniform}} hold, then \begin{equation}\label{proj:basic} \max_{\theta\in\Theta}|\Proj_\theta Z_\theta|_\delta \gtrapprox\delta^{-\min\{e,\max\{1,p\},(e+p)/2\}}. \end{equation}
\noindent\textup{(ii)} If \emph{\eqref{ov:p:points}--\eqref{ov:p:strip} } hold, then \begin{equation}\label{proj:local} \max_{\theta\in\Theta}|\Proj_\theta Z_\theta|_\delta \gtrapprox\delta^{-\min\{e,(e+1)/2,(2e+p)/3\}}. \end{equation}
\end{proposition}

We prove Proposition~\ref{prop:projection} in Section~\ref{sec:projections}.

\begin{corollary}\label{cor:projection}
Let $e\in(0,3]$, $p\in(0,2]$. Assume \emph{\eqref{ov:p:points}--\eqref{ov:p:uniform}}. If \eqref{ov:config} holds for some $\lambda>0$, then \begin{equation}\label{angular:planar} e-\lambda-p\geqslant\min\{(1-p)_+,\lambda\}. \end{equation} If \eqref{ov:p:strip} also holds, then \begin{equation}\label{proj:gain} e\geqslant\min\{1+2\lambda,p+3\lambda\}. \end{equation} In particular, $e\geqslant1+2\lambda$ when $p+\lambda>1$.
\end{corollary}

\begin{proof}
Since $e-\lambda<e$, comparing \eqref{proj:basic} with \eqref{ov:config} gives either $e-\lambda\geqslant\max\{1,p\}$ or $e-\lambda\geqslant(e+p)/2$. Thus $e-\lambda-p$ is at least $(1-p)_+$ in the first case and at least $\lambda$ in the second. Under \eqref{ov:p:strip}, the same comparison with \eqref{proj:local} gives $e-\lambda\geqslant\min\{(e+1)/2,(2e+p)/3\}$, which is equivalent to \eqref{proj:gain}.
\end{proof}

\subsection{Verifying the projection hypotheses}\label{sec:local}

Fix $0<x<b$. For $0<s<1-2x$ let $d=2^{-n}$ and $\lambda(x,s)=\limsup_{n\to\infty}C_d(x,s)/d$. At every point of differentiability of $\Phi(x,\cdot)$ let $e(x,s)=-\partial_s\Phi(x,s)$. The time identity \eqref{angular:timegain} then reads \begin{equation}\label{angular:common} \liminf_{n\to\infty}\frac{G_d(x,s)}{d}=e(x,s)-\lambda(x,s). \end{equation} At $r=\delta$, \eqref{ov:p:directions} gives $\#\Theta(z)\gtrapprox\delta^{-p}$. The parent tube may contain far more than $\delta^{-p}$ directions, so for Corollary~\ref{cor:projection} we must still prove $\#\Theta(z)\gtrapprox\#\Theta$ in every occupied cube.

\begin{lemma}\label{lem:cubeprojection}
Suppose $p=A'(x)>0$. For almost every $s\in(0,1-2x)$ with $\lambda(x,s)>0$, we can find $(Z,\Theta)$-configurations at arbitrarily small scales $\delta$ satisfying \emph{\eqref{ov:p:points}--\eqref{ov:p:uniform}} and \eqref{ov:config} with $e=e(x,s)$ and $\lambda=\lambda(x,s)$. If $x$ is a right accumulation point of $\mathcal B$, these configurations can be chosen to satisfy \emph{\eqref{ov:p:strip}} as well.
\end{lemma}

\begin{proof}
By \eqref{angular:dircount}, the loss in the direction exponent on passing from $T_x^s$ to $T_x^{s+d}$ is $B_d(x,s-d)-B_d(x,s)$ for $s\geqslant d$. Monotonicity and $B_d\leqslant2d$ give, once $3d<1-2x$, \[ 0\leqslant\int_d^{1-2x-2d} \frac{B_d(x,s-d)-B_d(x,s)}d\,ds \leqslant\frac1d\int_0^d B_d(x,t)\,dt\leqslant2d . \] The right side is summable over dyadic $d$. Thus at almost every $s$, \begin{equation}\label{angular:stable} B_d(x,s-d)-B_d(x,s)=o(d). \end{equation} Fix such an $s$ with $e$ defined and $\lambda>0$. By \eqref{angular:common} there is a subsequence along which \[ \frac{C_d(x,s)}d\to\lambda,\quad\frac{G_d(x,s)}d\to e-\lambda . \] Thus $0<\lambda\leqslant\min\{1,e\}$ and $e\leqslant3$ by \eqref{eq:branch}. Differentiability gives, uniformly for $0\leqslant t\leqslant d$, \begin{equation}\label{eq:slopes} \begin{aligned} \Phi(x,s)-\Phi(x,s+t)=et+o(d),\quad A(x+t)-A(x)=pt+o(d). \end{aligned} \end{equation}

Round $x,s$ down to multiples $\bar x,\bar s$ of $d^2/4$. At the mesh depths $t\in[0,d]\cap d^2\mathbb Z$ used below, this changes the limiting exponents by $O(d^2)$. Given $d$, choose $\sigma$ sufficiently small with $d^2/(4\sigma)\in\mathbb N$. If $x$ is a right accumulation point of $\mathcal B$, choose $a\in\mathcal B\cap(x,x+d^2/2)$. Since $\bar x<a<\bar x+3d^2/4$, Hausdorff convergence gives $u\in\mathcal B_\sigma$ with $\bar x<u<u+\sigma<\bar x+d^2$ for all sufficiently small $\sigma$. Now take $R$ sufficiently large with $d^2\log R\geqslant1$. By \eqref{eq:counting} we may require \[ \sup_{q'\in X(E)} \left|\log_R\#Y(E_{q'})-\lim_*\log_R\frac{\#(X,Y)(E)}{\#X(E)} \right|\leqslant d^2 \] simultaneously for the finitely many pairs of tuples below. In particular, if $W$ determines $Y$, then for each $a\in Y(E_{q'})$, \begin{equation}\label{angular:conditional} \left|\log_R\frac{\#W(E_{(q',a)})}{\#W(E_{q'})} +\log_R\#Y(E_{q'})\right|\leqslant3d^2 . \end{equation} Here the limiting logarithms cancel by $\#(X,Y,W)(E)=\#(X,W)(E)$. Since $\delta=R^{-d}\to0$, errors of $o(d)$ in $\log_R$ cost at most $\delta^{-\eps}$ for any fixed $\eps>0$ and small $d$.

Fix $T\in T_{\bar x}^{\bar s}(E)$ and rescale $T$ to unit size by $(z',t')=\big(R^{\bar x+\bar s}(z_0+2t_0\xi_{\bar x}),R^{\bar s}t_0\big)$ followed by a translation into a fixed ball. The labels $T_{\bar x}^{\bar s+t}$ give nested boxes of side lengths $\sim R^{-t}$. Let $Z$ consist of the occupied box centers at $t=d$ and let $Q_z$ be the label $T_{\bar x}^{\bar s+d}$ of the box centered at $z$. Its rescaled directions are $\Theta(z)=\{R^{\bar x}(\tau-\xi_{\bar x}):\tau\in\Theta_{\bar x+d}(E_{Q_z})\}$. Their mesh is $R^{\bar x}/R_{\bar x+d}\sim\delta$ and $\#\Theta=\#\Theta_{\bar x+d}(E_T)$. By \eqref{eq:branch} and \eqref{eq:slopes}, \[ \log_R\#Z=\Phi(x,s)-\Phi(x,s+d)+O(d^2)=ed+o(d). \] Applying \eqref{angular:dircount} at both depths and using \eqref{angular:stable} proves \eqref{ov:p:uniform}, \[ \log_R\frac{\#\Theta}{\#\Theta(z)} =B_d(x,s-d)-B_d(x,s)+O(d^2)=o(d). \]

To verify the two Frostman conditions we use branching at intermediate scales, as in \cite[Section~4]{Shm} and \cite[Lemmas~2.24 and~2.26]{OS}. At each mesh depth $t$, the label $T_{\bar x}^{\bar s+d}$ determines $T_{\bar x}^{\bar s+t}$. Thus for every occupied box $Q$ at depth $t$, \eqref{angular:conditional} and \eqref{eq:branch} give \begin{align*} \log_R\frac{\#(Z\cap Q)}{\#Z} =-\log_R\#T_{\bar x}^{\bar s+t}(E_T)+O(d^2)=\Phi(x,s+t)-\Phi(x,s)+O(d^2)=-et+o(d). \end{align*} To count directions, fix $(v,\theta_0)\in(V_0,\Theta_{\bar x})(E_{Q_z})$. The pair determines $Q_z$, so \eqref{angular:vertices} gives \[ \log_R\#\Theta_{\bar x+t}(E_{Q_z}) \geqslant\log_R\#\Theta_{\bar x+t}(E_{(v,\theta_0)}) \geqslant A(x+t)-A(x)-O(d^2). \] Now apply \eqref{angular:conditional} with $X=T_{\bar x}^{\bar s+d}$, $Y=\Theta_{\bar x+t}$ and $W=\Theta_{\bar x+d}$. Each occupied rescaled square $\tau$ at depth $t$ satisfies \begin{align*} \log_R\frac{\#\{\theta\in\Theta(z):\theta\subset\tau\}}{\#\Theta(z)} =-\log_R\#\Theta_{\bar x+t}(E_{Q_z})+O(d^2)\leqslant-pt+o(d). \end{align*} All errors are uniform in $t$, $z$ and the occupied labels. Given $\delta\leqslant r\leqslant1$, take the largest mesh depth $t$ with $R^{-t}\geqslant r$. An $r$-ball meets $O(1)$ boxes or squares at that depth, and $R^{-t}\leqslant r\delta^{-d}$. Hence for each $\eps>0$ and all sufficiently small $d$, \begin{gather*} \sup_a\frac{\#(Z\cap B(a,r))}{\#Z} \lesssim\delta^{-\eps}R^{-et}\leqslant\delta^{-\eps-ed}r^e,\\ \sup_{z,\eta}\frac{\#\{\theta\in\Theta(z):\xi_\theta\in B(\eta,r)\}} {\#\Theta(z)} \lesssim\delta^{-\eps}R^{-pt}\leqslant\delta^{-\eps-pd}r^p . \end{gather*} This proves \eqref{ov:p:points} and \eqref{ov:p:directions}.

Fix $\theta\in\Theta$. By \eqref{angular:graph}, each $T'\in T_{\bar x+d}^{\bar s}(E_T)$ of rescaled direction $v_\theta$ satisfies \[ \log_R\#T_{\bar x}^{\bar s+d}(E_{(T,T')}) =C_d(x,s)+O(d^2)=\lambda d+o(d). \] Before translation, $z'+2t'\xi_\theta=R^{\bar x+\bar s}(z_0+2t_0\xi_{\bar x+d})$. The right side varies by $O(\delta)$ on $T'$, and the boxes have diameter $O(\delta)$. Hence if $Q_z$ and $Q_w$ are incident to $T'$, writing $z-w=(a,t)$ gives \[ |\Proj_\theta(z-w)|\leqslant |(a,t)-tv_\theta| =|a+2t\xi_\theta|\lesssim\delta . \] Thus each tube contributes $O(1)$ disks. By Lemma~\ref{angular:drops}, each box meets $O(1)$ tubes of this direction, while each tube meets $\approx\delta^{-\lambda}$ boxes. Counting as in \eqref{ov:proj} gives, for any such $T'$, \[ |\Proj_\theta Z_\theta|_\delta \lessapprox\frac{\#Z_\theta}{\#T_{\bar x}^{\bar s+d}(E_{(T,T')})} \lessapprox\delta^\lambda\#Z_\theta \leqslant\delta^\lambda\#Z\approx\delta^{-(e-\lambda)}. \] This proves \eqref{ov:config}.

Finally, at a right accumulation point of $\mathcal B$ use the step $[u,u+\sigma]$ chosen above. A strip of width $\Delta=\delta^d$ pulls back to a strip of width $R^{-\bar x-d^2}\lesssim R_{u+\sigma}^{-1}$. By \eqref{path:strip} at level $\bar x+d$ inside each $Q_z$, increasing $R$ at fixed $\sigma$ ensures \[ \sup_{z\in Z}\sup_{S:\,\mathrm{width}(S)=\Delta} \frac{\#\{\theta\in\Theta(z):\xi_\theta\in S\}}{\#\Theta(z)} \leqslant C_\sigma R^{-c(\sigma)/8}\leqslant d . \] As $d\to0^+$ we have $\Delta^{-1}\lessapprox1$, which proves \eqref{ov:p:strip}.
\end{proof}

\section{Proof of Theorem~\ref{thm:result}}\label{sec:main-proof}

In \eqref{diagonal:ineq} we can bound $m(u)$ using almost any point on the antidiagonal $x+s=u$. For $B(x)$ we must work at depth $s=1-2(x+d)$. We begin with $\int_h^b(m-A')$.

\subsection{Time branching in the interior}

Let $x,s,d\geqslant0$ be dyadic with $x+s+d\leqslant b$. A final wave packet $w\in V_b(E)$ fixes $\Theta_{x+d}$, and \[ z_0+2t_0\xi_{x+d} =(z_0+2t_0\xi_b)+2t_0(\xi_{x+d}-\xi_b). \] Given $(T_b^0,I_s)$, the right side varies by $O(R^{-b}+R^{-s-x-d})=O(R^{-s-x-d})$. Since $w$ is equivalent to $T_b^0$, each $(w,I)\in(V_b,I_s)(E)$ leaves $\lessapprox1$ choices for $T_{x+d}^s$.

At $d=0$ we recover the exponent in \eqref{ov:cubecount}. Since $V_0$ determines $I_s$, \eqref{path:atoms} gives \[ \#V_0(E_{(w,I)})\approx\frac{\#V_0(E_w)}{\#I_s(E_w)}. \] Hence $\Phi(x,s)\geqslant D(b)-L(s)$. Given $T\in T_x^0(E)$, we deduce from \eqref{eq:branch} that \[ \lim_*\log_R\#T_x^s(E_T) =\Phi(x,0)-\Phi(x,s)\leqslant\Phi(x,0)-D(b)+L(s). \] When $d>0$ the same argument counts time intervals on a single $(x+d,s)$-tube. By \eqref{angular:timecount} and nesting, \begin{align*} C_d(x,s)&\geqslant\lim_*\log_R\#I_{s+d}(E_{(w,I)})=\lim_*\log_R\frac{\#I_{s+d}(E_w)}{\#I_s(E_w)} =L(s+d)-L(s). \end{align*} Both comparisons extend to real parameters by continuity.

At almost every $(x,s)$ with $h<x<x+s<b$ and $A'(x)L'(s)>0$, $\lambda(x,s)\geqslant L'(s)>0$. Applying \eqref{angular:planar} to the configurations of Lemma~\ref{lem:cubeprojection} and using \eqref{diagonal:density} and \eqref{angular:common}, we obtain \[ m(x+s)-A'(x)\geqslant e(x,s)-\lambda(x,s)-A'(x) \geqslant\min\{(1-A'(x))_+,\lambda(x,s)\}. \] Hence, by the lower bound on $\lambda(x,s)$, \begin{equation}\label{angular:interior} m(x+s)-A'(x)\geqslant\min\{L'(s),(1-A'(x))_+\} \end{equation} for almost every such pair.

\subsection{Addition on the line}\label{sec:addition}

At $u=x+s$, \eqref{angular:interior} compares $m(u)$ with $A'(u-s)$, whereas \eqref{diagonal:ineq} subtracts $A'(u)$. To exploit the average bound \eqref{eq:time}, we add sets on which $A'$ and $L'$ are large. We need the following form of Macbeath's theorem.

\begin{lemma}\label{lem:addition}
Let $T>0$ and $0<\kappa\leqslant1$. Let $f,g,\ell$ be bounded nonnegative measurable functions on $(0,T)$ with $\ell\leqslant1$. Suppose that $\int_0^v f>0$ and $\int_0^v\ell\geqslant\kappa v$ for every $0<v\leqslant T$. If \[ g(x+y)-f(x)\geqslant\min\{\ell(y),(1-f(x))_+\} \] for almost every $x,y>0$ with $x+y<T$ and $f(x)\ell(y)>0$, then \begin{equation}\label{add:result} \int_0^T(g-f)\geqslant \min_{0\leqslant v\leqslant T}\left(\kappa v+\int_v^T(1-f)_+\right). \end{equation}
\end{lemma}

\begin{proof}
The hypothesis and $\ell\leqslant1$ give $g(x+y)\geqslant\max\{f(x),\ell(y)\}$ for almost every admissible pair. Since both $f$ and $\ell$ have positive integral on every initial interval, Fubini's theorem gives $x_j,y_j\to0^{+}$ such that $g(\cdot+y_j)\geqslant f$ and $g(x_j+\cdot)\geqslant\ell$ almost everywhere on their respective domains. Continuity of translations in $L^1$ yields $g\geqslant\max\{f,\ell\}$ almost everywhere. Therefore, we may truncate $f$ and $g$ at $1$, as this preserves the hypothesis and the right side of \eqref{add:result} and can only decrease the left side.

Let $F(t)=\int_0^t f$ and $F_*(a)=\min_{0\leqslant t\leqslant T}(F(t)-at)$, $G,G_*$ similarly for $g$ and let $H(t)=\int_0^t\ell$. Since $G_*(1)=G(T)-T$, \eqref{add:result} is equivalent to $G_*(1)\geqslant F_*(1-\kappa)$.

Fix $0<c<\kappa$ and $0<\theta<1-c$. To compare the derivatives of $F_*$ and $G_*$, we seek minimizers $x$ for $F_*(\theta)$ and $y$ for $G_*(\theta+c)$ with $y\leqslant x$. Minimality at $x$ gives \[ F(x+r)-F(x)\geqslant\theta r,\quad 0<r\leqslant T-x. \] To combine this bound with $H(r)\geqslant\kappa r$ using Macbeath's theorem~\cite[Theorem, p.~209]{Macbeath}(see also the correction~\cite{MacCorr}), we approximate the integrals by measures of sets. Let \[ E_N(f)=\{t\in(0,T):\{Nt\}<f(t)\},\quad F_N(t)=|E_N(f)\cap(0,t)|, \] where $\{t\}$ denotes the fractional part of $t$. Define $G_N,H_N$ analogously. For each $a\in[0,1]$, periodicity gives $\mathbf1_{[0,a)}(\{N\cdot\})\overset{*}{\rightharpoonup} a$ in $L^\infty(0,T)$. Approximating $f,g,\ell$ from above and below by simple functions yields $F_N\to F$, $G_N\to G$ and $H_N\to H$ pointwise, hence uniformly since the primitives are $1$-Lipschitz.

Let $A_N$ and $B_N$ be the sets of density points of $E_N(f)$ and $E_N(\ell)$, respectively. We claim that, up to a null set, \[ (A_N+B_N)\cap(0,T)\subset E_N(g). \] For each $z\in(A_N+B_N)\cap(0,T)$, the sets $E_N(f)$ and $z-E_N(\ell)$ have a common density point, so their intersection has positive measure. By Fubini's theorem in the variables $(u,z)=(u,u+v)$, for almost every such $z$ we can choose $u$ in this intersection with $g(z)\geqslant\min\{1,f(u)+\ell(z-u)\}$. Since $\{Nz\}\leqslant\{Nu\}+\{N(z-u)\}<f(u)+\ell(z-u)$, we have $z\in E_N(g)$.

Choose $x_N,y_N$ minimizing $F_N(t)-\theta t$ and $H_N(t)-ct$ on $[0,T]$, respectively. Pass to a subsequence with $x_N\to x$. Uniform convergence gives $F(x)-\theta x=F_*(\theta)$ and $y_N\to0$, since $H(t)-ct\geqslant(\kappa-c)t$. Let $s_N=x_N+y_N$. By minimality and the Lebesgue density theorem, for $0<r\leqslant T-s_N$, \begin{align*} |(A_N-x_N)\cap(0,r)| &=F_N(x_N+r)-F_N(x_N)\geqslant\theta r,\\ |(B_N-y_N)\cap(0,r)| &=H_N(y_N+r)-H_N(y_N)\geqslant cr. \end{align*} Whenever $s_N<T$, both translates restricted to $(0,\infty)$ have infimum zero. Since $\theta+c<1$, Macbeath's theorem and the preceding inclusion give \[ G_N(t)-G_N(s_N)\geqslant(\theta+c)(t-s_N), \quad s_N<t\leqslant T. \] Letting $N\to\infty$, we obtain $G(t)-(\theta+c)t\geqslant G(x)-(\theta+c)x$ for every $x<t\leqslant T$. Thus the minimum defining $G_*(\theta+c)$ is attained at some $y\leqslant x$.

Both $F_*$ and $G_*$ are $T$-Lipschitz. Since $F_*(\theta+t)-F_*(\theta)\leqslant-tx$ for either sign of $t$ and similarly for $G_*$, we have \[ G_*'(\theta+c)=-y\geqslant-x=F_*'(\theta) \text{ for almost every }\theta\in(0,1-c). \] As $G(t)\geqslant H(t)\geqslant\kappa t$, we have $G_*(c)=F_*(0)=0$. Integrating over $(0,1-c)$ gives $G_*(1)\geqslant F_*(1-c)$. Letting $c\to\kappa^-$ proves \eqref{add:result}.
\end{proof}

Assume $h<b$. Take $f(t)=A'(h+t)$, $g(t)=m(h+t)$ and $\ell(t)=L'(t)$ on $(0,b-h)$ in Lemma~\ref{lem:addition}. We have $0\leqslant L'\leqslant1$ almost everywhere and $0<\alpha-\beta\leqslant1$ by Section~\ref{sec:localization}. The choice of $h$ and \eqref{eq:time} give \[ \int_0^v f=A(h+v)>0,\quad \int_0^v\ell=L(v)\geqslant(\alpha-\beta)v \quad(0<v\leqslant b-h). \] With $\kappa=\alpha-\beta$, the last hypothesis is \eqref{angular:interior}. Translating the minimizer in \eqref{add:result} by $h$ gives $a\in[h,b]$ with \begin{equation}\label{conclusion:split} \int_h^b (m-A')\geqslant(\alpha-\beta)(a-h)+\int_a^b (1-A')_+ . \end{equation} This also holds for $h=b$ with $a=b$.

\subsection{Time branching at the boundary}\label{sec:boundary}

We still need to gain $(\alpha-\beta)(b-a)$ on $[a,b]$. In \eqref{diagonal:ineq} we use \eqref{conclusion:split} and discard $\int_h^a B\geqslant0$. By absolute continuity of $A,D$ we can group $B+D'$ under the integral to obtain \begin{equation}\label{close:split} \begin{aligned} \Phi(h,0)&\geqslant(\alpha-\beta)(a-h)+A(b)+D(b) +\int_a^b\big((1-A')_++B\big)\\ &=(\alpha-\beta)(a-h)+A(a)+D(a) +\int_a^b\big(B+D'+\max\{1,A'\}\big). \end{aligned} \end{equation} Here $A'+(1-A')_+=\max\{1,A'\}$. By the limit of \eqref{degree:identity}, $A(a)+D(a)\geqslant2a+2Q(a)-2Q(0)$. Although $Q$ may have jumps, monotonicity of $x-Q(x)$ gives \[ \int_a^b (1-Q')\leqslant (b-Q(b))-(a-Q(a)). \] Consequently, \begin{equation}\label{close:monotone} \int_a^b Q'\geqslant Q(b)-Q(a)\geqslant(\alpha-\beta)(b-a), \end{equation} where the second inequality follows from \eqref{ov:energy}. Using $2b=1$ in \eqref{close:split} now gives \begin{equation}\label{close:remainder} \begin{aligned} &\Phi(h,0)+2Q(0)-1-2Q(b)\geqslant(\alpha-\beta)(a-h) +\int_a^b\big(B+D'+\max\{1,A'\}-2-2Q'\big). \end{aligned} \end{equation} In view of \eqref{close:monotone} it suffices to bound the integrand below by $Q'$, as in \eqref{ov:target}.

\begin{proposition}\label{prop:angular}
For almost every $x\in(0,b)$, we have \begin{equation}\label{angular:angular} B+D'+\max\{1,A'\}\geqslant2+3Q'. \end{equation}
\end{proposition}

\begin{proof}
By \eqref{ov:balance} and $B\geqslant0$, \[ B+D'+\max\{1,A'\}\geqslant \max\{2+2Q'+(1-A')_+,1+D'\}\quad\text{a.e.} \] It suffices to consider points where \begin{equation}\label{boundary:case} Q'>(1-A')_+\quad\text{and}\quad D'<1+3Q'. \end{equation} The first inequality implies $A'>0$ since $Q'\leqslant1$. To apply \eqref{ov:p:strip} we need $x$ to be a right accumulation point of $\mathcal B$. By the covering property and Hausdorff convergence of $\mathcal B_\sigma$, each compact interval in $(0,b)\setminus\mathcal B$ eventually meets only narrow steps. There \eqref{degree:narrow} gives \[ D_\sigma(v)-D_\sigma(u)\geqslant v-u+3\big(Q_\sigma(v)-Q_\sigma(u)\big), \quad u<v. \] Passing to the limit gives $D'\geqslant1+3Q'$ almost everywhere off $\mathcal B$. Since $\mathcal B$ has at most countably many right-isolated points, almost every $x$ satisfying \eqref{boundary:case} is a right accumulation point of $\mathcal B$.

Fix such an $x$ where $A,D,Q$ are differentiable and $x$ is a Lebesgue point of $Q'$. With $s=1-2(x+d)$, one direction step takes $T_x^s$ to the wave packet at level $x+d$, while two time steps take it to the wave packet at level $x$ (Figure~\ref{ov:figboundary}). Subtracting \eqref{angular:timegain} from \eqref{angular:pair} eliminates $G_d$, \begin{align*} B_d(x,s)-C_d(x,s) &=\Phi(x,s+d)-\Phi(x+d,s)\\ &=\Phi(x,s+d)-\Phi(x,s+2d)+D(x)-D(x+d), \end{align*} where the second line uses \eqref{path:boundary} at both endpoints. Thus the two time steps contribute separately, \begin{equation}\label{boundary:identity} B_d(x,s)+D(x+d)-D(x) = C_d(x,s)+\Phi(x,s+d)-\Phi(x,s+2d). \end{equation}

The first term counts time intervals on one tube. To include nearby depths, let $x<y<b$ and $0<t\leqslant y-x$. The tubes $T_y^{1-2y}$ and $T_{x+t}^{1-2y}$ have the same length $R^{2y}$, and the latter has width $R^{2y-x-t}\geqslant R^y$. At dyadic levels $V_y$ determines $T_{x+t}^{1-2y}$ up to negligible losses. Thus for $(T,V)\in(T_{x+t}^{1-2y},V_y)(E)$, \eqref{angular:timecount} and the comparison after \eqref{eq:counting} give \[ C_t(x,1-2y) =\lim_*\log_R\#I_{1-2y+t}(E_T) \geqslant\lim_*\log_R\#I_{1-2y+t}(E_V). \] Applying \eqref{eq:time-general} to $(y-t/2,y)$ and passing to real scales by continuity, we obtain \begin{equation}\label{boundary:times} C_t(x,1-2y)\geqslant 2\big(Q(y)-Q(y-t/2)\big). \end{equation} Evaluating \eqref{boundary:times} at $(y,t)=(x+d,d)$ yields \[ C_d(x,s)\geqslant2\big(Q(x+d)-Q(x+d/2)\big)=dQ'(x)+o(d). \] Keeping $y$ fixed and letting $t\to0^+$ through dyadic values gives \begin{equation}\label{boundary:lambda} \lambda(x,1-2y)\geqslant Q'(y)\quad\text{for a.e. }y\in(x,b). \end{equation}

To reach $B(x)+D'(x)\geqslant1+3Q'(x)$ we need $1+2Q'(x)$ from the second step, which counts \emph{all} occupied cubes. The trace $\Phi(x,1-2x)=D(x)$ does not determine the one-sided derivative in $s$. We therefore average the interior slopes as in \eqref{ov:avg}. By absolute continuity, \begin{align*} \frac{\Phi(x,s+d)-\Phi(x,s+2d)}d &=\frac1d\int_{1-2x-d}^{1-2x}e(x,s')\,ds'=\frac2d\int_x^{x+d/2}e(x,1-2y)\,dy . \end{align*} Let $p=A'(x)$ and $\mathcal Y=\{y\in(x,b):Q'(y)>(1-p)_+\}$. Since $Q'(x)>(1-p)_+$ and $x$ is a Lebesgue point of $Q'$, \[ \big(Q'(x)-(1-p)_+\big)\,|(x,x+d/2)\setminus\mathcal Y| \leqslant\int_x^{x+d/2}|Q'(y)-Q'(x)|\,dy=o(d). \] At almost every $y\in\mathcal Y$, \eqref{boundary:lambda} gives $\lambda(x,1-2y)\geqslant Q'(y)>(1-p)_+$. Since $x$ is a right accumulation point of $\mathcal B$, Lemma~\ref{lem:cubeprojection} gives \eqref{ov:p:strip}. By \eqref{proj:gain}, $e(x,1-2y)\geqslant1+2Q'(y)$. Using $e\geqslant0$ almost everywhere and the Lebesgue point property once more gives \[ \frac2d\int_x^{x+d/2}e(x,1-2y)\,dy \geqslant\frac2d\int_{\mathcal Y\cap(x,x+d/2)}(1+2Q'(y))\,dy =1+2Q'(x)+o(1). \] Dividing \eqref{boundary:identity} by $d$ and using differentiability of $D$ at $x$, we conclude that \begin{align*} B(x)+D'(x) &=\liminf_{n\to\infty}\frac{B_d(x,1-2(x+d))+D(x+d)-D(x)}d\geqslant 1+3Q'(x), \end{align*} which proves \eqref{angular:angular}.
\end{proof}

\subsection{Completion of the proof}

\begin{proof}[Proof of Theorem~\ref{thm:result}]
Let $1<\alpha\leqslant2$. By \eqref{close:remainder}, Proposition~\ref{prop:angular} and \eqref{close:monotone}, \begin{align*} \Phi(h,0)+2Q(0)-1-2Q(b) &\geqslant(\alpha-\beta)(a-h)+\int_a^b Q'\geqslant(\alpha-\beta)(b-h). \end{align*} This proves \eqref{eq:target} even when $h=b$. Using \eqref{eq:line-bound} at $x=h$ and $2Q(b)=\alpha-\beta$, we obtain \begin{align*} (\alpha-\beta)b &\leqslant \alpha-(\alpha-1)h-1-(\alpha-\beta)(1-h)=(\beta-1)(1-h)\leqslant\beta-1 . \end{align*} Hence $\beta\geqslant(\alpha+2)/3$. The reverse bound is Du's \cite[Theorem~1.2(c), Remark~1.5 and Corollary~1.4]{Du}. Section~\ref{sec:decay} treats $\alpha=1$.

For $\chi\not\equiv0$, the argument in Section~\ref{sec:localization} shows that the estimate with cutoff $\chi$ holds for precisely the same exponents as \eqref{eq:beta}, both for positive and for complex measures. Taking $\beta'=\beta-\eps$ gives \eqref{eq:result}, and the optimality of $\beta$ even for positive measures follows from Definition~\ref{def:decay}.
\end{proof}

\section{Proof of the projection estimates}\label{sec:projections}

Both estimates in Proposition~\ref{prop:projection} rest on the identity \[ w\cdot\Proj_\omega z=w\cdot z=w\cdot\Proj_\theta z, \quad w\in\omega^\perp\cap v_\theta^\perp,\quad \omega\ne0. \] A random plane $\omega^\perp$ suffices for \eqref{proj:basic}. The projections on the common line occupy only $O(\delta^{-1})$ intervals at scale $\delta$. To prove \eqref{proj:local}, we take $\omega=v_{\theta'}$. Each $z\in Z_\theta\cap Z_{\theta'}$ determines two squares with overlapping projections on this line. Given $\lessapprox r^{-q}$ squares of side $r$ in each plane, we can cover the common coordinates of half the retained points by $\lessapprox r^{e-2q}$ intervals of length $r$ for suitable $\theta,\theta'$. A planar projection theorem then bounds $2q-e$ from below.

\subsection{A planar estimate}\label{sec:rw}

We adapt the Furstenberg set estimate of Ren and Wang~\cite{RW} to projections of sets that vary with the angle.

Fix $0<s\leqslant1$ and $0<t\leqslant2$. Let $\nu$ be a finitely supported probability measure in a fixed planar disk with $\nu(B(x,u))\lessapprox u^t$ for $r\leqslant u\leqslant1$. At each $a\in\supp\nu$ let $D_a\subset[-1,1)$ be a finite nonempty set of slopes at mutual distance $\gtrsim r$. Let $M=\min_{a\in\supp\nu}\#D_a$. If $\#(D_a\cap I)\lessapprox |I|^s M$ for every interval $I$ of length at least $r$, then \begin{equation}\label{proj:lines} \big|\{(m,a_2-ma_1):a\in\supp\nu,\ m\in D_a\}\big|_r \gtrapprox M r^{-\min\{t,1,(t+s)/2\}} . \end{equation}

By translation and dilation we may assume $\supp\nu\subset[0,1)^2$. The induced change in line parameters is bi-Lipschitz. Choose a dyadic $\rho\sim r$ smaller than the slope separation. Among $\rho$-squares, $\sum_{Q:\,\nu(Q)<r^3}\nu(Q)\lesssim\rho^{-2}r^3\sim r$, so dyadic pigeonholing gives $\rho$-squares $Q\in\mathcal P$ of comparable mass with $\nu(\bigcup\mathcal P)\gtrsim(\log(2/r))^{-1}$. Thus for $\rho\leqslant u\leqslant1$, \[ \frac{\#\{Q\in\mathcal P:Q\cap B(x,u)\ne\varnothing\}}{\#\mathcal P} \lesssim\frac{\nu(B(x,u+2\rho))}{\nu(\bigcup\mathcal P)}\lessapprox u^t . \] In each $Q\in\mathcal P$ choose $a\in Q\cap\supp\nu$ and retain $M$ slopes from $D_a$. The corresponding $\rho$-squares $\mathcal T(Q)$ in slope--intercept space represent $M$ distinct dyadic tubes meeting $Q$. If $B=B((m_0,b_0),u)$ and $u\geqslant\rho$, then \[ \#\{T\in\mathcal T(Q):T\cap B\ne\varnothing\} \leqslant\#\{m\in D_a:|m-m_0|\leqslant3u\} \lessapprox u^s M. \] Given $\eps>0$, both Frostman constants are bounded by $\rho^{-\eta(\eps,s,t)}$ for small $r$. Thus \cite[Definitions~2.3, 3.1 and Theorem~4.1]{RW} yields \[ \#\bigcup_{Q\in\mathcal P}\mathcal T(Q) \gtrsim_\eps M\rho^{-\min\{t,1,(t+s)/2\}+\eps}. \] Each $r$-ball meets $O(1)$ parameter squares, proving \eqref{proj:lines}.

Take angles modulo $\pi$ and let $\pi_\varphi(a)=a\cdot(\cos\varphi,\sin\varphi)$. Let $(\varphi_i)_{i\in J}$ be a nonempty finite family of angles, with repetitions allowed, satisfying \[ \#\{i\in J:\varphi_i\in I\}\lessapprox |I|^s\#J, \quad|I|\geqslant r. \]

\begin{lemma}\label{proj:rw}
With $\nu$ as above, suppose $A_i\subset\supp\nu$ and $\nu(A_i)\approx1$ uniformly in $i$. Then \[ \max_{i\in J}|\pi_{\varphi_i}(A_i)|_r \gtrapprox r^{-\min\{t,1,(t+s)/2\}} . \]
\end{lemma}

\begin{proof}
Rotate so that $-\cot\varphi_i\in[-1,1)$ for at least half the indices. Partition this arc into intervals of length $\sim r$. Those containing $<cr\#J$ indices account for $O(c\#J)$ in all. With $c>0$ small, dyadic pigeonholing followed by thinning gives $r$-separated intervals of multiplicity $\sim m$, $cr\#J\leqslant m\leqslant\#J$. Retain one index per interval to obtain $J'\subset J$ with $m\#J'\gtrsim\#J/\log(2/r)$. When $|I|\geqslant r$, \[ m\#\{i\in J':\varphi_i\in I\} \lesssim\#\{i\in J:\varphi_i\in CI\} \lessapprox |I|^s m\#J'. \]

Let $J_a=\{i\in J':a\in A_i\}$ and $F=\{a:\#J_a\geqslant\tfrac12\sum_{i\in J'}\nu(A_i)\}$. Then \[ \#J'\,\nu(F)\geqslant\int_F\#J_a\,d\nu(a) \geqslant\frac12\int\#J_a\,d\nu(a) =\frac12\sum_{i\in J'}\nu(A_i)\approx\#J' . \] At $a\in F$ take $D_a=\{-\cot\varphi_i:i\in J_a\}$. Since $\#J_a\approx\#J'$ and $-\cot$ is bi-Lipschitz on the arc, $D_a$ is $(r,s)$-Frostman with $\#D_a\approx\#J'$ and mutual separation $\gtrsim r$. The intercept is $a_2+a_1\cot\varphi_i=\pi_{\varphi_i}(a)/\sin\varphi_i$. Applying \eqref{proj:lines} to $\nu|_F/\nu(F)$ gives \[ \#J'\,r^{-\min\{t,1,(t+s)/2\}} \lessapprox \sum_{i\in J'}|\pi_{\varphi_i}(A_i)|_r \leqslant\#J'\max_{i\in J}|\pi_{\varphi_i}(A_i)|_r .\qedhere \]
\end{proof}

\subsection{Projection onto a random plane}\label{sec:random}

Choose $(z,\theta)$ uniformly in $\mathcal I=\{(z,\theta):z\in Z,\ \theta\in\Theta(z)\}$. By \eqref{ov:p:uniform}, $\#\mathcal I=\sum_{z\in Z}\#\Theta(z)\approx\#Z\,\#\Theta$. In fixed orthonormal coordinates on $v_\theta^\perp$ let \[ m_u(z,\theta)=\frac{\#\{z'\in Z:[\Proj_\theta z']_u=[\Proj_\theta z]_u\}}{\#Z}, \quad \delta\leqslant u\leqslant1 . \] At fixed $\theta$, each $\delta$-square contributes at most $\#Z$ to $\sum_{z\in Z_\theta}m_\delta(z,\theta)^{-1}$, since $m_\delta$ is the fraction of $Z$ projecting into that square. Thus \begin{equation}\label{proj:light} \mathbb E(m_\delta^{-1}) \lesssim\frac{\#Z}{\#\mathcal I} \sum_{\theta\in\Theta}|\Proj_\theta Z_\theta|_\delta \lessapprox\max_{\theta\in\Theta}|\Proj_\theta Z_\theta|_\delta . \end{equation}

\begin{proof}[Proof of \eqref{proj:basic}]
By Cauchy--Schwarz, $1\leqslant\mathbb E(m_\delta^{-1})\,\mathbb E m_\delta$. We estimate $\mathbb E m_\delta$ by counting pairs. If $|z-z'|\sim d\geqslant\delta$, the condition $|\Proj_\theta(z-z')|\lesssim\delta$ confines $\xi_\theta$ to a disk of radius $O(\delta/d)$. Counting $\theta\in\Theta(z)$ by \eqref{ov:p:directions} and then $z'$ by \eqref{ov:p:points}, we get \begin{align*} \mathbb E m_\delta &=\frac{1}{\#\mathcal I\,\#Z} \sum_{z,z'\in Z}\#\{\theta\in\Theta(z):[\Proj_\theta z]_\delta=[\Proj_\theta z']_\delta\}\\ &\lessapprox \delta^e+\sum_{\delta\leqslant d\lesssim1}d^e(\delta/d)^p \lessapprox\delta^{\min\{e,p\}} . \end{align*} Here and below the sums over distances are dyadic. Together with \eqref{proj:light} this proves \eqref{proj:basic} when $p\geqslant1$.

Within $B^3(0,C)$ the preimage of a $\delta$-square is covered by $O(\delta^{-1})$ balls of radius $\delta$. Hence $m_\delta\lessapprox\delta^{e-1}$ by \eqref{ov:p:points}. In view of \eqref{proj:light}, this forces $\lambda\leqslant1$ in \eqref{ov:config} and proves \eqref{proj:basic} when $p<1$ and $e\geqslant2$.

In the remaining case $p<1$ and $e<2$, choose $\omega$ uniformly on $S^2$. In $\omega^\perp$ let $\varphi_\theta$ be the angle of the line perpendicular to $\Proj_\omega v_\theta$, defined almost surely. Let $\nu_\omega$ be the distribution of $\Proj_\omega z$ for uniform $z\in Z$ and $\eta_\omega$ that of $\varphi_\theta$ for uniform $(z,\theta)\in\mathcal I$. When $|z-z'|\sim d>u$, $|\Proj_\omega(z-z')|\leqslant u$ restricts $\omega$ to two caps of radius $O(u/d)$. Hence \begin{align*} \mathbb E_\omega\nu_\omega(B(\Proj_\omega z,u)) &=\frac1{\#Z}\sum_{z'\in Z}\Pr_\omega(|\Proj_\omega(z-z')|\leqslant u)\\ &\lessapprox u^e+\sum_{u<d\lesssim1}d^e(u/d)^2\lesssim u^e . \end{align*} If $|\xi_\theta-\xi_{\theta'}|\sim d>u$, the condition $|\varphi_\theta-\varphi_{\theta'}|\leqslant u$ confines $\omega$ to a band of width $O(u/d)$ since $|v_\theta\times v_{\theta'}|\gtrsim d$ and \[ |\sin(\varphi_\theta-\varphi_{\theta'})|= \frac{|\omega\cdot(v_\theta\times v_{\theta'})|} {|\Proj_\omega v_\theta|\,|\Proj_\omega v_{\theta'}|} . \] Averaging \eqref{ov:p:directions} over $z'$ gives, for $d\geqslant\delta$, \[ \Pr(\xi_{\theta'}\in B(\xi_\theta,d)) =\frac{1}{\#\mathcal I}\sum_{z'\in Z} \#\{\theta'\in\Theta(z'):|\xi_\theta-\xi_{\theta'}|\leqslant d\} \lessapprox d^p . \] Consequently, for $\delta\leqslant u\leqslant1$, \[ \mathbb E_\omega\eta_\omega(B(\varphi_\theta,u)) \lessapprox u^p+\sum_{u<d\lesssim1}d^p(u/d)\lesssim u^p . \]

Summing both estimates over dyadic scales gives \[ \mathbb E_{\omega,(z,\theta)} \sum_{\substack{\delta\leqslant u\leqslant 2\\u\ {\rm dyadic}}} \left(\frac{\nu_\omega(B(\Proj_\omega z,u))}{u^e} +\frac{\eta_\omega(B(\varphi_\theta,u))}{u^p}\right) \lessapprox\log(2/\delta). \] Fix $\omega$ for which this bound holds on average over $\mathcal I$. By Markov's inequality, at least half the incidences satisfy \[ \sup_{\delta\leqslant u\leqslant1} \left(\frac{\nu_\omega(B(\Proj_\omega z,u))}{u^e} +\frac{\eta_\omega(B(\varphi_\theta,u))}{u^p}\right) \lessapprox1, \] where we round $u$ up to a dyadic scale. Let $Z'_\theta\subset Z_\theta$ consist of the corresponding points and let $\Theta'=\{\theta:\#Z'_\theta\geqslant\#\mathcal I/(4\#\Theta)\}$. Thus $\#Z'_\theta\approx\#Z$ on $\Theta'$ and \[ \#Z\,\#\Theta'\geqslant\sum_{\theta\in\Theta'}\#Z'_\theta \geqslant\frac14\#\mathcal I\gtrapprox\#Z\,\#\Theta. \] The angular bound at any $\varphi_\theta\in I$ with $\theta\in\Theta'$ gives \[ \frac{\#\{\theta\in\Theta':\varphi_\theta\in I\}}{\#\Theta'} \lessapprox\frac{\sum_{\theta\in\Theta':\,\varphi_\theta\in I}\#Z'_\theta}{\#\mathcal I} \leqslant\eta_\omega(I)\lessapprox |I|^p,\quad |I|\geqslant\delta . \] Let $\nu$ be the image of normalized counting measure on $\bigcup_{\theta\in\Theta'}Z'_\theta$ under $\Proj_\omega$. Then $\nu(\Proj_\omega Z'_\theta)\geqslant\#Z'_\theta/\#Z\approx1$ for $\theta\in\Theta'$. If $B(x,u)$ contains $\Proj_\omega z$ with $z\in Z'_\theta$ for such a $\theta$, then \[ \nu(B(x,u))\leqslant \frac{\#Z}{\#Z'_\theta}\,\nu_\omega(B(\Proj_\omega z,2u)) \lessapprox u^e,\quad u\geqslant\delta . \] Let $w_\theta$ be the unit vector at angle $\varphi_\theta$ in $\omega^\perp$. Since $w_\theta\perp v_\theta$, we have $\pi_{\varphi_\theta}(\Proj_\omega z)=w_\theta\cdot\Proj_\theta z$. Lemma~\ref{proj:rw} with $(r,s,t)=(\delta,p,e)$ now gives \[ \delta^{-\min\{e,1,(e+p)/2\}} \lessapprox\max_{\theta\in\Theta'}|\pi_{\varphi_\theta}(\Proj_\omega Z'_\theta)|_\delta \lesssim\max_{\theta\in\Theta}|\Proj_\theta Z_\theta|_\delta .\qedhere \]
\end{proof}

\subsection{Choosing a scale}\label{sec:intermediate}

The bound $\max_{\theta\in\Theta}|\Proj_\theta Z_\theta|_\delta \leqslant\delta^{-a}$ gives no Frostman estimate for the projected mass. We seek $r\geqslant\delta$ and $q\leqslant a$ such that many incidences satisfy $m_r\approx r^q$ and $m_u\lessapprox u^q$ throughout $[r,1]$. We will also apply this argument to secant angles.

On a finite probability space depending on $\delta$, let $0\leqslant m_u\leqslant1$ be nondecreasing in $u\in[\delta,1]$. Let \begin{equation}\label{proj:critical} q=\inf\big\{a>0:\ \limsup_{\delta\to0^+} \Pr(m_{\delta^t}\geqslant\delta^{ta})>0 \text{ for some }t\in(0,1]\big\}, \end{equation} with $\inf\varnothing=\infty$. Given any finite $s\in[0,q]$, outside a set of probability $o(1)$ we have \begin{equation}\label{proj:mass-upper} \sup_{\delta\leqslant u\leqslant1}u^{-s}m_u\lessapprox1 . \end{equation} Fix $n$. Since $s-1/n<q$ and $m_u\leqslant1$, \[ \Pr\Big(\max_{0\leqslant j\leqslant n} \delta^{-(j/n)(s-1/n)}m_{\delta^{j/n}}>1\Big) \leqslant\sum_{j=1}^n\Pr(m_{\delta^{j/n}}>\delta^{(j/n)(s-1/n)})=o(1). \] Off this event, $\delta^{(j+1)/n}\leqslant u\leqslant\delta^{j/n}$ implies \[ m_u\leqslant\delta^{(j/n)(s-1/n)} \leqslant\delta^{-(s+1)/n}u^s . \] Let $n\to\infty$ sufficiently slowly.

Suppose $q<\infty$. Given $C_\delta\lessapprox1$ and $\tau_\delta=o(1)$, we can choose a subsequence with $\delta\leqslant r<\eta\to0^+$ such that $\gamma=\Pr(m_r\geqslant r^{q+\eta})$ satisfies \begin{equation}\label{proj:scale} C_\delta+\gamma^{-1}\leqslant r^{-\eta},\quad \tau_\delta\leqslant\eta\gamma . \end{equation} Fix $\eta>0$. By \eqref{proj:critical}, $\gamma\gtrsim_\eta1$ along a subsequence with $r=\delta^t$ for some \emph{fixed} $t\in(0,1]$. Thus $C_\delta\lesssim_{\eta,t}\delta^{-t\eta/2}=o(r^{-\eta})$. Choose $\delta$ small enough for \eqref{proj:scale} and repeat as $\eta\to0^+$.

In both applications $C_\delta$ bounds $\Delta^{-1}$ and all losses at scale $\delta^{-1}$, including that in \eqref{proj:mass-upper}, and $\tau_\delta$ bounds the exceptional probabilities and maximal strip proportion.

\subsection{Directions of secants}\label{sec:secants}

As $\theta_2$ varies, the common line in $v_{\theta_1}^\perp$ turns with the secant through $\xi_{\theta_1}$ and $\xi_{\theta_2}$. Its normal in this plane is \[ \Proj_{\theta_1}v_{\theta_2} =-2\Proj_{\theta_1}(\xi_{\theta_2}-\xi_{\theta_1},0). \] We use a discrete version of the thin tube argument of Orponen, Shmerkin and Wang~\cite{OSW} and Ren~\cite{Ren}. When the angular mass exponent in \eqref{proj:critical} vanishes, the strip hypothesis supplies the required transverse directions.

Fix $0<p\leqslant1$ and let $\mu$ be the uniform probability measure on a $(\delta,p)$-Frostman set $\Xi\subset B^2(0,C)$. Suppose that for some $\Delta\in(0,1]$ with $\Delta^{-1}\lessapprox1$, \[ \sup_{S:\,\mathrm{width}(S)=\Delta}\mu(S)=o(1) \quad\text{as }\delta\to0^+. \] We take $\arg$ modulo $\pi$, with values in $[0,\pi)$.

\begin{lemma}\label{proj:secants}
For all sufficiently small $\delta$ there is a relation $\mathcal R\subset\{(x,y)\in\Xi^2:|x-y|>\Delta\}$ with $(\mu\times\mu)(\mathcal R)\geqslant1/2$ such that \[ \sup_{x\in\Xi}\mu\{y:(x,y)\in\mathcal R,\ \arg(y-x)\in I\} \lessapprox |I|^p,\quad |I|\geqslant\delta . \]
\end{lemma}

\begin{proof}
On $(\Xi^2,\mu\times\mu)$ consider, for $x\ne y$, \[ m_u(x,y)=\mu\{z\ne x: [\arg(z-x)/\pi]_u=[\arg(y-x)/\pi]_u\}, \] with $m_u(x,x)=0$. Let $q$ be given by \eqref{proj:critical} for these angular masses. Apply \eqref{proj:mass-upper} with $s=\min\{p,q\}$ in both orders and remove the diagonal. The remaining symmetric relation $G$ has measure $1-o(1)$ since $\sum_x\mu(\{x\})^2\lessapprox\delta^p$. Write $G_x(I)=\{y:(x,y)\in G,\ \arg(y-x)\in I\}$. Covering $I$ by $O(1)$ intervals $\pi J$ with $J$ dyadic and $|J|\sim|I|$, rounded up, gives \begin{equation}\label{proj:angular-mass} \mu(G_x(I))\lessapprox |I|^{\min\{p,q\}},\quad |I|\geqslant\delta. 
\end{equation} 
If $q\geqslant p$, take $\mathcal R=G\cap\{|x-y|>\Delta\}$. Since
\[
 (\mu\times\mu)(G\setminus\mathcal R)
 \leqslant\sup_{x\in\Xi}\mu\{y:|x-y|\leqslant\Delta\}
 \leqslant\sup_{S:\,\mathrm{width}(S)=\Delta}\mu(S)=o(1),
\]
the claim follows from \eqref{proj:angular-mass}.

Suppose $q<p$. Choose $r,\eta,\gamma$ as in \eqref{proj:scale}, so that \[ (\mu\times\mu)(G^c)+\sup_{S:\,\mathrm{width}(S)=\Delta}\mu(S) =o(\gamma),\quad \Delta^{-1}+\gamma^{-1}\lessapprox1 . \] At $x$ retain in $\mathcal I_x$ the intervals $I=\pi J$ of the partition defining $m_r$ for which \[ r^{q+\eta}\leqslant\mu\{y\ne x:\arg(y-x)\in I\}\leqslant2\mu(G_x(I)). \] Then $\mu(G_x(I))\approx r^q$ by \eqref{proj:angular-mass}. Where the second inequality fails, the mass in $G$ is at most that in $G^c$. Thus \begin{equation}\label{proj:angular-sum} \int\sum_{I\in\mathcal I_x}\mu(G_x(I))\,d\mu(x) \geqslant\gamma-2(\mu\times\mu)(G^c)\gtrsim\gamma . \end{equation}

Each $G_x(I)$ lies in a strip of width $O(r)$ through $x$. We count strips by pairs at distance at least $v=r^{(p-q)/4}$. Symmetry of $G$ lets us discard closer pairs. If $y,z\in G_x(I)$ and $|y-z|\sim u\geqslant r$, then \[ |\sin\angle(x-y,z-y)|=\frac{\dist(z,x+\R(y-x))}{|z-y|} \lesssim r/u . \] Since $(y,x)\in G$, applying \eqref{proj:angular-mass} at $y$ gives \[ \mu\{x:y,z\in G_x(I)\text{ for some }I\in\mathcal I_x\} \lessapprox (r/u)^q . \] At most one $I$ contributes for given $x,y$. Integrating first in $x$ and using $\mu(B(y,2u))\lessapprox u^p$, we get \begin{align*} \int\sum_{I\in\mathcal I_x} (\mu\times\mu)\{(y,z)\in G_x(I)^2:|y-z|<v\}\,d\mu(x)\lessapprox r^p+\sum_{r\leqslant u\leqslant v}u^p(r/u)^q \lesssim r^q v^{p-q}. \end{align*} Discard $I$ if the close pairs account for more than half of $\mu(G_x(I))^2$. Let $\mathcal D_x$ be the discarded intervals. Since $\mu(G_x(I))\gtrapprox r^q$, their contribution to \eqref{proj:angular-sum} satisfies \begin{align*} \int\sum_{I\in\mathcal D_x}\mu(G_x(I))\,d\mu(x) \lessapprox r^{-q}\int\sum_{I\in\mathcal D_x}\mu(G_x(I))^2\,d\mu(x)\lessapprox v^{p-q}=r^{(p-q)^2/4}=o(\gamma). \end{align*} In every remaining $G_x(I)$ we therefore have \[ (\mu\times\mu)\{(y,z)\in G_x(I)^2:|y-z|\geqslant v\} \geqslant\frac12\mu(G_x(I))^2\gtrapprox r^{2q}. \]

Rotate the coordinate axes and let $D_x$ consist of the slopes $m_I$ of the midpoint directions that fall in $[-1,1)$. Each direction survives half the rotations, so we can arrange that \[ \int b\,d\mu\gtrsim\gamma,\quad b(x)=\sum_{m_I\in D_x}\mu(G_x(I)). \] Let $\mathcal L=\{(m,x_2-mx_1):m\in D_x,\ x\in\Xi\}$. Choose a maximal $r$-separated subset $\mathcal L'$ and take strips $T_\ell$ of width $Cr$ about the lines $\ell\in\mathcal L'$. For $C$ large, each $\{x\}\cup G_x(I)$ retained above is contained in a $T_\ell$, and each $T_\ell$ contains a set of pairs of measure $\gtrapprox r^{2q}$ with $|y-z|\geqslant v$.

If $y,z\in T_\ell$ with $|y-z|\geqslant v$ and $\ell=(m,b_0)$, then $|y_1-z_1|\gtrsim v$ since $|m|\leqslant1$ and $r=o(v)$. Thus \[ \left|m-\frac{y_2-z_2}{y_1-z_1}\right| \lesssim\frac r{|y_1-z_1|}\lesssim\frac rv . \] In each slope interval of length $r$, $b_0=y_2-my_1+O(r)$ varies by $O(r)$. Separation gives \begin{equation}\label{proj:line-upper} r^{2q}\#\mathcal L' \lessapprox \iint_{|y-z|\geqslant v} \sum_{\ell\in\mathcal L'}\mathbf1_{T_\ell}(y)\mathbf1_{T_\ell}(z) \,d\mu(y)\,d\mu(z)\lesssim v^{-1}. \end{equation}

For the lower bound suppose first that $q>0$. Let $F=\{x:b(x)\geqslant\tfrac12\int b\,d\mu\}$. Since $b\leqslant1$, $\mu(F)\geqslant\tfrac12\int b\,d\mu\gtrsim\gamma$. At $x\in F$ the slopes are $\gtrsim r$ apart and \[ 1\geqslant b(x)=\sum_{m_I\in D_x}\mu(G_x(I)) \approx r^q\#D_x\gtrapprox\gamma\approx1 . \] A slope interval $J$ of length $\geqslant r$ corresponds to an arc of length $O(|J|)$, so \eqref{proj:angular-mass} gives \[ r^q\#(D_x\cap J)\lessapprox\sum_{m_I\in D_x\cap J}\mu(G_x(I)) \lessapprox |J|^q . \] Apply \eqref{proj:lines} to $\mu|_F/\mu(F)$ with $(s,t)=(q,p)$. Since $0<q<p\leqslant1$, \[ \#\mathcal L'\sim|\mathcal L|_r\gtrapprox r^{-q-(p+q)/2} =r^{-2q}v^{-2}. \]

When $q=0$ we use transverse pairs of strips. Let \[ U=\bigcup_{\substack{\ell,\ell'\in\mathcal L'\\ \angle(\ell,\ell')\geqslant\Delta}} (T_\ell\cap T_{\ell'}). \] At $x\in\Xi\setminus U$ the strips through $x$ make pairwise angles $<\Delta$. As $r=o(\Delta)$ and $\Xi\subset B^2(0,C)$, $b(x)\lesssim\sup_{S:\,\mathrm{width}(S)=\Delta}\mu(S)=o(\gamma)$. On $U$, $\mathrm{diam}(T_\ell\cap T_{\ell'})\lesssim r/\Delta$ for the pairs in the union. Thus \[ \gamma\lesssim\int_U b\,d\mu\leqslant\mu(U) \lessapprox(\#\mathcal L')^2(r/\Delta)^p . \] Again $\#\mathcal L'\gtrapprox r^{-p/2}=v^{-2}$. In either case \eqref{proj:line-upper} implies $v^{-2}\lessapprox v^{-1}$, contradicting $v=r^{(p-q)/4}$.
\end{proof}

\subsection{Counting pairs of squares}\label{sec:two-planes}

\begin{proof}[Proof of \eqref{proj:local}]
We may decrease $p$ to $\min\{p,1\}$, since $(2e+1)/3\geqslant\min\{e,(e+1)/2\}$. Suppose on a subsequence that \[ \max_{\theta\in\Theta}|\Proj_\theta Z_\theta|_\delta \leqslant\delta^{-a},\quad a<\min\{e,(e+1)/2,(2e+p)/3\}. \] Let $q$ be the exponent \eqref{proj:critical} of the projected masses $m_u(z,\theta)$ on $\mathcal I$. By \eqref{proj:light} and Markov's inequality, $\Pr(m_\delta<\delta^{a+\eps})\lessapprox\delta^\eps$ for every $\eps>0$, so $q\leqslant a<2$. Choose $r,\eta,\gamma$ as in \eqref{proj:scale}, using \eqref{ov:p:strip} to include the maximal strip proportion in $\tau_\delta$. After removing the exceptional set of \eqref{proj:mass-upper} with $s=q$ from $\{m_r\geqslant r^{q+\eta}\}$, we retain at least $\gamma\#\mathcal I/2$ pairs with \begin{equation}\label{proj:retained} m_r(z,\theta)\approx r^q,\quad \sup_{r\leqslant u\leqslant1}u^{-q}m_u(z,\theta)\lessapprox1 . \end{equation} To preserve \eqref{ov:p:strip}, let $\Theta'(z)$ be the retained directions at $z$ and restrict to \begin{equation*} Z'=\{z:\#\Theta'(z)\geqslant(\gamma/4)\#\Theta(z)\} \end{equation*} Then \[ \#Z'\,\#\Theta\geqslant\sum_{z\in Z'}\#\Theta'(z) \geqslant\frac14\gamma\#\mathcal I\gtrapprox\#Z\,\#\Theta . \] For $z\in Z'$, restricting to $\Theta'(z)$ costs at most a factor of $4/\gamma$ in both \eqref{ov:p:directions} and \eqref{ov:strip}. Since $4C_\delta/\gamma\leqslant4r^{-2\eta}$ by \eqref{proj:scale}, $\Theta'(z)$ is $(r,p)$-Frostman uniformly in $z\in Z'$. Moreover, \[ \sup_{z\in Z'}\ \sup_{S:\,\mathrm{width}(S)=\Delta} \frac{\#\{\theta\in\Theta'(z):\xi_\theta\in S\}}{\#\Theta'(z)} \leqslant 4\tau_\delta/\gamma\leqslant4\eta\to0 . \] Since $\Delta^{-1}+\gamma^{-1}\lessapprox1$ at scale $r^{-1}$, Lemma~\ref{proj:secants} applies to the centers of $\Theta'(z)$ at scale $r$. Choose the relations $\mathcal R_z$ on $\Theta'(z)$ with uniform bounds. For this, apply the lemma at each scale to a $z$ with the largest optimal constant in the angular estimate.

Let $Z_{\theta_1,\theta_2}=\{z\in Z':(\theta_1,\theta_2)\in\mathcal R_z\}$. By \eqref{ov:p:uniform}, \[ \sum_{\theta_1,\theta_2\in\Theta}\#Z_{\theta_1,\theta_2} \geqslant\frac12\sum_{z\in Z'}(\#\Theta'(z))^2 \gtrapprox \#Z\,(\#\Theta)^2. \] Choose $\theta_1$ with $\sum_{\theta\in\Theta}\# Z_{\theta_1,\theta}\gtrapprox\# Z\,\#\Theta$. Let \[ \Theta_2=\left\{\theta_2\in\Theta: \#Z_{\theta_1,\theta_2}\geqslant\frac1{2\#\Theta} \sum_{\theta\in\Theta}\#Z_{\theta_1,\theta}\right\}. \] Then $\#Z_{\theta_1,\theta_2}\approx\#Z$ on $\Theta_2$ and 
\begin{equation*}                         \#Z\,\#\Theta_2\geqslant\frac12\sum_{\theta\in\Theta}\#Z_{\theta_1,\theta} \gtrapprox\#Z\,\#\Theta. \end{equation*}

Let $\varphi_{\theta_2}$ be the angle of $v_{\theta_1}^\perp\cap v_{\theta_2}^\perp$ in $v_{\theta_1}^\perp$. The normal to this line is parallel to $\Proj_{\theta_1}(\xi_{\theta_2}-\xi_{\theta_1},0)$. The induced map on directions is bi-Lipschitz since, for $h\in\R^2$, \[ |\Proj_{\theta_1}(h,0)|^2 =|h|^2-\frac{4(h\cdot\xi_{\theta_1})^2}{1+4|\xi_{\theta_1}|^2} \sim|h|^2. \] Thus for $|I|\geqslant r$ the angular estimate at each $z$ yields 
\begin{align*} 
\#Z\,\#\{\theta_2\in\Theta_2:\varphi_{\theta_2}\in I\} \lessapprox\sum_{\theta_2\in\Theta_2:\,\varphi_{\theta_2}\in I} \# Z_{\theta_1,\theta_2}\lessapprox\sum_{z\in Z'} |I|^p\#\Theta'(z) \lessapprox |I|^p\#Z\,\#\Theta_2. 
\end{align*}

Let $Z'_{\theta_1}=\{z\in Z':\theta_1\in\Theta'(z)\}$, which contains $Z_{\theta_1,\theta_2}$ for every $\theta_2\in\Theta_2$. Let $\nu$ be the image of normalized counting measure on $Z'_{\theta_1}$ under $\Proj_{\theta_1}$. If a dyadic $u$-square $Q$ meets $\supp\nu$, choose $z\in Z'_{\theta_1}$ with $\Proj_{\theta_1}z\in Q$. By \eqref{proj:retained}, \[ \nu(Q)\leqslant\frac{\#Z}{\#Z'_{\theta_1}}m_u(z,\theta_1) \lessapprox u^q,\quad r\leqslant u\leqslant1 . \] A disk of radius $u$ meets $O(1)$ squares at the next larger dyadic scale.

Fix $\theta_2\in\Theta_2$ and let $w$ be a unit vector of angle $\varphi_{\theta_2}$ in the first plane. In either plane consider \[ \mathcal Q_i=\{[\Proj_{\theta_i} z]_r:z\in Z_{\theta_1,\theta_2}\}, \quad i=1,2 . \] The lower bound in \eqref{proj:retained} and disjointness within each plane give \[ r^{q+\eta}\#\mathcal Q_i \leqslant\sum_{Q\in\mathcal Q_i} \frac{\#\{z\in Z:\Proj_{\theta_i}z\in Q\}}{\#Z}\leqslant1 . \] Two points $z,z'$ projecting into the same pair of squares satisfy \[ |z-z'|\lesssim \frac{\max_i\dist(z-z',\R v_{\theta_i})} {|v_{\theta_1}\times v_{\theta_2}|} \lesssim\frac{r}{|\xi_{\theta_1}-\xi_{\theta_2}|} \leqslant\frac{r}{\Delta} . \] By \eqref{ov:p:points}, for $Q_i\in\mathcal Q_i$, \[ \frac{\#\{z\in Z_{\theta_1,\theta_2}:\Proj_{\theta_i}z\in Q_i,\ i=1,2\}} {\#Z_{\theta_1,\theta_2}} \lessapprox \frac{\#Z}{\#Z_{\theta_1,\theta_2}}(r/\Delta)^e \lessapprox r^e . \]

Counting all pairs gives only $1\lessapprox r^e\#\mathcal Q_1\#\mathcal Q_2$. To exploit the common coordinate, partition $\R$ into intervals $I$ of length $r$ and let $n_i(I)=\#\{Q\in\mathcal Q_i:(w\cdot Q)\cap I\ne\varnothing\}$. Since $w\cdot z=w\cdot\Proj_{\theta_i} z$, \[ P_I:=\frac{\#\{z\in Z_{\theta_1,\theta_2}:w\cdot z\in I\}} {\#Z_{\theta_1,\theta_2}} \lessapprox r^e n_1(I)n_2(I). \] Each $w\cdot Q$ meets $O(1)$ intervals. Cauchy--Schwarz gives \[ 1\leqslant\left(\sum_I\sqrt{P_I}\right)^2 \lessapprox r^e\left(\sum_I n_1(I)\right)\left(\sum_I n_2(I)\right) \lessapprox r^{e-2q}. \] In particular $q\geqslant e/2>0$. The intervals $\mathcal J=\{I:\sqrt{P_I}\geqslant(2\sum_J\sqrt{P_J})^{-1}\}$ carry at least half the mass, since \[ \sum_{I\notin\mathcal J}P_I \leqslant\left(\sum_{I\notin\mathcal J}\sqrt{P_I}\right)\left(2\sum_J\sqrt{P_J}\right)^{-1}\leqslant\frac12 . \] Summing the defining lower bound on $\mathcal J$ gives $\#\mathcal J\leqslant2(\sum_I\sqrt{P_I})^2\lessapprox r^{e-2q}$. Let 
\begin{equation*} 
A_{\theta_2}=\{\Proj_{\theta_1} z:z\in Z_{\theta_1,\theta_2},\ w\cdot z\in\bigcup\mathcal J\}. 
\end{equation*} 
Then $|\pi_{\varphi_{\theta_2}}(A_{\theta_2})|_r\lesssim\#\mathcal J$ and \[ \nu(A_{\theta_2})\geqslant \frac{\# Z_{\theta_1,\theta_2}}{\#Z'_{\theta_1}} \sum_{I\in\mathcal J}P_I \geqslant\frac{\#Z_{\theta_1,\theta_2}}{2\#Z}\approx1 . \] Applying Lemma~\ref{proj:rw} with $(s,t)=(p,q)$ gives \[ r^{-\min\{q,1,(q+p)/2\}} \lessapprox\max_{\theta_2\in\Theta_2} |\pi_{\varphi_{\theta_2}}(A_{\theta_2})|_r \lessapprox r^{e-2q}. \] Since $2q-e\geqslant\min\{q,1,(q+p)/2\}$, we conclude that \[ a\geqslant q\geqslant\min\{e,(e+1)/2,(2e+p)/3\}, \] contrary to our choice of $a$.
\end{proof}
\begingroup
\setlength{\abovedisplayskip}{5.5pt plus 2pt minus 2pt}
\setlength{\belowdisplayskip}{5.5pt plus 2pt minus 2pt}
\section{Proofs of the remaining results}\label{sec:corollaries}

\subsection{Schr\"odinger maximal estimates and divergence sets}

\begin{proof}[Proof of Theorem~\ref{cor:max}]
The change of variables $\eta=2\pi\xi$ gives \[ e^{it\Delta}f(x)=(2\pi)^{-2} \int_{\R^2}e^{i(x\cdot\eta-t|\eta|^2)}\widehat f(\eta/(2\pi))\,d\eta . \] Conjugation interchanges $e^{it\Delta}f$ and $e^{-it\Delta}\overline f$. Thus the Frostman formulation of \cite[pp.~2--3, Theorem~1.1(iv)]{Harris} and Theorem~\ref{thm:result} give \[ s_2^{\max}(\alpha)=1-\frac12\beta(\alpha,\mathbb P^2) =\frac{4-\alpha}{6},\quad1\leqslant\alpha<2. \] Fix $1/3<s<1/2$. If $1<\alpha<4-6s$, then $s<(4-\alpha)/6$. By \cite[Theorem~1]{LP}, some $f\in H^s(\R^2)$ gives a solution unbounded as $t\to0^+$ on a set of dimension at least $\alpha$. Thus $\alpha_2(s)\geqslant4-6s$.

Conversely, fix $f\in H^s(\R^2)$ and $4-6s<\alpha<2$. Choose $(4-\alpha)/6<s'<s$ in \eqref{eq:maximal}. To bound $\dim_{\mathrm H}D(f)$, we prove uniform convergence of $S_N(t)f(x)$ in $t\in[0,1]$ as $N\to\infty$ through real values, outside a single Borel set null for every $\alpha$-Frostman probability $\mu$ on a unit ball.

By translation and approximation, \eqref{eq:maximal} applies to any such $\mu$ and to $g\in L^2$ with $\supp\widehat g\subset B^2(0,R)$, including $t=0,1$. Schwartz approximants $g_n$ with frequency support in $B^2(0,2R)$ satisfy \[ \sup_{x,t}|e^{it\Delta}(g-g_n)(x)|\leqslant \|\widehat g-\widehat g_n\|_1\lesssim R\|g-g_n\|_2\to0. \] Let $\widehat f_j=\mathbf1_{Q_{2^{j+1}}\setminus Q_{2^j}}\widehat f$, $j\geqslant0$, and let \[ M_j(x)=\sup_{\substack{2^j\leqslant N\leqslant2^{j+1}\\0\leqslant t\leqslant1}} |S_N(t)f(x)-S_{2^j}(t)f(x)|. \] By continuity in $(x,t,N)$, $M_j$ is Borel. The difference is $S_N(t)f_j(x)$. Rounding up to $N_j=2^{-j}(\lfloor2^jN\rfloor+1)$ costs at most \[ |S_{N_j}(t)f_j(x)-S_N(t)f_j(x)| \leqslant |Q_{N_j}\setminus Q_N|^{1/2}\|f_j\|_2 \lesssim (2^{-j}N)^{1/2}\|f_j\|_2\lesssim\|f_j\|_2. \] To isolate $N$ in a geometric sum, let $\widehat g_{j,\theta}(\xi)= e^{2\pi i\theta\lfloor2^j\|\xi\|_\infty\rfloor}\widehat f_j(\xi)$. Integrating in $\theta$ selects the frequencies with $\lfloor2^j\|\xi\|_\infty\rfloor\leqslant\lfloor2^jN\rfloor$, so \[ S_{N_j}(t)f_j(x)=\int_{-1/2}^{1/2}(e^{it\Delta}g_{j,\theta})(x) \sum_{k=0}^{\lfloor2^jN\rfloor}e^{-2\pi i k\theta}\,d\theta . \] The sum is $O(\min\{2^{2j},|\theta|^{-1}\})$ uniformly in $N$. Since $\|g_{j,\theta}\|_2=\|f_j\|_2$ and $\supp\widehat g_{j,\theta}\subset B^2(0,2^{j+2})$, we obtain \begin{align*} 
\int M_j\,d\mu &\lesssim\|f_j\|_2+\int_{-1/2}^{1/2}\min\{2^{2j},|\theta|^{-1}\} \int\sup_{0\leqslant t\leqslant1}|e^{it\Delta}g_{j,\theta}|\,d\mu\,d\theta\\ &\lesssim_\mu(1+j)2^{js'}\|f_j\|_2 \lesssim_\mu(1+j)2^{-j(s-s')}\|f\|_{H^s}. \end{align*} 
Thus $F=\{x:\sum_{j\geqslant0}M_j(x)=\infty\}$ is $\mu$-null. Outside $F$, \[ \sup_{N,N'\geqslant2^k}\|S_N(\cdot)f(x)-S_{N'}(\cdot)f(x)\|_{C([0,1])} \leqslant2\sum_{j\geqslant k}M_j(x)\to0. \] The limit is continuous at $t=0$, so $D(f)\subset F$. Frostman's lemma on a countable cover by unit balls gives $\dim_{\mathrm H}D(f)\leqslant\dim_{\mathrm H}F\leqslant\alpha$. Let $\alpha\to(4-6s)^+$.
\end{proof}

\subsection{Weighted \texorpdfstring{$L^p$}{Lp} extension estimates}

\begin{proof}[Proof of Theorem~\ref{cor:guth}]
By modulation we may assume $\supp\nu\subset B^3(0,R)$. We first remove the restriction $r\geqslant1$ in \eqref{eq:weight}. Choose an even smooth probability density $\rho$ supported so close to $0$ that $\widehat\rho\geqslant1/2$ on $\mathbb P^2$. With $g(\xi)=f(\xi)/\widehat\rho(P(\xi))$ on the unit disk and zero elsewhere, $Ef=\rho*Eg$ and $\|g\|_2\leqslant2\|f\|_2$. Jensen's inequality gives \[ \int|Ef|^p\,d\nu\leqslant\int|Eg|^p(\rho*\nu)\,dx. \] The measure $d\nu_1=(\rho*\nu)\,dx$ is supported in $B^3(0,2R)$ and satisfies 
\[ \nu_1(B(x,r))\leqslant 
\begin{cases} 
r^\alpha,& r\geqslant1,\\ C r^3\sup_y\nu(B(y,1)),&0<r<1. 
\end{cases} \] 
Hence $c_\alpha(\nu_1)\leqslant C$ for an absolute $C$. Applying \eqref{eq:weighted} to $C^{-1}\nu_1$ at radius $2R$ proves the last assertion. Surface measure gives the same exponent since $d\sigma(P(\xi))\sim d\xi$ on the unit disk.

Assume now that $c_\alpha(\nu)\leqslant1$ and $\|f\|_2=1$. Let $\beta=\beta(\alpha,\mathbb P^2)$ and $X_t=\{|Ef|>t\}$ for $t>0$. The measure $\lambda=(Ef/|Ef|)\,\nu|_{X_t}$ satisfies $c_\alpha(\lambda)\leqslant1$ and $\|\lambda\|=\nu(X_t)$. Applying \eqref{eq:beta} at $\beta-\eps$ to $\lambda_{1/R}$ as in Section~\ref{sec:localization} gives \begin{align*} 
t^2\nu(X_t)^2 \leqslant\left|\int Ef\,d\overline\lambda\right|^2 \leqslant R^{2\alpha}\int_{|\xi|\leqslant1} |\widehat{\lambda_{1/R}}(RP(\xi))|^2\,d\xi\lessapprox R^{2\alpha-\beta}\|\lambda_{1/R}\| =R^{\alpha-\beta}\nu(X_t). \end{align*} 
Since $\nu(X_t)\leqslant R^\alpha$ and $\|Ef\|_\infty\leqslant\sqrt\pi$, \[ \|Ef\|_{L^2(d\nu)}^2=2\int_0^{\sqrt\pi}t\nu(X_t)\,dt \lessapprox R^{\alpha-\beta} \left(1+\int_{R^{-\beta/2}}^{\sqrt\pi}\frac{dt}t\right) \lessapprox R^{\alpha-\beta}. \] By H\"older's inequality, for $1\leqslant p\leqslant2$, \[ \|Ef\|_{L^p(d\nu)}\leqslant \|\nu\|^{1/p-1/2}\|Ef\|_{L^2(d\nu)} \lessapprox R^{\alpha/p-\beta/2}. \] If $1<\alpha<2$, then \eqref{eq:weight} also holds with exponent $2$. The estimate $\|Ef\|_{L^3(d\nu)}\lessapprox1$ follows from \cite[Theorem~1.4]{DGOWWZ} and the smoothing argument above. Interpolating, we obtain for $2<p<3$ \[ \|Ef\|_{L^p(d\nu)} \leqslant\|Ef\|_{L^2(d\nu)}^{6/p-2}\|Ef\|_{L^3(d\nu)}^{3-6/p} \lessapprox R^{2(\alpha-1)(1/p-1/3)}. \]

The lower bound for $1\leqslant\alpha\leqslant2$ follows from Du's example \cite[Lemmas~3.1 and~3.2]{Du} in Section~\ref{ov:section}. Spacings $R^\kappa,R^{2\kappa}$ give total volume $\sim R^{1/2}R^{1-\kappa}R^{1-2\kappa}=R^\alpha$ when $\kappa=(5-2\alpha)/6$. Fix a small absolute $c>0$ and let \[ \Omega=\bigcup_{\substack{k\in\mathbb Z\\|k|\leqslant cR^\kappa}} \{\xi:|\xi_1|\leqslant cR^{-1/2},\ |\xi_2-kR^{-\kappa}|\leqslant cR^{-1}\}. \] In physical space take \[ X=\bigcup_{\substack{m,n\in\mathbb Z\\ |m|\leqslant cR^{1-\kappa},\ |n|\leqslant cR^{1-2\kappa}}} \{(z,t):|z_1|\leqslant cR^{1/2},\ |z_2-mR^\kappa|\leqslant c,\ |t-nR^{2\kappa}|\leqslant c\}. \] On the corresponding boxes, 
\begin{align*} 
\big|z\cdot\xi+t|\xi|^2-mk-nk^2\big| &\leqslant |z_1\xi_1|+|t|\xi_1^2+|z_2-mR^\kappa|\,|\xi_2| +|t-nR^{2\kappa}|\xi_2^2\\ &\quad+|\xi_2-kR^{-\kappa}| \big(|m|R^\kappa+|n|R^{2\kappa}|\xi_2+kR^{-\kappa}|\big) \lesssim c. 
\end{align*} 
Hence $|E\mathbf1_\Omega|\gtrsim|\Omega|\sim R^{\kappa-3/2}$ on $X$. Moreover, $|X|\sim R^{5/2-3\kappa}=R^\alpha$ and, for $1\leqslant r\leqslant R$, \[ |X\cap B(x,r)|\lesssim \min\{r,R^{1/2}\}(1+rR^{-\kappa})(1+rR^{-2\kappa})\lesssim r^\alpha . \] After division by $r^\alpha$, the logarithm of the middle expression is convex in $\log r$ on either side of $R^{1/2}$. At $r=R^{1/2}$ we need $1-\kappa+(1/2-2\kappa)_+\leqslant\alpha/2$, which holds for $1/6\leqslant\kappa\leqslant1/2$. The endpoints $1,R$ give equality up to constants. Thus \[ \|E(|\Omega|^{-1/2}\mathbf1_\Omega)\|_{L^p(X)} \gtrsim |X|^{1/p}|\Omega|^{1/2} \sim R^{\alpha/p-(\alpha+2)/6}. \] Testing on a fixed ball gives $\gamma(3,\alpha,p)\geqslant0$.

When $0<\alpha<1$, place $N=\lfloor R^\alpha\rfloor$ equally spaced points $x_j$ on a segment of length $R$. Their counting measure satisfies \eqref{eq:weight} up to a constant, since $1+rN/R\lesssim r^\alpha$ for $1\leqslant r\leqslant R$. Testing the adjoint of \eqref{eq:weighted} on independent random signs gives, by orthogonality, \[ N|B^2(0,1)|=\mathbb E\left\|\sum_{j=1}^N\varepsilon_j e^{-2\pi i x_j\cdot P}\right\|_{L^2(B^2(0,1))}^2 \lesssim R^{2\gamma'}N^{2-2/p}. \] It follows that $\gamma'\geqslant\alpha/p-\alpha/2$.

Du's example gives $\gamma(3,\alpha,p)=\alpha/p-\alpha/3$ for $2\leqslant\alpha<3$, $1\leqslant p\leqslant2$ \cite[p.~3195]{DuICM}. At $\alpha=3$ the condition $c_3(\nu)\leqslant1$ implies bounded density. Plancherel in $z$ gives \[ \|Ef\|_{L^2(d\nu)}^2\lesssim \int_{-R}^R\|e^{2\pi i t|\xi|^2}f\|_2^2\,dt=2R\|f\|_2^2. \] If $\supp\mu\subset B^3(0,1)$ and $c_3(\mu)=1$, duality with $\nu=\mu_R$ for positive $\mu$ gives \[ R^6\|\widehat\mu(RP)\|_{L^2(B^2(0,1))}^2 \lesssim R\|\mu_R\|=R^4\|\mu\|, \] so $\beta(3,\mathbb P^2)\geqslant2$. The $L^2$-normalized indicator of $B^2(0,c/R)$ has extension of modulus $\gtrsim R^{-1}$ on $B^3(0,R)$. Hence $\gamma(3,3,p)\geqslant3/p-1$, forcing $\beta(3,\mathbb P^2)=2$ by the upper bound at $p=2$.
\end{proof}

\subsection{The endpoint at \texorpdfstring{$\alpha=1$}{alpha=1}}\label{sec:decay}

Let $0<\alpha\leqslant1$ and let $\chi$ be as in Theorem~\ref{thm:result}. Stationary phase for $|t|\gtrsim_\chi|(z,t)|$ and integration by parts for $|t|\leqslant c_\chi|(z,t)|$ give $|E\chi(z,t)|\lesssim_\chi(1+|(z,t)|)^{-1}$. Hence for $\supp\lambda\subset B^3(0,1)$, \[ \int\chi(\xi)|\widehat\lambda(RP(\xi))|^2\,d\xi \lesssim_\chi\iint\frac{d|\lambda|(x)\,d|\lambda|(y)}{1+R|x-y|} \lesssim c_\alpha(\lambda)\|\lambda\|R^{-\alpha} \sum_{0\leqslant j\leqslant\log_2(4R)}2^{(\alpha-1)j}. \] The sum is bounded for $\alpha<1$ and is $O(\log R)$ at $\alpha=1$. Choosing $\chi\geqslant1$ on the unit disk gives $\beta(\alpha,\mathbb P^2)\geqslant\alpha$. For the reverse inequality, let $\lambda$ be the uniform probability measure on $B^3(0,c/R)$. Then $c_\alpha(\lambda)\sim_c R^\alpha$ and $|\widehat\lambda(RP)|\geqslant1/2$ on the unit disk for small $c$.

To see why the logarithm is necessary at $\alpha=1$, we follow Montgomery-Smith~\cite{MS} and Tao~\cite[Section~4]{Tao}. Let $B_t$ be standard planar Brownian motion and $\lambda$ the image of $dt|_{[0,1]}$ under $t\mapsto(R^{-1/2}B_t,t/2)$. Then $c_1(\lambda)\leqslant4$ and $\|\lambda\|=1$. When $a=R|\xi|^2\geqslant1$, the Gaussian increments of $B_t$ give 
\begin{align*} 
\mathbb E|\widehat\lambda(RP(\xi))|^2 &=\int_0^1\!\int_0^1 e^{-2\pi^2 a|t-u|-i\pi a(t-u)}\,dt\,du\\ &=2\operatorname{Re}\int_0^1(1-v)e^{-(2\pi^2+i\pi)av}\,dv =\frac{4}{(4\pi^2+1)a}+O(a^{-2}). 
\end{align*} 
On $\mathcal A=\{\sup_{0\leqslant t\leqslant1}|B_t|\leqslant\sqrt R/2\}$ we have $\supp\lambda\subset B^3(0,1)$. By Doob's inequality, $\mathbb P(\mathcal A^c)\lesssim R^{-1}\mathbb E|B_1|^2\lesssim R^{-1}$. Since $|\widehat\lambda|\leqslant1$, polar integration gives 
\begin{align*} 
\mathbb E\left[\mathbf1_{\mathcal A} \int_{R^{-1/2}\leqslant|\xi|\leqslant1}|\widehat\lambda(RP(\xi))|^2\,d\xi\right] &=\frac{8\pi}{(4\pi^2+1)R}\int_{R^{-1/2}}^1\frac{dr}{r}+O(R^{-1})\\ &=\frac{4\pi}{4\pi^2+1}R^{-1}\log R+O(R^{-1}). 
\end{align*} 
Choose a path in $\mathcal A$ attaining at least this mean. If $\chi\not\equiv0$, cover the unit disk by finitely many translates of a disk on which $\chi\gtrsim_\chi1$. With the notation of Section~\ref{sec:localization}, write $\lambda_\eta=\sum_{k=0}^3 i^k\lambda_{\eta,k}$. Then \[ R^{-1}\log R\lesssim_\chi \sum_\eta\int\chi(\xi)|\widehat{\lambda_\eta}(RP(\xi))|^2\,d\xi \lesssim\sum_{\eta,k}\int\chi(\xi)|\widehat{\lambda_{\eta,k}}(RP(\xi))|^2\,d\xi. \] Each $\lambda_{\eta,k}$ is positive, supported in $B^3(0,C_\chi)$, and satisfies $c_1(\lambda_{\eta,k})\|\lambda_{\eta,k}\|\lesssim_\chi1$. Choose a pair maximizing the integral and let $\mu=(\lambda_{\eta,k})_{1/C_\chi}$. Since $\widehat\mu(C_\chi RP)=C_\chi^{-1}\widehat{\lambda_{\eta,k}}(RP)$, the logarithm is necessary even for positive measures.

\subsection{The endpoint at \texorpdfstring{$\alpha=2$}{alpha=2}}

Let $X_t=\{|Ef|>t\}$. We use the following consequence of \cite[Theorem~8.1 and the proof of (9.3)]{OAI}.

\begin{lemma}\label{lem:endpoint-distribution}
Let $R\geqslant2$ and let $\nu$ be a positive Borel measure supported in $B^3(0,R)$ satisfying \eqref{eq:weight} with $\alpha=2$. There is an absolute $p>2$ such that for every $f$ with $\supp f\subset B^2(0,1)$ and $\|f\|_2=1$, \[ \nu(X_t)\lesssim R^2(tR^{2/3})^{-p},\quad t>0. \]
\end{lemma}

The only property of the graph measure used in the cited proof is \eqref{eq:weight}, since covering each tube by balls of the same radius gives the required tube bound.

Let $\mu$ be as in Theorem~\ref{thm:result} with $\alpha=2$ and normalize $c_2(\mu)=1$. Then $\nu=|\mu_R|$ satisfies \eqref{eq:weight} and $\|\nu\|=R^2\|\mu\|\leqslant R^2$. For $f$ as in Lemma~\ref{lem:endpoint-distribution}, integration gives \[ \|Ef\|_{L^2(d\nu)}^2 =2\int_0^\infty t\,\nu(X_t)\,dt \lesssim R^2\int_0^\infty t\min\{1,(tR^{2/3})^{-p}\}\,dt \lesssim R^{2/3}, \] since $p>2$. By duality and Cauchy--Schwarz, \[ \|\widehat\mu(RP)\|_{L^2(B^2(0,1))}^2 =R^{-4}\sup_f\left|\int\overline{Ef}\,d\mu_R\right|^2 \lesssim R^{-10/3}\|\nu\|=R^{-4/3}\|\mu\|. \] The cutoff comparison in Section~\ref{sec:localization} proves \eqref{eq:result} with $\eps=0$.

\par\endgroup

\begin{samepage}
\textbf{AI assistance.} The authors acknowledge the use of OpenAI tools in the preparation of this manuscript, including language editing, \LaTeX{} formatting, organization, and assistance with mathematical derivations and proof checks. The authors take full responsibility for all mathematical statements and proofs and for the final manuscript.\par
\end{samepage}

\end{document}